\documentclass[11pt,reqno]{amsart}
\usepackage[margin=1.1in]{geometry}
\usepackage{amsmath,amssymb,amsthm,mathtools}
\usepackage{bbm}
\usepackage{microtype}
\usepackage[hidelinks]{hyperref}
\allowdisplaybreaks
\numberwithin{equation}{section}

\theoremstyle{plain}
\newtheorem{theorem}{Theorem}[section]
\newtheorem{proposition}[theorem]{Proposition}
\newtheorem{lemma}[theorem]{Lemma}

\theoremstyle{definition}
\newtheorem{definition}[theorem]{Definition}
\newtheorem{hypothesis}[theorem]{Hypothesis}
\newtheorem{remark}[theorem]{Remark}
\newtheorem{example}[theorem]{Example}

\newcommand{\PP}{\mathbb P}
\newcommand{\EE}{\mathbb E}
\newcommand{\RR}{\mathbb R}
\newcommand{\bD}{\mathbb D}
\newcommand{\cU}{\mathcal U}
\newcommand{\cF}{\mathcal F}
\newcommand{\cG}{\mathcal G}
\newcommand{\cB}{\mathcal B}
\newcommand{\cC}{\mathcal C}
\newcommand{\cV}{\mathcal V}
\newcommand{\cN}{\mathcal N}
\newcommand{\wt}{\widetilde}
\newcommand{\wh}{\widehat}
\newcommand{\ind}{{\mathbbm 1}}
\newcommand{\dd}{\,\mathrm d}
\newcommand{\Dnu}{D^{\nu}_{a}}
\newcommand{\tr}{\operatorname{tr}}
\newcommand{\trp}{{\scriptscriptstyle\top}}  
\newcommand{\Sd}{\mathbb S^d}
\newcommand{\uw}{\underline{w}}
\newcommand{\ow}{\overline{w}}
\newcommand{\cT}{\mathcal T}
\newcommand{\cO}{\mathcal O}
\newcommand{\fm}{\mathfrak m}
\newcommand{\Dd}{D^{\nu,\delta}_{a}}

\makeatletter
\let\old@uppercasenonmath\uppercasenonmath
\renewcommand{\uppercasenonmath}[1]{\ifx#1\shorttitle\else\old@uppercasenonmath{#1}\fi}
\def\@settitle{\begin{center}%
  \baselineskip14\p@\relax
  \bfseries
  \@title
  \end{center}%
}
\makeatother

\makeatletter
 
\def\@setaddresses{\par
  \nobreak \begingroup
\footnotesize
  \def\author##1{\nobreak\addvspace\bigskipamount}%
  \def\\{\unskip, \ignorespaces}%
  \interlinepenalty\@M
  \def\address##1##2{\begingroup
    \par\addvspace\bigskipamount\indent
    \@ifnotempty{##1}{\ignorespaces##1\unskip\par\nobreak\indent}%
    {\ignorespaces##2}\par\endgroup}%
  \def\curraddr##1##2{\begingroup
    \@ifnotempty{##2}{\nobreak\indent\curraddrname
      \@ifnotempty{##1}{, \ignorespaces##1\unskip}\/:\space
      ##2\par}\endgroup}%
  \def\email##1##2{\begingroup
    \@ifnotempty{##2}{\nobreak\indent\emailaddrname
      \@ifnotempty{##1}{, \ignorespaces##1\unskip}\/:\space
      \ttfamily##2\par}\endgroup}%
  \def\urladdr##1##2{\begingroup
    \def~{\char`\~}%
    \@ifnotempty{##2}{\nobreak\indent\urladdrname
      \@ifnotempty{##1}{, \ignorespaces##1\unskip}\/:\space
      \ttfamily##2\par}\endgroup}%
  \addresses
  \endgroup
}

\def\@@and{\hspace{0.4em}and\hspace{0.4em}}
\def\@setauthors{%
  \begingroup
  \def\thanks{\protect\thanks@warning}%
  \trivlist
  \centering\normalsize \@topsep30\p@\relax
  \advance\@topsep by -\baselineskip
  \item\relax
  \author@andify\authors
  \def\\{\protect\linebreak}%
  \authors
  \endtrivlist
  \endgroup
}
\def\section{\@startsection{section}{1}%
  \z@{.7\linespacing\@plus\linespacing}{.5\linespacing}%
  {\normalfont\bfseries\centering}}
\makeatother

\renewcommand{\emailaddrname}{Email}

\begin{document}

\title[DPP and HJB Equations for Sub-Diffusions]{Dynamic Programming Principle and Viscosity Solutions of Hamilton--Jacobi--Bellman Equations for Sub-Diffusions}

\author{Shuaiqi Zhang }
\address[Shuaiqi Zhang]{School of Mathematics, China University of Mining and Technology, Xuzhou, Jiangsu 221116, China}
\email{shuaiqiz@hotmail.com}
\thanks{Research of S.~Zhang partially supported by the Humanities and Social Sciences Foundation of Ministry of Education of China (Application of Anomalous Sub-diffusion in Insurance and Finance, Grant No.~24YJA910008) and the National Natural Science Foundation of China (Grant No.~12571519).}

\author{ \  Zhen-Qing Chen}
\address[Zhen-Qing Chen]{Department of Mathematics, University of Washington, Seattle, WA 98195, USA}
\email{zqchen@uw.edu}
\thanks{Corresponding author: Z.-Q.~Chen. Research of Z.-Q.~Chen partially supported by a Simons Foundation grant.}

\begin{abstract}
We study optimal control of stochastic differential equations driven by the sub-diffusion $B_{L_t}$, where $B$ is a Brownian motion in $\RR^m$ and $L$ is the inverse of an independent subordinator $S$ that is not a compound Poisson process. Such a system has two clocks: the physical clock $\mathrm dt$ and the operational clock $\mathrm dL_t$. The latter is singular with respect to the Lebesgue measure if $S$ is driftless. The noise evolves on the operational clock, while the drift of the state process and the running cost may involve both clocks. The sub-diffusion $B_{L_t}$ is not Markov, but it becomes Markov when it is adjoined with the overshoot process $S_{L_t}-t$, which is the time remaining until the sub-diffusion moves again. We establish the dynamic programming principle and the regularity of the value function. The overshoot takes values in $[0,\infty)$, and the associated Hamilton--Jacobi--Bellman equation consists of an interior equation and a boundary equation. The interior equation, where the overshoot is positive, is of first order. The boundary equation, where the overshoot is zero, is of second order and contains a nonlocal operator in the overshoot variable. Motivated by the work of Barles and Imbert, we propose a viscosity solution formulation for the Hamilton--Jacobi--Bellman equation, and we prove that the value function is its unique viscosity solution among all continuous functions having at most linear growth. To illustrate the different roles of the interior equation and the boundary equation, we solve explicitly an example with a driftless subordinator, in which reducing the volatility has a positive cost rate in physical time. An optimal control reduces the volatility only when the sub-diffusion is active, and the total cost of this reduction is zero.


\end{abstract}

\date{December 27, 2026}
\maketitle
\markboth{Shuaiqi Zhang and Zhen-Qing Chen}{\shorttitle}
\enlargethispage{6pt}

\section{Introduction}\label{S:1}

Sub-diffusions are stochastic processes that move more slowly than Brownian motion. A prototype is Brownian motion time-changed by the inverse of an independent subordinator. Sub-diffusions have been used as models for transport in porous media and for systems with memory, and they are connected with time-fractional partial differential equations; see Meerschaert and Scheffler \cite{Meerschaert2004}, Baeumer, Meerschaert and Nane \cite{Baeumer2009} and Chen \cite{Chen2024,Chen2017}, and the references therein. In this paper we study the optimal control of systems driven by sub-diffusions of this prototype.

Let $S$ be a \emph{subordinator}, that is, a L\'evy process with nondecreasing paths, with drift $\kappa\ge0$ and L\'evy measure $\nu$. We assume throughout that $S$ is not a compound Poisson process, that is, $\kappa>0$ or $\nu((0,\infty))=\infty$, or both. Then the paths of $S$ are strictly increasing, and the inverse
\begin{equation}\label{e:1.1}
L_t:=\inf\{r>0:\ S_r>t\},\qquad t\ge 0,
\end{equation}
is continuous in $t$. Let $B$ be a standard Brownian motion in $\RR^m$ independent of $S$. The sub-diffusion $B_{L_t}$ does not move on the time intervals on which $L$ is constant; we say that it is \emph{inactive} on these intervals and \emph{active} at all other times. For $0\le s<T$, we consider the state equation
\begin{equation}\label{e:1.2}
\dd x(t)=b_1\bigl(t,x(t),u(t)\bigr)\dd t+b_2\bigl(t,x(t),u(t)\bigr)\dd L_{(t-s-a)^+}+\sigma\bigl(t,x(t),u(t)\bigr)\dd B_{L_{(t-s-a)^+}}
\end{equation}
for $t\in[s,T]$ with $x(s)=y$, where $u$ is the control process and $a\ge0$ is the initial \emph{wake-up time}, that is, the time from $s$ until the sub-diffusion $B_{L_{(t-s-a)^+}}$ starts to move. It is the initial value of the \emph{overshoot process}
\begin{equation}\label{e:1.3}
R^a_t:=a+S_{L_{(t-a)^+}}-t,\qquad t\ge 0 .
\end{equation}
The overshoot $R^a_t$ measures the time remaining from the current time $t$ until the sub-diffusion starts to move again. We call it the wake-up time at time $t$; in renewal theory it is called the remaining lifetime. We write $x^{u,s,y,a}$ for the solution of \eqref{e:1.2}, and simply $x$ when the parameters are clear from the context. The cost functional and the \emph{value function} are
\begin{align}
J(s,y,a,u)&:=\EE\Bigl[\int_s^T f_1\bigl(t,x(t),u(t)\bigr)\dd t+\int_s^T f_2\bigl(t,x(t),u(t)\bigr)\dd L_{(t-s-a)^+}+h\bigl(x(T)\bigr)\Bigr],\label{e:J}\\
V(s,y,a)&:=\inf_{u\in\cU_a[s,T]}J(s,y,a,u),\label{e:V}
\end{align}
where $x=x^{u,s,y,a}$ and $\cU_a[s,T]$ is the set of admissible controls $u$ on $[s,T]$ with initial overshoot $a$; see Definition \ref{D:2.6} and \eqref{e:2.7}--\eqref{e:2.8}. The running costs $f_1$ and $f_2$ and the terminal cost $h$ are deterministic real-valued functions.

The stochastic system \eqref{e:1.2} has two clocks. One is the physical clock $\dd t$. The other one is the operational clock, or market clock, $\dd L_{(t-s-a)^+}$, which measures the activity of the system, for example the trading activity of a financial market. The noise evolves on the operational clock. The drift of the state process and the running cost involve both clocks, as in \eqref{e:1.2} and \eqref{e:J}. For example, for the wealth of an investor in the sub-diffusive Black--Scholes model of \cite{ZC}, interest accrues in physical time, while the excess return of the stock accrues in operational time. The cost $f_1$ accrues in physical time, for example as a holding cost. The cost $f_2$ accrues only while the sub-diffusion is active, for example as a cost of trading. In the classical models driven by Brownian motion the two clocks coincide. In many real systems they do not. For example, trading is much less active in a bear market, so stock prices fluctuate little while physical time goes on; see \cite{ZhangChen2023} and \cite{ZC}. An optimal control has to take both clocks into consideration. During the inactive periods there is no noise, but the state still changes through the drift $b_1$ and the running cost $f_1$ still accumulates. Both depend on the control, so the control has to be chosen on these periods as well, although their lengths are random.

There are two main approaches to stochastic optimal control problems: the stochastic maximum principle and the dynamic programming principle (DPP). The stochastic maximum principle for \eqref{e:1.2} was studied in \cite{ZhangChen2023} for one-dimensional systems when $\kappa>0$, $b_2=0$ and $f_2=0$, and in \cite{ZhangChenSMPg} for multi-dimensional systems and every subordinator that is not a compound Poisson process. In this paper, we develop the dynamic programming approach. It considers a family of optimal control problems with different initial times and states. The DPP is a principle of optimality: if a control is optimal over the whole time interval, then at every intermediate time its remaining part is optimal for the problem that starts at that time from the current state. The value function, which gives the optimal cost for each initial time and state, is then expected to satisfy a nonlinear Hamilton--Jacobi--Bellman (HJB) equation in the viscosity sense, and the solution of the HJB equation is unique if a comparison principle can be established. See Yong and Zhou \cite{YZ}, Fleming and Soner \cite{FS} and Crandall, Ishii and Lions \cite{CIL} for this theory for stochastic systems driven by Brownian motion. The DPP approach requires a state process with the Markov property, which the sub-diffusion does not have. We therefore adjoin the overshoot process to it. The pair $(B_{L_{(t-a)^+}},R^a_t)$ is a Markov process \cite[Theorem 3.1]{ZhangChen2023}, and the admissible controls are adapted to its natural augmented filtration $\{\cF^a_t\}_{t\ge0}$. If the controls are required to be adapted to the filtration of the sub-diffusion alone, then the overshoot is not observed by the controller. The optimal control problem over this smaller class of admissible controls is a problem with partial information. It is studied in \cite{ZhangChenPI}.

\medskip\noindent\textbf{Main results.} We first prove in Theorem \ref{T:3.10} that the value function $V(t,x,a)$ is Lipschitz continuous in $x$ and has the modulus of continuity $\fm(\delta):=(\delta+\EE[L_\delta])^{1/2}$ in $t$ and in $a$. This regularity result is proved without using the DPP. If $\kappa>0$, it gives H\"older continuity of order $1/2$ in $t$ and in $a$. If $S$ is a $\beta$-stable subordinator with $\beta\in(0,1)$, it gives H\"older continuity of order $\beta/2$, and this order cannot be improved; see Example \ref{X:4.17}. We establish the DPP in Theorem \ref{T:3.9}. Its proof uses the continuity of $V$ in $x$ and in $a$.

The HJB equation is formally given by
\begin{equation}\label{e:1.4}
\begin{cases}
w_a-w_t+H_1(t,x,-D_xw)=0 &\text{for }a>0,\\[2pt]
-\Dnu w-\kappa w_t+H_2(t,x,-D_xw,-D_x^2w)=0 &\text{for }a=0,
\end{cases}
\end{equation}
with the terminal condition $w(T,x,a)=h(x)$. Here $H_1$ and $H_2$ are the Hamiltonians defined in \eqref{e:4.1}, and
\begin{equation}\label{e:1.5}
\Dnu w(t,x,0):=\int_{(0,\infty)}\bigl(w(t,x,z)-w(t,x,0)\bigr)\,\nu(\dd z)
\end{equation}
is a nonlocal operator that acts on the wake-up time. It is a generalized time fractional derivative in the sense of Chen \cite{Chen2024}; see Remark \ref{R:4.13}. The overshoot takes values in $[0,\infty)$. We call the equation for $a\in(0,\infty)$ (the interior of $[0,\infty)$) the \emph{interior equation}, and the equation for $a=0$ (the boundary point of $[0,\infty)$) the \emph{boundary equation}. The interior equation is of first order. It describes the system during the inactive periods, when the wake-up time $a$ decreases at unit speed. The boundary equation is of second order in $x$ and is nonlocal in the overshoot variable. It describes the system at the times at which the sub-diffusion is active. Its nonlocal term $\Dnu w$ accounts for the jumps of the overshoot process, and it connects the values of $w$ in the interior region $\{a>0\}$ with those on the boundary $\{a=0\}$. If $\kappa=0$, the sub-diffusion is active only on a set of times of Lebesgue measure zero, and the boundary equation in \eqref{e:1.4} contains neither $w_t$ nor the drift $b_1$ nor the running cost $f_1$. The coefficients $b_2$ and $f_2$ enter only the boundary equation, for every $\kappa\ge0$.

We prove in Theorem \ref{T:4.3} that the value function $V$ is a viscosity solution of the HJB equation \eqref{e:1.4}, and in Theorems \ref{T:4.8} and \ref{T:4.11} that it is the unique one among all continuous functions with linear growth. Every sufficiently smooth solution of \eqref{e:1.4}, if it exists, is a viscosity solution; see Proposition \ref{P:4.14}. However, the value function $V(t,x,a)$ in general does not have the required smoothness; see Example \ref{X:4.17}. We illustrate the main results of this paper by Examples \ref{X:4.15}, \ref{X:4.16} and \ref{X:4.17}. In Example \ref{X:4.17} the controller can reduce the volatility at a positive running cost rate in physical time. If $\kappa=0$, an optimal control is explicit, and the total cost of the reduction is zero, because the volatility needs to be reduced only at the times at which the sub-diffusion is active. This example illustrates the different roles of the two equations in \eqref{e:1.4}: the interior equation determines the optimal control during the inactive periods, and the boundary equation determines it at the times at which the sub-diffusion is active.

\medskip\noindent\textbf{Main challenges.} The control problem for \eqref{e:1.2}, which is driven by a sub-diffusion, differs in three ways from the control problem for stochastic differential equations driven by Brownian motion. We refer to the latter as the Brownian model, and to its theory as the classical theory.
\begin{enumerate}
\item[(a)] The system alternates between two regimes. During the inactive periods, whose lengths are random, the state process satisfies an ordinary differential equation. The sub-diffusion is active only at the times at which the overshoot is zero. The two regimes lead to the interior equation and the boundary equation in \eqref{e:1.4}.
\item[(b)] If an admissible control is restricted to a later time interval, then the restriction is in general not admissible for that interval, because the overshoot at the later time is random. The classical theory of the DPP and of the regularity of the value function relies crucially on such restrictions being admissible.
\item[(c)] The HJB equation contains a nonlocal derivative, and the integral in \eqref{e:1.5} may fail to converge absolutely for the value function $V$. A suitable notion of viscosity solution has to be introduced.
\end{enumerate}

\pagebreak[3]
\medskip\noindent\makeatletter\@beginparpenalty=10000\makeatother\textbf{Novelties.} The main novelties of this paper are the following.\nopagebreak
\begin{enumerate}
\item[(i)] \emph{A dynamic programming principle with a random overshoot.} The classical proof for the Brownian model conditions on the past and requires that the restriction of an admissible control to a later time interval is again admissible. By (b), this fails for systems driven by sub-diffusions. We show instead that, conditionally on the past up to an intermediate time, the future of the system is described by a control problem of the same type, whose initial overshoot is the current value of the overshoot. In the proof of Theorem \ref{T:3.9} we then construct nearly optimal controls that take the random value of this overshoot into account.

\item[(ii)] \emph{Regularity of the value function without the DPP.} The classical proof for the Brownian model compares two state processes that are driven by the same control but start at different times. This is not possible for systems driven by sub-diffusions, because controls for different initial times or different initial overshoots are based on different information. Instead we compare the costs of one strategy, that is, of one nonanticipating functional that maps the observed path to a control, for two different initial conditions. Theorem \ref{T:3.10} gives the regularity of $V$ in all its variables, and in particular in the overshoot, which has no counterpart in the Brownian model.

\item[(iii)] \emph{A coupled HJB equation.} The equation \eqref{e:1.4} consists of an interior equation of first order and a boundary equation of second order. The two equations are coupled through the nonlocal derivative. The HJB equation of the Brownian model is a single differential equation without such a nonlocal term.

\item[(iv)] \emph{A viscosity solution formulation for every L\'evy measure.} The regularity of $V$ guarantees the absolute convergence of the integral that defines $\Dnu V$ only if $\int_{(0,1]}\fm(z)\,\nu(\dd z)<\infty$. This condition fails, for example, for every stable subordinator, and we do not impose it. Motivated by Barles and Imbert \cite[Definition 2]{BarlesImbert}, we introduce in Definition \ref{D:4.1} a notion of viscosity solution for \eqref{e:1.4} that is meaningful for every L\'evy measure $\nu$.

\item[(v)] \emph{Comparison and uniqueness.} The usual approach to a comparison principle does not apply directly to \eqref{e:1.4}, because it may compare a subsolution and a supersolution at two points where different equations hold. In Theorem \ref{T:4.8} we develop a comparison argument that treats the interior equation and the boundary equation separately. No regularity beyond continuity is required of the subsolutions and supersolutions.

\item[(vi)] \emph{Generality.} The state process takes values in $\RR^d$, the sub-diffusion takes values in $\RR^m$, the control set is an arbitrary Borel set, the drift and the running cost may have a part with respect to $\dd t$ and a part with respect to $\dd L_t$, and the drift $\kappa$ of the subordinator may vanish. If $\kappa=0$, the measure $\dd L_t$ is singular with respect to the Lebesgue measure, and all estimates have to be carried out with respect to the measure $\dd t+\dd L_t$. For $\kappa=1$ and $\nu=0$ we have $S_t=t$ and $B_{L_t}=B_t$, and for $a=0$ our results reduce to the classical ones for the Brownian model.
\end{enumerate}

\medskip\noindent\textbf{Related work.} We compare the HJB equation \eqref{e:1.4} with the equations studied in the literature. Viscosity solutions of integro-differential HJB equations go back to Soner \cite{Soner}, who studied the control of piecewise deterministic processes; see also Davis \cite{Davis}. General comparison results for nonlocal equations of second order were obtained by Alvarez and Tourin \cite{AlvarezTourin}, Jakobsen and Karlsen \cite{JakobsenKarlsen} and Barles and Imbert \cite{BarlesImbert}. In these works a single equation holds in the whole domain, and the nonlocal operator acts on the state variable. In contrast, the nonlocal operator in \eqref{e:1.4} acts on the overshoot variable and appears only in the boundary equation, which is coupled with an interior equation of first order. Hamilton--Jacobi equations with a Caputo time derivative were studied in the viscosity sense by Giga and Namba \cite{GigaNamba} and by Topp and Yangari \cite{ToppYangari}. HJB equations with a Caputo derivative in time were derived heuristically by Kolokoltsov and Veretennikova \cite{KolVer} for scaling limits of controlled continuous time random walks, under the assumption that all limits in the scaling procedure exist. In these works the fractional derivative acts on the time variable of a single equation. If $b_1=0$ and $f_1=0$, then neither the state nor the cost changes during the inactive periods, and \eqref{e:1.4} formally reduces to a single equation of this type; see Remark \ref{R:4.13}. In general both change during the inactive periods, and the interior equation describes this change. Control problems in which the dynamics are different in different regions of the state space were studied by Bressan and Hong \cite{BressanHong}. Their dynamics are deterministic, and their equations contain neither second-order nor nonlocal terms. The results of these works do not cover the HJB equation \eqref{e:1.4}.

\medskip\noindent\textbf{Organization.} Section \ref{S:2} introduces the inverse subordinator, the overshoot process, the admissible controls and the value function. Section \ref{S:3} establishes the regularity estimates and the DPP. Section \ref{S:4} studies the HJB equation: it introduces the notion of viscosity solution, shows that the value function $V$ is a viscosity solution, and proves the comparison principle and uniqueness. Subsection \ref{SS:4.4} shows that classical solutions are viscosity solutions and gives three examples.

\medskip\noindent\textbf{Notation.} The state process $x^{u,s,y,a}$ takes values in $\RR^d$ and the driving Brownian motion in $\RR^m$, for arbitrary positive integers $d,m\ge1$. For a vector or a matrix $A$, $A^{\trp}$ denotes its transpose. Vectors are column vectors, $x\cdot y$ is the inner product on $\RR^d$, $|\cdot|$ is the Euclidean norm on $\RR^d$ and the Frobenius norm $|A|=(\tr(AA^{\trp}))^{1/2}$ on matrices, $\Sd$ is the set of symmetric $d\times d$ matrices, $I$ is the identity matrix, and $\tr$ denotes the trace. For a function $\varphi(t,x,a)$ on $[0,T]\times\RR^d\times[0,\infty)$ we write $\varphi_t:=\partial_t\varphi$, $\varphi_a:=\partial_a\varphi$,
\[
D_x\varphi:=\bigl(\partial_{x_1}\varphi,\dots,\partial_{x_d}\varphi\bigr)^{\trp} \in\RR^d,\qquad
D_x^2\varphi:=\bigl(\partial_{x_ix_j}\varphi\bigr)_{1\leq i,j \leq d} \in\Sd ,
\]
and $\varphi\in C^{1,2,1}$ means that $\varphi_t$, $D_x\varphi$, $D_x^2\varphi$ and $\varphi_a$ exist and are continuous; $C^{1,2}$ has the same meaning for functions of $(t,x)$. For $d=1$ we have $D_x\varphi=\varphi_x$ and $D_x^2\varphi=\varphi_{xx}$. For continuous square-integrable martingales $M$ and $N$, $\langle M,N\rangle$ denotes their predictable covariation process and $\langle M\rangle:=\langle M,M\rangle$ the quadratic variation; see Revuz and Yor \cite[Chapter IV, \S1]{RY}.

\medskip\noindent We also use the following standard notation. For real numbers $a,b$ we write $a\wedge b:=\min\{a,b\}$, $a\vee b:=\max\{a,b\}$ and $a^+:=a\vee0$. The indicator function of a set $A$ is $\ind_A$, and $\delta_{ij}$ is the Kronecker delta. For a process $S$ with right-continuous paths with left limits, $S_{r-}$ is the left limit at $r>0$, $S_{0-}:=S_0$, and $\Delta S_r:=S_r-S_{r-}$.

\section{Setting}\label{S:2}

\subsection{Subordinators, inverse subordinators and the overshoot process}\label{SS:2.1}

Throughout, $(\Omega,\cF,\PP)$ is a complete probability space that carries a standard Brownian motion $B$ in $\RR^m$ and a subordinator $S$ independent of $B$. We assume that $S_0=0$ and that
\begin{equation}\label{e:2.1}
\EE\bigl[e^{-\lambda S_t}\bigr]=e^{-t\Phi(\lambda)},\qquad
\Phi(\lambda)=\kappa\lambda+\int_{(0,\infty)}\bigl(1-e^{-\lambda z}\bigr)\nu(\dd z),\qquad \lambda\ge 0,
\end{equation}
where $\kappa\ge0$ is the drift and $\nu$ is a measure on $(0,\infty)$ with $\int_{(0,\infty)}(1\wedge z)\,\nu(\dd z)<\infty$, called the L\'evy measure. We assume throughout that $S$ is not a compound Poisson process, that is, $\kappa>0$ or $\nu((0,\infty))=\infty$, or both. If $\kappa>0$, the measure $\nu$ may be zero. We write $S_t=\kappa t+S^0_t$, where $S^0$ is a driftless subordinator with L\'evy measure $\nu$. Under our assumption the paths of $S$ are strictly increasing, and $\lim_{\lambda\to\infty}\Phi(\lambda)=\infty$. For $t>0$ the inverse $L_t$ in \eqref{e:1.1} is a stopping time for the natural filtration of $S$, and $t\mapsto L_t$ is continuous and nondecreasing with $L_0=0$. If $\kappa>0$, then $S_{L_t+h/\kappa}\ge S_{L_t}+h\ge t+h$, and so
\begin{equation}\label{e:2.2}
0\le L_{t+h}-L_t\le h/\kappa,\qquad t,h\ge 0.
\end{equation}

The standing assumption covers the stable subordinators, for which $\kappa=0$ and $\nu$ is proportional to $z^{-1-\beta}\dd z$ for some $\beta\in(0,1)$. In this case $B_{L_t}$ is the scaling limit of continuous time random walks with heavy-tailed waiting times; see \cite{Meerschaert2004} and \cite{Meerschaert2014}. When $\nu$ is an infinite measure, there are infinitely many inactive periods in every time interval $[0,t]$ with $t>0$, but only finitely many of them are longer than a given length. This matches the observation that financial markets constantly have small corrections, while long bear markets occur only sporadically \cite{ZhangChen2023}.

We exclude compound Poisson processes because that case is simpler. Indeed, if $S$ is a compound Poisson process, then $t\mapsto L_t$ is a step function, and $B_{L_t}$ is a continuous time random walk that moves only at the renewal times, that is, at the positive values taken by $S$. There are only finitely many renewal times in each bounded time interval, and the state equation \eqref{e:1.2} reduces to an ordinary differential equation between two consecutive renewal times.

For $a\ge 0$ we define the overshoot process $R^a$ by \eqref{e:1.3} and the delayed sub-diffusion $X^a_t:=B_{L_{(t-a)^+}}\in\RR^m$. We write $\wt X^a:=(X^a,R^a)$, and $X:=X^0$, $R:=R^0$. Since $S_{L_w}\ge w$ for every $w\ge0$, the process $R^a$ takes values in $[0,\infty)$. On $[0,a]$ we have $R^a_t=a-t$ and $X^a_t=0$. For $t\ge a$ we have $R^a_t=R_{t-a}$ and $X^a_t=X_{t-a}$. We denote by $\cN$ the family of $\PP$-null sets in $\cF$ and by $\cF^{a,0}_t:=\sigma(\wt X^a_r:\ r\le t)$ the natural filtration of $\wt X^a$. The \emph{natural augmented filtration} of $\wt X^a$ is $\{\cF^a_t\}_{t\ge0}$, where
\[
\cF^a_t:=\bigcap_{\varepsilon>0}\bigl(\cF^{a,0}_{t+\varepsilon}\vee\cN\bigr),\qquad t\ge0 .
\]
It is complete and right-continuous. For $t\in[0,a)$ the $\sigma$-field $\cF^a_t$ is trivial, because $\wt X^a_r=(0,a-r)$ is deterministic for $r\le a$.

\begin{lemma}\label{L:2.1}
Almost surely, for all $t\ge0$,
\begin{equation}\label{e:2.3}
\kappa L_t=\int_0^t\ind_{\{R_r=0\}}\dd r .
\end{equation}
Consequently, if $\kappa>0$, then almost surely $t\mapsto L_t$ is differentiable at Lebesgue almost every $t>0$ with $\frac{\dd L_t}{\dd t}=\kappa^{-1}\ind_{\{R_t=0\}}$. If $\kappa=0$, then almost surely $R_r>0$ for Lebesgue almost every $r>0$. Moreover, almost surely,
\begin{equation}\label{e:2.3b}
\int_0^\infty\ind_{\{R_r>0\}}\dd L_r=0 .
\end{equation}
In particular, if $\kappa=0$, then almost surely the measure $\dd L_t$ is singular with respect to the Lebesgue measure.
\end{lemma}

\begin{proof}
For $\kappa>0$ the formula for $\frac{\dd L_t}{\dd t}$ is \cite[Proposition 3.2]{ZhangChen2023}. We give a direct proof for all $\kappa\ge0$; see \cite[Lemma 2.3]{ZhangChenSMPg} for the corresponding identities for the undershoot process.
Fix a strictly increasing sample path of $S$. Let $t\ge 0$ and let $\tau$ be a jump time of $S$ with $\tau\le L_t$. For $r\in[S_{\tau-},S_\tau)$ we have $L_r=\tau$ and $R_r=S_\tau-r>0$. Conversely, if $r\le t$ and $R_r>0$, then $S_{L_r}>r$, so $L_r$ is a jump time $\tau\le L_t$ with $r\in[S_{\tau-},S_\tau)$. Hence
\[
\{r\in[0,t]:\ R_r>0\}=\bigcup_{\tau\le L_t,\ \Delta S_\tau>0}\bigl([S_{\tau-},S_\tau)\cap[0,t]\bigr),
\]
a disjoint union. If $\tau<L_t$, then $S_\tau\le S_{L_t-}\le t$ and the interval $[S_{\tau-},S_\tau)$ is contained in $[0,t]$ and has length $\Delta S_\tau$. If $\tau=L_t$ and $\Delta S_{L_t}>0$, then $S_{L_t-}\le t<S_{L_t}$ and the intersection of the interval with $[0,t]$ has length $t-S_{L_t-}$. In both cases the Lebesgue measure of $\{r\le t:R_r>0\}$ equals $t-\kappa L_t$, because $S_{L_t-}=\kappa L_t+S^0_{L_t-}$ and $S^0_{L_t-}=\sum_{\tau<L_t}\Delta S_\tau$, and because $S_{L_t}=t$ when $\Delta S_{L_t}=0$. This proves \eqref{e:2.3}. The two assertions after \eqref{e:2.3} follow from \eqref{e:2.3} and, for $\kappa>0$, from the Lebesgue differentiation theorem. By the first part of the proof, the set $\{r>0:R_r>0\}$ is a countable union of intervals $[S_{\tau-},S_\tau)$, and $L$ is constant on each of them. This gives \eqref{e:2.3b}. If $\kappa=0$, the measure $\dd L_t$ is concentrated on the set $\{r:R_r=0\}$, which has Lebesgue measure zero.
\end{proof}

We write
\[
\fm(\delta):=\bigl(\delta+\EE[L_\delta]\bigr)^{1/2},\qquad\delta\ge0 .
\]
The function $t\mapsto\EE[L_t]$ is the distribution function of the potential measure of $S$. The function $\fm$ is the modulus of continuity that appears in our estimates.

\begin{lemma}\label{L:2.2}
The following statements hold.
\begin{enumerate}
\item[(i)] The function $t\mapsto\EE[L_t]$ is finite and nondecreasing, $\lim_{t\downarrow0}\EE[L_t]=0$, $\kappa\,\EE[L_t]\le t$ for all $t\ge0$, and $\lim_{t\downarrow0}t/\EE[L_t]=\kappa$. In particular $\lim_{\delta\downarrow0}\fm(\delta)=0$, and if $\kappa>0$, then $\fm(\delta)\le(1+\kappa^{-1})^{1/2}\sqrt\delta$ for all $\delta\ge0$.
\item[(ii)] For every $t>0$ and every Borel function $g\ge 0$ on $(0,\infty)$,
\begin{equation}\label{e:2.4}
\EE\bigl[g(R_t)\ind_{\{R_t>0\}}\bigr]
=\EE\int_0^{L_t}\Bigl(\int_{(0,\infty)}\ind_{\{z>t-S_r\}}\,g(z-(t-S_r))\,\nu(\dd z)\Bigr)\dd r .
\end{equation}
\item[(iii)] For $t>0$ and $\varepsilon>0$, $\PP(R_t>\varepsilon)\le \EE[L_t]\,\nu((\varepsilon,\infty))$.
\item[(iv)] For $t>0$, $\varepsilon>0$ and every nondecreasing Borel function $g\ge0$ on $(0,\infty)$,
\[
\EE\bigl[g(R_t)\ind_{\{0<R_t\le\varepsilon\}}\bigr]\le \EE[L_t]\int_{(0,\varepsilon+t]}g(z)\,\nu(\dd z).
\]
\item[(v)] For every real number $p\ge1$ there is a constant $c_p$, which depends only on $p$, $\kappa$ and $\nu$, such that for all $t,h\ge0$,
\[
\EE\bigl[(L_{t+h}-L_t)^p\bigr]\le\EE\bigl[L_h^p\bigr]\le c_p\,\bigl(\EE[L_h]\bigr)^p .
\]
\item[(vi)] $\EE\bigl[e^{qL_t}\bigr]<\infty$ for all $q>0$ and $t\ge0$.
\end{enumerate}
\end{lemma}

\begin{proof}
(i) By \cite[Theorem 2.1]{ZC}, $\EE[L_t]<\infty$, and $t\mapsto\EE[L_t]$ is nondecreasing because $L$ is. Since $\EE[L_t]$ is the potential measure of $[0,t]$, by \cite[(5.53)]{ZC} there is a constant $c\ge1$ such that
\begin{equation}\label{e:2.4b}
\frac1{c\,\Phi(1/t)}\le\EE[L_t]\le\frac{c}{\Phi(1/t)}\qquad\text{for all }t>0 .
\end{equation}
This gives $\lim_{t\downarrow0}\EE[L_t]=0$, because $\lim_{\lambda\to\infty}\Phi(\lambda)=\infty$. The inequality $\kappa\,\EE[L_t]\le t$ follows from \eqref{e:2.3}. If $\kappa>0$, then $\lim_{t\downarrow0}t/\EE[L_t]=\kappa$ is \cite[(3.7)]{ZhangChen2023}; see also \cite[Proposition 1.7]{BertoinSub}. If $\kappa=0$, then $t\,\Phi(1/t)=\int_{(0,\infty)}t(1-e^{-z/t})\,\nu(\dd z)$. For $t\le1$ the integrand is at most $z\wedge1$, so $\lim_{t\downarrow0}t\,\Phi(1/t)=0$ by dominated convergence, and \eqref{e:2.4b} gives $\lim_{t\downarrow0}t/\EE[L_t]=0$. The assertions on $\fm$ follow.

(ii) On $\{R_t>0\}$ the time $L_t$ is a jump time of $S$ with $S_{L_t-}\le t<S_{L_t}$, and it is the only time $r>0$ with $S_{r-}\le t<S_r$. Hence
$g(R_t)\ind_{\{R_t>0\}}=\sum_{r>0}\ind_{\{S_{r-}\le t<S_r\}}\,g(S_r-t)$.
The compensation formula for the Poisson point process of jumps of $S$ (see, e.g., Kyprianou \cite[Theorem 4.4]{Kyp}) gives
\[
\EE\bigl[g(R_t)\ind_{\{R_t>0\}}\bigr]
=\EE\int_0^\infty\ind_{\{S_{r-}\le t\}}\Bigl(\int_{(0,\infty)}\ind_{\{S_{r-}+z>t\}}\,g(S_{r-}+z-t)\,\nu(\dd z)\Bigr)\dd r .
\]
Since $\{r\ge0:\ S_{r-}\le t\}=[0,L_t]$, with the convention $S_{0-}=S_0=0$, and $S_{r-}=S_r$ for Lebesgue almost every $r$, this gives \eqref{e:2.4}.

(iii) Apply (ii) with $g=\ind_{(\varepsilon,\infty)}$. For $r<L_t$ we have $0\le t-S_r\le t$, so the inner integral is at most $\nu((\varepsilon,\infty))$. Hence $\PP(R_t>\varepsilon)\le\EE[L_t]\,\nu((\varepsilon,\infty))$.

(iv) Apply (ii) with $g\ind_{(0,\varepsilon]}$. For $r<L_t$ we have $0\le t-S_r\le t$. If $z>t-S_r$ and $z-(t-S_r)\le\varepsilon$, then $z\le\varepsilon+t$ and $g(z-(t-S_r))\le g(z)$. Hence the inner integral is at most $\int_{(0,\varepsilon+t]}g\,\dd\nu$, which gives the claim.

(v) Let $t,h\ge0$. The time $L_t$ is a stopping time for the natural augmented filtration of $S$. By the strong Markov property, $S'_r:=S_{L_t+r}-S_{L_t}$, $r\ge0$, is a subordinator with the law of $S$. Let $L'_v:=\inf\{r>0:S'_r>v\}$. If $h<R_t$, then $S_{L_t}=t+R_t>t+h$ and $L_{t+h}=L_t$. If $h\ge R_t$, then $L_{t+h}=L_t+L'_{h-R_t}$. In both cases $0\le L_{t+h}-L_t\le L'_h$, which gives the first inequality. For the second inequality let $h>0$ and $p\ge1$. By \cite[(2.3)]{ZC} with $\lambda=1/h$ and the monotonicity of $L$,
\[
e^{-1}h\,\EE\bigl[L_h^p\bigr]\le\int_h^\infty e^{-t/h}\,\EE\bigl[L_t^p\bigr]\dd t\le\frac{\Gamma(p+1)\,h}{\Phi(1/h)^p},
\]
and \eqref{e:2.4b} gives $\EE[L_h^p]\le e\,\Gamma(p+1)\,c^p\,\bigl(\EE[L_h]\bigr)^p$, where $\Gamma$ is the Gamma function.

(vi) This is \cite[Theorem 2.1]{ZC}, because $\lim_{\lambda\to\infty}\Phi(\lambda)=\infty$.
\end{proof}

\begin{lemma}\label{L:2.4}
Let $a\ge0$. The process $X^a_t=B_{L_{(t-a)^+}}$ is a continuous square-integrable $\RR^m$-valued $\{\cF^a_t\}_{t\ge0}$-martingale with
\[
\langle X^{a,i},X^{a,j}\rangle_t=\delta_{ij} L_{(t-a)^+}\qquad\text{for }1\le i,j\le m ,
\]
and $\kappa L_{(t-a)^+}=\int_0^t\ind_{\{R^a_r=0\}}\dd r$ for all $t\ge0$.
\end{lemma}

\begin{proof}
We use the notation of \cite[Sections 1 and 2]{ZhangChenMRT}. Let $\{\mathcal G^B_t\}_{t\ge0}$ be the natural augmented filtration of $B$, and let $\mathcal G^L_\infty$ be the $\sigma$-field generated by the whole path of $L$ and $\cN$. Put $\wt{\mathcal G}^B_t:=\mathcal G^B_t\vee\mathcal G^L_\infty$. This is the filtration $\{\wt{\mathcal G}^B_t\}_{t\ge0}$ of \cite[Section 2]{ZhangChenMRT} with $T_0=\infty$. Since $B$ and $L$ are independent, $B$ is a Brownian motion with respect to $\{\wt{\mathcal G}^B_t\}$, and this filtration is right-continuous. For $t\ge0$ the time $L_{(t-a)^+}$ is a stopping time of $\{\wt{\mathcal G}^B_r\}$, because it is $\mathcal G^L_\infty$-measurable, and $\EE[L_{(t-a)^+}]\le\EE[L_t]<\infty$ by Lemma \ref{L:2.2}(i). Let $\wt{\mathcal F}^a_t$ be the $\sigma$-field of events determined prior to the stopping time $L_{(t-a)^+}$ of $\{\wt{\mathcal G}^B_r\}_{r\ge0}$. The family $\{\wt{\mathcal F}^a_t\}_{t\ge0}$ is a right-continuous filtration, and $\wt{\mathcal F}^a_0=\mathcal G^L_\infty$; see \cite[Section 2]{ZhangChenMRT}, where $T_0=\infty$ is allowed.

The processes $B^i$ and $B^iB^j-\delta_{ij}r$, $r\ge0$, are continuous $\{\wt{\mathcal G}^B_r\}$-martingales. Fix $t_1>0$. The Doob inequality gives $\EE[\sup_{r\le L_{(t_1-a)^+}}|B_r|^2]\le4m\,\EE[L_{(t_1-a)^+}]<\infty$, so these martingales, stopped at $L_{(t_1-a)^+}$, are uniformly integrable. For $s\le t\le t_1$ we have $L_{(s-a)^+}\le L_{(t-a)^+}\le L_{(t_1-a)^+}$, and the optional sampling theorem shows that $X^{a,i}=B^i_{L_{(\cdot-a)^+}}$ and $X^{a,i}X^{a,j}-\delta_{ij} L_{(\cdot-a)^+}$ are $\{\wt{\mathcal F}^a_t\}$-martingales.

Next we show that $\cF^a_t\subset\wt{\mathcal F}^a_t$ for every $t\ge0$. The process $X^a_t=B_{L_{(t-a)^+}}$ is $\wt{\mathcal F}^a_t$-measurable, because $B$ is continuous and adapted. The process $S$ is a function of $L$, since $S_r=\inf\{t:L_t>r\}$. Hence $R^a_t=a+S_{L_{(t-a)^+}}-t$ is $\mathcal G^L_\infty$-measurable, and $\mathcal G^L_\infty=\wt{\mathcal F}^a_0\subset\wt{\mathcal F}^a_t$. Thus $\cF^{a,0}_{t+\varepsilon}\vee\cN\subset\wt{\mathcal F}^a_{t+\varepsilon}$ for every $\varepsilon>0$, and the right-continuity of $\{\wt{\mathcal F}^a_t\}$ gives $\cF^a_t\subset\wt{\mathcal F}^a_t$; see also \cite[(2.11)]{ZC}, where the relations between these filtrations are discussed.

Finally, both $X^a$ and $t\mapsto L_{(t-a)^+}$ are $\{\cF^a_t\}$-adapted. For $X^a$ this holds by definition. For $L_{(t-a)^+}$ it holds for the following reason. By the preceding paragraph, $L_{(t-a)^+}$ is the quadratic variation of the continuous martingale $X^{a,1}$. Hence it is the limit in probability of the sums $\sum_k(X^{a,1}_{t_{k+1}}-X^{a,1}_{t_k})^2$ along partitions $0=t_0<t_1<\dots<t_n=t$ whose mesh tends to $0$; see \cite[Chapter IV, Theorem 1.8]{RY}. These sums are $\cF^{a,0}_t$-measurable, and $\cF^a_t$ contains the null sets. Since $\cF^a_t\subset\wt{\mathcal F}^a_t$, the tower property of conditional expectations shows that $X^{a,i}$ and $X^{a,i}X^{a,j}-\delta_{ij} L_{(\cdot-a)^+}$ are $\{\cF^a_t\}$-martingales. The last identity of the lemma follows from Lemma \ref{L:2.1}, because $R^a_r=a-r>0$ for $r<a$ and $R^a_r=R_{r-a}$ for $r\ge a$.
\end{proof}

Lemma \ref{L:2.4} allows us to integrate $\{\cF^a_t\}$-progressively measurable $\RR^{d\times m}$-valued processes $\phi$ with $\EE\int_0^T|\phi_r|^2\dd L_{(r-a)^+}<\infty$ against $X^a$. The integral $\int_0^t\phi_r\dd X^a_r$ is an $\RR^d$-valued martingale, and the sum of the quadratic variations of its components is
\begin{equation}\label{e:2.5}
\sum_{i=1}^d\Bigl\langle\int_0^\cdot(\phi_r\dd X^a_r)_i\Bigr\rangle_t=\int_0^t|\phi_r|^2\dd L_{(r-a)^+} .
\end{equation}

\begin{remark}\label{R:2.5}
It is shown in \cite[Theorem 3.1]{ZhangChen2023} that $\wt X^a$ is a time-homogeneous Markov process with state space $\RR^m\times[0,\infty)$ and initial state $(0,a)$. For scaling limits of continuous time random walks, Meerschaert and Straka proved that the process together with its remaining lifetime is a Markov process; see \cite[Theorem 3.1]{Meerschaert2014}. The same is true for the process and its undershoot, that is, the time for which it has been inactive; see \cite[Theorems 3.2 and 4.1]{Meerschaert2014}. Another name for the undershoot is the age. Unlike the overshoot, the undershoot is adapted to the filtration of the sub-diffusion; see \cite[Lemma 2.3 and Remark 2.5]{ZhangChenSMPg}.
\end{remark}

\subsection{Admissible controls, state equation and value function}\label{SS:2.2}

Let $U$ be a nonempty Borel subset of $\RR^k$, the control set. Let $T>0$ be the time horizon.

\begin{definition}[Admissible control]\label{D:2.6}
Let $0\le s<T$ and $a\ge0$. An \emph{admissible control} on $[s,T]$ with initial overshoot $a$ is a $5$-tuple $(\Omega,\cF,\PP,\wt X^a,u)$ with the following properties.
\begin{enumerate}
\item[(i)] $(\Omega,\cF,\PP)$ is a complete probability space that carries a Brownian motion $B$ and an independent subordinator $S$ as in Subsection \ref{SS:2.1}, and $\wt X^a=(X^a,R^a)$ is defined from $(B,S)$ by \eqref{e:1.3} and $X^a_t=B_{L_{(t-a)^+}}$.
\item[(ii)] $u:[s,T]\times\Omega\to U$ is progressively measurable with respect to the filtration $\{\cF^a_{t-s}\}_{t\in[s,T]}$.
\end{enumerate}
We write $u\in\cU_a[s,T]$.
\end{definition}

\begin{remark}\label{R:2.7}
\begin{enumerate}
\item[(i)] Since $\cF^a_t$ is trivial for $t<a$, every $u\in\cU_a[s,T]$ is, up to a $\dd t\otimes\PP$-null set, deterministic on $[s,(s+a)\wedge T]$.

\item[(ii)] Let $s<\bar s<T$ and $u\in\cU_a[s,T]$. The restriction of $u$ to $[\bar s,T]$ is in general not an element of $\cU_{a'}[\bar s,T]$ for any deterministic $a'$, because the overshoot $R^a_{\bar s-s}$ at time $\bar s$ is random.

\end{enumerate}
\end{remark}

Given $u\in\cU_a[s,T]$ and $y\in\RR^d$, the state process $x=x^{u,s,y,a}$ is the solution of
\begin{equation}\label{e:2.6}
\begin{aligned}
x(t)={}&y+\int_s^t b_1\bigl(r,x(r),u(r)\bigr)\dd r+\int_s^t b_2\bigl(r,x(r),u(r)\bigr)\dd L_{(r-s-a)^+}\\
&+\int_s^t\sigma\bigl(r,x(r),u(r)\bigr)\dd M_r,\qquad t\in[s,T],
\end{aligned}
\end{equation}
where $M_r:=X^a_{r-s}=B_{L_{(r-s-a)^+}}$ for $r\in[s,T]$. By Lemma \ref{L:2.4}, $M$ is a continuous square-integrable 
$\{\cF^a_{t-s}\}_{t\in[s,T]}$-martingale. Equation \eqref{e:2.6} is the integral form of \eqref{e:1.2}.

We use the following condition on the coefficients.

\begin{hypothesis}\label{H:2.8}
The functions $b_1,b_2:[0,T]\times\RR^d\times U\to\RR^d$, $\sigma:[0,T]\times\RR^d\times U\to\RR^{d\times m}$, $f_1,f_2:[0,T]\times\RR^d\times U\to\RR$ and $h:\RR^d\to\RR$ are Borel measurable, and there is a constant $c_0\ge1$ such that for $\varphi\in\{b_1,b_2,\sigma,f_1,f_2\}$, all $t,s\in[0,T]$, $x,y\in\RR^d$ and $u\in U$,
\[
|\varphi(t,x,u)-\varphi(s,y,u)|\le c_0\bigl(|t-s|+|x-y|\bigr),\qquad |\varphi(t,0,u)|\le c_0,
\]
and $|h(x)-h(y)|\le c_0|x-y|$, $|h(0)|\le c_0$. In particular, $|\varphi(t,x,u)|\le c_0(1+|x|)$ and $|h(x)|\le c_0(1+|x|)$.
\end{hypothesis}

\begin{remark}\label{R:2.9}
(i) No differentiability of the coefficients in $x$ and no continuity in $u$ is assumed, and the control set $U$ need not be convex or compact. No integrability condition is imposed on the admissible controls, because the bounds in Hypothesis \ref{H:2.8} are uniform in $u$. Coefficients that are unbounded in $u$, for instance $b_1(t,x,u)=u$ with $U=\RR$, would require such a condition and are not covered here.

(ii) If $\kappa>0$, then by Lemma \ref{L:2.4} the integrals of $b_2$ and $f_2$ can be written as integrals with respect to $\dd t$, because $\dd L_{(t-s-a)^+}=\kappa^{-1}\ind_{\{R^a_{t-s}=0\}}\dd t$. The integrands then depend on the overshoot and are discontinuous in it. If $\kappa=0$, there is no such representation, because $\dd L_{(t-s-a)^+}$ is singular with respect to the Lebesgue measure.
\end{remark}

Under Hypothesis \ref{H:2.8}, equation \eqref{e:2.6} has a pathwise unique strong solution for every $u\in\cU_a[s,T]$ and $y\in\RR^d$; see Protter \cite[Chapter V, Theorem 7]{Protter}. It is a continuous $\{\cF^a_{t-s}\}_{t\in[s,T]}$-adapted process. The cost functional and the value function are
\begin{align}
J(s,y,a,u)&:=\EE\Bigl[\int_s^T f_1\bigl(t,x(t),u(t)\bigr)\dd t+\int_s^T f_2\bigl(t,x(t),u(t)\bigr)\dd L_{(t-s-a)^+}+h\bigl(x(T)\bigr)\Bigr],\label{e:2.7}\\
V(s,y,a)&:=\inf_{u\in\cU_a[s,T]}J(s,y,a,u),\qquad (s,y,a)\in[0,T)\times\RR^d\times[0,\infty),\label{e:2.8}
\end{align}
where $x=x^{u,s,y,a}$, and $V(T,y,a):=h(y)$. The cost $J(s,y,a,u)$ is finite; see Lemma \ref{L:3.5} below.

\begin{remark}\label{R:2.10}
Let $a\ge T-s$. Then $\cF^a_{t-s}$ is trivial for all $t\in[s,T)$, and the single time $t=T$ is a Lebesgue null set. Hence every element of $\cU_a[s,T]$ agrees $\dd t\otimes\PP$-almost everywhere with a Borel function $u:[s,T]\to U$, and $\cU_a[s,T]$ can be identified with the set of all such functions. Equation \eqref{e:2.6} is the ordinary differential equation $x'(t)=b_1(t,x(t),u(t))$, because $L_{(t-s-a)^+}=0$ and $M_t=0$ for $t\in[s,T]$. The integral of $f_2$ in \eqref{e:2.7} vanishes for the same reason. Neither the set $\cU_a[s,T]$ nor the state depends on $a$. Hence
\begin{equation}\label{e:2.9}
V(s,y,a)=V(s,y,T-s)\qquad\text{for all }a\ge T-s \text{ and }y\in\RR^d .
\end{equation}
\end{remark}

\section{Regularity of the Value Function and the Dynamic Programming Principle}\label{S:3}

Throughout this section we assume Hypothesis \ref{H:2.8} and fix $0\le s<T$ and $a\ge0$. We denote by $\{\cG_t\}_{t\in[s,T]}$ the filtration with $\cG_t=\cF^a_{t-s}$. Constants denoted by $C$ depend only on $T$, $c_0$, $\kappa$, $\nu$ and $d$, and may change from line to line. In particular they do not depend on $(s,a)$.

\subsection{Shifting the state process and the controls}\label{SS:3.1}

\begin{lemma}\label{L:3.1}
Let $a\ge0$ and $t_0>0$. Put
\[
B'_r:=B_{L_{(t_0-a)^+}+r}-B_{L_{(t_0-a)^+}},\qquad S'_r:=S_{L_{(t_0-a)^+}+r}-S_{L_{(t_0-a)^+}},\qquad L'_t:=\inf\{r>0:S'_r>t\}.
\]
Then the pair $(B',S')$ has the same law as $(B,S)$ and is independent of $\cF^a_{t_0}$, and for all $t\ge0$,
\begin{equation}\label{e:3.1}
X^a_{t_0+t}-X^a_{t_0}=B'_{L'_{(t-R^a_{t_0})^+}},\qquad R^a_{t_0+t}=R^a_{t_0}+S'_{L'_{(t-R^a_{t_0})^+}}-t ,
\end{equation}
and $L_{(t_0+t-a)^+}=L_{(t_0-a)^+}+L'_{(t-R^a_{t_0})^+}$.
In other words, if $\Gamma(r;B,S)$ denotes the process $\wt X^r$ defined from $(B,S)$ by \eqref{e:1.3}, then
$\bigl(X^a_{t_0+t}-X^a_{t_0},\,R^a_{t_0+t}\bigr)_{t\ge0}=\Gamma(R^a_{t_0};B',S')$.
\end{lemma}

The Markov property of $\wt X^a$ gives only the conditional law of the future. Lemma \ref{L:3.1} gives more: after time $t_0$, the process $\wt X^a$ is a function of $\wt X^a_{t_0}$ and of the pair $(B',S')$, which is independent of $\cF^a_{t_0}$ and has the law of $(B,S)$.

\begin{proof}
The identities \eqref{e:3.1} are the identity (3.3) in the proof of \cite[Theorem 3.1]{ZhangChen2023} with $R_0$ and $t$ there replaced by $a$ and $t_0$. That proof is written for $m=1$ and applies verbatim to $m\ge1$. We next prove the identity for $L$. If $t_0<a$, then $L_{(t_0-a)^+}=0$, $L'=L$ and $R^a_{t_0}=a-t_0$, and the identity holds. If $t_0\ge a$, then $S_{L_{t_0-a}}=t_0-a+R^a_{t_0}$. Hence $L_{t_0+t-a}=L_{t_0-a}$ for $t<R^a_{t_0}$, and $L_{t_0+t-a}=L_{t_0-a}+L'_{t-R^a_{t_0}}$ for $t\ge R^a_{t_0}$. It remains to prove the statement on the law and the independence. Let $\{\mathcal G^{B,S}_r\}_{r\ge0}$ be the natural augmented filtration of the L\'evy process $(B,S)$, in the notation of \cite{ZhangChenMRT}. It is right-continuous; see \cite[Chapter I, Theorem 31]{Protter}. The identity $\{L_t<r\}=\bigcup_{q\in\mathbb Q,\,q<r}\{S_q>t\}$ shows that for every $\varepsilon\ge0$ the time $L_{(t_0+\varepsilon-a)^+}$ is a stopping time of $\{\mathcal G^{B,S}_r\}$. By the continuity of $L$, $L_{(t_0+\varepsilon-a)^+}\downarrow L_{(t_0-a)^+}$ as $\varepsilon\downarrow0$. For $r\le t_0+\varepsilon$ we have $L_{(r-a)^+}\le L_{(t_0+\varepsilon-a)^+}$, so $X^a_r$ and $R^a_r$ are $\mathcal G^{B,S}_{L_{(t_0+\varepsilon-a)^+}}$-measurable. Hence $\cF^{a,0}_{t_0+\varepsilon}\subset\mathcal G^{B,S}_{L_{(t_0+\varepsilon-a)^+}}$ for every $\varepsilon>0$, and $\cF^a_{t_0}\subset\bigcap_{\varepsilon>0}\mathcal G^{B,S}_{L_{(t_0+\varepsilon-a)^+}}$, because $\cN\subset\mathcal G^{B,S}_{L_{(t_0+\varepsilon-a)^+}}$. Let $A\in\bigcap_{\varepsilon>0}\mathcal G^{B,S}_{L_{(t_0+\varepsilon-a)^+}}$ and $r>0$. Then $A\cap\{L_{(t_0-a)^+}<r\}=\bigcup_{n\ge1}\bigl(A\cap\{L_{(t_0+1/n-a)^+}<r\}\bigr)\in\mathcal G^{B,S}_r$, so $A$ belongs to $\mathcal G^{B,S}_{L_{(t_0-a)^+}+}:=\{A':\ A'\cap\{L_{(t_0-a)^+}<r\}\in\mathcal G^{B,S}_r\text{ for all }r>0\}$, which equals $\mathcal G^{B,S}_{L_{(t_0-a)^+}}$ by right-continuity of $\{\mathcal G^{B,S}_r\}$. Therefore $\cF^a_{t_0}\subset\mathcal G^{B,S}_{L_{(t_0-a)^+}}$; compare \cite[Section 3]{ZC}. By the strong Markov property of the L\'evy process $(B,S)$ at the stopping time $L_{(t_0-a)^+}$, the pair $(B',S')$ has the law of $(B,S)$ and is independent of $\mathcal G^{B,S}_{L_{(t_0-a)^+}}$, hence of $\cF^a_{t_0}$.
\end{proof}

We next recall the functional representation of progressively measurable processes. Let $\bD:=\bD([0,T];\RR^{m+1})$ be the space of right-continuous functions with left limits on $[0,T]$ with values in $\RR^{m+1}$. Let $\cB_t$ be the $\sigma$-field on $\bD$ generated by the coordinate maps $\phi\mapsto\phi(r)$, $r\in[0,t]$, and let $\cB_{t+}:=\bigcap_{r>t}\cB_r$. A function $\eta:[0,T]\times\bD\to U$ is called $\{\cB_{t+}\}$-progressively measurable if its restriction to $[0,t]\times\bD$ is $\cB([0,t])\otimes\cB_{t+}$-measurable for every $t$, where $\cB([0,t])$ is the Borel $\sigma$-field on $[0,t]$. For $\phi\in\bD$ and $t\in[0,T]$ we write $\phi_{\cdot\wedge t}$ for the path stopped at $t$.

\begin{lemma}[Functional representation]\label{L:3.2}
Let $(\Omega,\cF,\PP)$ be a complete probability space, let $\xi$ be an $\RR^{m+1}$-valued process with right-continuous paths with left limits, and let $\{\cF^\xi_t\}_{t\ge0}$ be its natural augmented filtration, defined as in Subsection \ref{SS:2.1} with $\wt X^a$ replaced by $\xi$. Let $A=\{A_t\}_{t\in[0,T]}$ be a continuous and strictly increasing $\{\cF^\xi_t\}$-adapted process with $A_0=0$.
\begin{enumerate}
\item[(i)] If $\varphi:[0,T]\times\Omega\to U$ is $\{\cF^\xi_t\}_{t\in[0,T]}$-progressively measurable, then there is a $\{\cB_{t+}\}_{t\in[0,T]}$-progressively measurable $\eta:[0,T]\times\bD\to U$ such that for $\PP$-almost every $\omega$, $\varphi(t,\omega)=\eta\bigl(t,\xi_{\cdot\wedge t}(\omega)\bigr)$ for $\dd A_t(\omega)$-almost every $t\in[0,T]$.
\item[(ii)] Conversely, if $\eta:[0,T]\times\bD\to U$ is $\{\cB_{t+}\}_{t\in[0,T]}$-progressively measurable, then $(t,\omega)\mapsto\eta\bigl(t,\xi_{\cdot\wedge t}(\omega)\bigr)$ is $\{\cF^\xi_t\}_{t\in[0,T]}$-progressively measurable.
\end{enumerate}
\end{lemma}

\begin{proof}
Let $\xi$, $\{\cF^\xi_t\}$ and $A$ be as in the statement, and let $\cF^{\xi,0}_t:=\sigma(\xi_r:r\le t)$.

(i) Let $\varphi$ be $\{\cF^\xi_t\}$-progressively measurable. We first replace $\varphi$ by a predictable process. Applying the function $\arctan$ to each coordinate of $\varphi$, we may assume that $\varphi$ is bounded, and we may treat each coordinate separately. Thus let $\varphi$ be real-valued and bounded. The process $Y_t:=\int_0^t\varphi(r)\dd A_r$ is continuous and $\{\cF^\xi_t\}$-adapted. For $n\ge1$ the process
\[
\varphi_n(t):=\frac{Y_t-Y_{(t-1/n)^+}}{A_t-A_{(t-1/n)^+}},\qquad t\in(0,T],
\]
is continuous and $\{\cF^\xi_t\}$-adapted, and so it is predictable. By the Lebesgue differentiation theorem, applied after the change of variables $t\mapsto A_t(\omega)$, we have for $\PP$-almost every $\omega$ that $\lim_{n\to\infty}\varphi_n(t,\omega)=\varphi(t,\omega)$ for $\dd A_t(\omega)$-almost every $t$. Hence $\varphi$ agrees in this sense with the $\{\cF^\xi_t\}$-predictable process $\limsup_{n\to\infty}\varphi_n$.

We next remove the augmentation. The $\{\cF^\xi_t\}$-predictable $\sigma$-field on $(0,T]\times\Omega$ is generated by the sets $(r,t]\times D$ with $0\le r<t\le T$ and $D\in\cF^\xi_r$. For $n>1/(t-r)$ there is a set $D_n\in\cF^{\xi,0}_{r+1/n}$ that differs from $D$ by a $\PP$-null set. Outside a $\PP$-null set, $\ind_{(r,t]\times D}$ is the limit of $\ind_{(r+1/n,t]\times D_n}$ as $n\to\infty$. By a monotone class argument, every $\{\cF^\xi_t\}$-predictable process agrees outside a $\PP$-null set, for all $t\in(0,T]$, with an $\{\cF^{\xi,0}_t\}$-predictable process.

Finally we pass to the path space. For $D\in\cF^{\xi,0}_r$ there is $\Lambda\in\cB_r$ with $D=\{\xi\in\Lambda\}$, and for $v\in(r,t]$ we have $\ind_\Lambda(\xi)=\ind_\Lambda(\xi_{\cdot\wedge v})$. By a monotone class argument, every $\{\cF^{\xi,0}_t\}$-predictable process is of the form $\eta(t,\xi_{\cdot\wedge t})$, $t\in(0,T]$, with a $\{\cB_t\}$-predictable function $\eta$. We put $\eta:=u_0$ with a fixed $u_0\in U$ at $t=0$ and at all points where the values of $\eta$ are not in $U$. The function $\eta$ has the required properties.

(ii) For every $t$, the map $(r,\omega)\mapsto(r,\xi_{\cdot\wedge r}(\omega))$ from $[0,t]\times\Omega$ to $[0,t]\times\bD$ is measurable from $\cB([0,t])\otimes\cF^{\xi,0}_t$ to $\cB([0,t])\otimes\cB_{t+\varepsilon}$ for every $\varepsilon>0$, since the stopped path at time $r\le t$ depends only on the coordinates up to time $r$. This gives (ii).
\end{proof}

For $\kappa=0$ it is essential that the equality in Lemma \ref{L:3.2}(i) holds almost everywhere with respect to $\dd A_t$ for a suitable process $A$, and not only with respect to $\dd t$. The stochastic integral and the integral of $b_2$ in \eqref{e:2.6} and the running cost $f_2$ depend on the values of the control $\dd L_{(t-s-a)^+}$-almost everywhere, and $\dd L_{(t-s-a)^+}$ is singular with respect to $\dd t$. We use Lemma \ref{L:3.2}(i) with $\xi=\wt X^a$ and $A_t=t+L_{(t-a)^+}$, which is $\{\cF^a_t\}$-adapted by Lemma \ref{L:2.4}.

Let $u\in\cU_a[s,T]$ and let $\eta$ be the function given by Lemma \ref{L:3.2} for $\varphi(t):=u(t+s)$, $\xi:=\wt X^a$ and $A_t:=t+L_{(t-a)^+}$. The process $\wt u(t):=\eta(t-s,\wt X^a_{\cdot\wedge(t-s)})$ is $\{\cG_t\}$-progressively measurable. For $\PP$-almost every $\omega$ it agrees with $u$ for almost every $t\in[s,T]$ with respect to $\dd t+\dd L_{(t-s-a)^+}$. Hence $x^{\wt u,s,y,a}=x^{u,s,y,a}$ almost surely and $J(s,y,a,\wt u)=J(s,y,a,u)$. Replacing $u$ by $\wt u$, we assume from now on that every admissible control has the form
\begin{equation}\label{e:3.2}
u(t,\omega)=\eta\bigl(t-s,\wt X^a_{\cdot\wedge(t-s)}(\omega)\bigr)\qquad\text{for all }(t,\omega)\in[s,T]\times\Omega ,
\end{equation}
and we call $\eta$ a \emph{representation} of $u$. The representation is a function on the path space. It can therefore be evaluated on any process with values in $\RR^{m+1}$, on any probability space.

By Remark \ref{R:2.7}(ii), the restriction of an admissible control to a later time interval is in general not admissible. The next lemma shows how to regard it as an admissible control after conditioning on $\cG_{\bar s}$. The same pair $(B',S')$ is used for all values of the overshoot.

\begin{lemma}[Conditioning at an intermediate time]\label{L:3.3}
Let $u\in\cU_a[s,T]$ have the representation $\eta$, let $y\in\RR^d$, $x:=x^{u,s,y,a}$ and $\bar s\in(s,T)$. Put $\rho:=R^a_{\bar s-s}$, and let $(B',S')$ and $L'$ be as in Lemma \ref{L:3.1} with $t_0=\bar s-s$. For $r\ge 0$ let $\bar X^{(r)}:=\Gamma(r;B',S')$. For $\omega\in\Omega$ and $\phi\in\bD$ define the concatenated path $\Lambda_\omega(\phi)$ by
\[
\Lambda_\omega(\phi)(w):=\begin{cases}\wt X^a_w(\omega),& w<\bar s-s,\\[2pt]
\bigl(\phi^{(1)}(w-\bar s+s)+X^a_{\bar s-s}(\omega),\ \phi^{(2)}(w-\bar s+s)\bigr),& w\ge\bar s-s ,\end{cases}
\]
where $\phi=(\phi^{(1)},\phi^{(2)})$ with $\phi^{(1)}$ $\RR^m$-valued and $\phi^{(2)}$ real-valued, and define, for $t\in[\bar s,T]$ and $\omega'\in\Omega$,
\begin{equation}\label{e:3.3}
\bar u_\omega(t,\omega'):=\eta\bigl(t-s,\ \Lambda_\omega\bigl(\bar X^{(\rho(\omega))}(\omega')\bigr)_{\cdot\wedge(t-s)}\bigr).
\end{equation}
Then the following statements hold.
\begin{enumerate}
\item[(i)] For every $\omega\in\Omega$, $(\Omega,\cF,\PP,\bar X^{(\rho(\omega))},\bar u_\omega)$ belongs to $\cU_{\rho(\omega)}[\bar s,T]$.
\item[(ii)] For $\PP$-almost every $\omega$,
\begin{equation}\label{e:3.4}
\begin{aligned}
\EE\Bigl[\int_{\bar s}^T f_1\bigl(t,x(t),u(t)\bigr)\dd t&+\int_{\bar s}^T f_2\bigl(t,x(t),u(t)\bigr)\dd L_{(t-s-a)^+}+h\bigl(x(T)\bigr)\ \Big|\ \cG_{\bar s}\Bigr](\omega)\\
&=J\bigl(\bar s,\,x(\bar s,\omega),\,\rho(\omega),\,\bar u_\omega\bigr).
\end{aligned}
\end{equation}
\end{enumerate}
\end{lemma}

\begin{proof}
(i) By Lemma \ref{L:3.1}, $(B',S')$ has the law of $(B,S)$, so $\bar X^{(r)}$ is the process $\wt X^{r}$ of Definition \ref{D:2.6}(i) defined from $(B',S')$, for every deterministic $r\ge0$. Fix $\omega$ and put $r:=\rho(\omega)$. For $w\ge0$ and $\phi\in\bD$ let $\wt\eta_\omega(w,\phi):=\eta\bigl(w+\bar s-s,\ \Lambda_\omega(\phi)_{\cdot\wedge(w+\bar s-s)}\bigr)$, so that $\bar u_\omega(t,\omega')=\wt\eta_\omega\bigl(t-\bar s,\bar X^{(r)}_{\cdot\wedge(t-\bar s)}(\omega')\bigr)$. The stopped path $\Lambda_\omega(\phi)_{\cdot\wedge(w+\bar s-s)}$ depends on $\phi$ only through its coordinates up to time $w$, and $\eta$ is $\{\cB_{t+}\}$-progressively measurable. Hence $\wt\eta_\omega$ is $\{\cB_{t+}\}$-progressively measurable, and Lemma \ref{L:3.2}(ii), applied to $\xi:=\bar X^{(r)}$, shows that $\bar u_\omega$ is progressively measurable for the natural augmented filtration of $\bar X^{(r)}$, shifted to $[\bar s,T]$.

(ii) By Lemma \ref{L:3.1}, $\wt X^a_{\bar s-s+w}=\Lambda_\omega(\bar X^{(\rho)})(\bar s-s+w)$ for $w\ge0$, where $\bar X^{(\rho)}:=\Gamma(\rho;B',S')$. Hence by \eqref{e:3.2}, for $t\in[\bar s,T]$,
\[
u(t,\omega)=\eta\bigl(t-s,\Lambda_\omega(\bar X^{(\rho(\omega))}(\omega))_{\cdot\wedge(t-s)}\bigr)=\bar u_\omega(t,\omega) .
\]
On $[\bar s,T]$ the state process $x$ solves \eqref{e:2.6} with initial value $x(\bar s)$ at time $\bar s$, with this control, and with the martingale $M_t=X^a_{t-s}=X^a_{\bar s-s}+B'_{L'_{(t-\bar s-\rho)^+}}$. Moreover, $\dd L_{(t-s-a)^+}=\dd L'_{(t-\bar s-\rho)^+}$ on $[\bar s,T]$ by Lemma \ref{L:3.1}. The solution of a Lipschitz equation is the limit in probability of its Picard iterates, and each iterate is a measurable function of the initial value, of the control and of the driving processes. This includes the stochastic integrals with respect to $M$: approximate the integrand by simple processes and pass to an almost surely convergent subsequence. The same applies to the integrals with respect to $\bar X^{(r),(1)}$ in the natural augmented filtration of $\bar X^{(r)}$, since both integrals coincide for simple integrands. Hence there is a measurable map $\Xi$ such that, almost surely, $x|_{[\bar s,T]}=\Xi\bigl(x(\bar s),\rho,\wt X^a_{\cdot\wedge(\bar s-s)},B',S'\bigr)$, and for deterministic $(y,r,\phi')$ the process $\Xi(y,r,\phi',B',S')$ is the state process of the admissible control $(\Omega,\cF,\PP,\bar X^{(r)},\bar u_{\phi'})$ started at $y$ at time $\bar s$, where $\bar u_{\phi'}$ is defined by \eqref{e:3.3} with the path of $\wt X^a$ before time $\bar s-s$ replaced by the fixed path $\phi'$. The integral of $f_2$ in \eqref{e:3.4} is the one in the cost functional of the problem that starts at time $\bar s$ with the initial overshoot $\rho$ and with $(B',S')$ in place of $(B,S)$. The triple $(x(\bar s),\rho,\wt X^a_{\cdot\wedge(\bar s-s)})$ is $\cG_{\bar s}$-measurable and $(B',S')$ is independent of $\cG_{\bar s}$ by Lemma \ref{L:3.1}. Therefore the conditional expectation in \eqref{e:3.4} equals the expectation with $(x(\bar s),\rho,\wt X^a_{\cdot\wedge(\bar s-s)})$ fixed at its value at $\omega$, which is the right-hand side of \eqref{e:3.4}.
\end{proof}

The argument in the proof of (ii) also shows that $J(s,y,a,u)$ depends on the admissible control only through the representation $\eta$ of $u$, because the law of $(B,S)$ is the same on every probability space in Definition \ref{D:2.6}. For $\PP$-almost every $\omega$, two representations of the same control agree for almost every $t$ with respect to $\dd t+\dd L_{(t-s-a)^+}$. By Lemma \ref{L:3.1} and the Tonelli theorem, for $\PP$-almost every $\omega$ the controls $\bar u_\omega$ defined from two representations then agree, $\PP$-almost surely, for almost every $t\in[\bar s,T]$ with respect to $\dd t+\dd L'_{(t-\bar s-\rho(\omega))^+}$, so the right-hand side of \eqref{e:3.4} does not depend on the choice of the representation.

\subsection{Moment estimates}\label{SS:3.2}

Throughout this subsection we write
\[
\mathcal A_r:=r-s+L_{(r-s-a)^+},\qquad r\in[s,T].
\]
The process $\mathcal A$ is continuous, nondecreasing and $\{\cG_r\}$-adapted, with $\mathcal A_s=0$ and $\mathcal A_T\le T+L_T$. By Lemma \ref{L:2.4}, the martingale $M$ in \eqref{e:2.6} satisfies $\dd\langle M^i,M^j\rangle_r=\delta_{ij}\dd L_{(r-s-a)^+}$. For $\kappa=0$ the measure $\dd L_{(r-s-a)^+}$ is not dominated by a multiple of $\dd r$, so the Gronwall inequality in the time $r$ is not available. Instead, we multiply by $e^{-K\mathcal A_r}$ with a suitable constant $K$; see \cite[Lemma 2.6]{ZhangChenSMPg} for a related estimate.

\begin{lemma}[Moment estimates]\label{L:3.4}
Let $p\ge2$. There is a constant $C_p=C(p,d,T,c_0,\kappa,\nu)$ such that for all $y\in\RR^d$, $u\in\cU_a[s,T]$ and $t\in[s,T]$,
\begin{equation}\label{e:3.5}
\begin{gathered}
\EE\Bigl[\sup_{r\in[s,t]}\bigl|x^{u,s,y,a}(r)-y\bigr|^p\Bigr]\le C_p\,(1+|y|^p)\,\fm(t-s)^{p},\\
\EE\Bigl[\sup_{r\in[s,T]}\bigl|x^{u,s,y,a}(r)\bigr|^p\Bigr]\le C_p\,(1+|y|^p).
\end{gathered}
\end{equation}
Moreover, for $s\le t\le t'\le T$,
\begin{equation}\label{e:3.5b}
\EE\Bigl[\sup_{r\in[t,t']}\bigl|x^{u,s,y,a}(r)-x^{u,s,y,a}(t)\bigr|^p\Bigr]\le C_p\,(1+|y|^p)\,\fm(t'-t)^{p}.
\end{equation}
\end{lemma}

\begin{proof}
Let Hypothesis \ref{H:2.8} hold and write $x:=x^{u,s,y,a}$.

(i) We first prove that for every $q\ge2$, with $K_q:=2qc_0+2q(q-1)c_0^2$, the process
\[
Y_r:=e^{-K_q\mathcal A_r}\bigl(1+|x(r)|^q\bigr),\qquad r\in[s,T],
\]
is a supermartingale for $\{\cG_r\}$, and that
\begin{equation}\label{e:3.5c}
\EE\Bigl[\sup_{r\in[s,T]}Y_r^{1/2}\Bigr]\le2\bigl(1+|y|^q\bigr)^{1/2} .
\end{equation}
The function $g(z):=|z|^q$ on $\RR^d$ is twice continuously differentiable, $Dg(z)=q|z|^{q-2}z$, and $\zeta\cdot D^2g(z)\zeta\le q(q-1)|z|^{q-2}|\zeta|^2$ for all $\zeta\in\RR^d$. By the It\^o formula and Lemma \ref{L:2.4},
\begin{align*}
|x(r)|^q={}&|y|^q+\int_s^rq|x(v)|^{q-2}x(v)\cdot b_1\,\dd v+\int_s^rq|x(v)|^{q-2}x(v)\cdot b_2\dd L_{(v-s-a)^+}\\
&+\frac12\int_s^r\tr\bigl(\sigma\sigma^{\trp} D^2g(x(v))\bigr)\dd L_{(v-s-a)^+}+N_r ,
\end{align*}
where $b_1$, $b_2$ and $\sigma$ are evaluated at $(v,x(v),u(v))$ and $N$ is a continuous local martingale with $N_s=0$. By Hypothesis \ref{H:2.8}, $|b_1|$, $|b_2|$ and $|\sigma|$ are at most $c_0(1+|x(v)|)$. Hence $q|x|^{q-1}|b_i|\le2qc_0(1+|x|^q)$ for $i=1,2$ and $\frac12\tr(\sigma\sigma^{\trp} D^2g(x))\le\frac12q(q-1)|x|^{q-2}|\sigma|^2\le2q(q-1)c_0^2(1+|x|^q)$. Integration by parts therefore gives
\[
Y_r=1+|y|^q+\int_s^re^{-K_q\mathcal A_v}\dd N_v-\Upsilon_r ,\qquad r\in[s,T],
\]
with a continuous nondecreasing adapted process $\Upsilon$ with $\Upsilon_s=0$. Since $Y\ge0$, the continuous local martingale $\int_s^\cdot e^{-K_q\mathcal A_v}\dd N_v$ is bounded from below by $-(1+|y|^q)$. By the Fatou lemma it is a supermartingale, and so is $Y$. The maximal inequality for nonnegative supermartingales gives $\PP(\sup_{r\in[s,T]}Y_r\ge\lambda)\le(1+|y|^q)/\lambda$ for $\lambda>0$, and
\[
\EE\Bigl[\sup_{r\in[s,T]}Y_r^{1/2}\Bigr]=\int_0^\infty\PP\Bigl(\sup_{r\in[s,T]}Y_r>\lambda^2\Bigr)\dd\lambda\le\int_0^\infty\min\bigl\{1,(1+|y|^q)\lambda^{-2}\bigr\}\dd\lambda=2\bigl(1+|y|^q\bigr)^{1/2} .
\]

(ii) We next prove the second estimate in \eqref{e:3.5}. Let $q:=4p$ and let $Y$ be as in (i). Then $\sup_{r\in[s,T]}|x(r)|^p\le e^{K_q\mathcal A_T/4}\sup_{r\in[s,T]}Y_r^{1/4}$. By the Cauchy--Schwarz inequality, \eqref{e:3.5c} and $\mathcal A_T\le T+L_T$,
\[
\EE\Bigl[\sup_{r\in[s,T]}|x(r)|^p\Bigr]\le\Bigl(\EE\bigl[e^{K_q(T+L_T)/2}\bigr]\Bigr)^{1/2}\Bigl(2\bigl(1+|y|^{4p}\bigr)^{1/2}\Bigr)^{1/2}\le C_p\,(1+|y|^p) ,
\]
where the first factor is finite by Lemma \ref{L:2.2}(vi).

(iii) We finally prove \eqref{e:3.5b}; the first estimate in \eqref{e:3.5} is the case $t=s$. Let $s\le t\le t'\le T$ and put $x^*:=\sup_{v\in[s,T]}|x(v)|$. For $r\in[t,t']$ we have $x(r)-x(t)=\int_t^rb_1\,\dd v+\int_t^rb_2\dd L_{(v-s-a)^+}+\int_t^r\sigma\,\dd M_v$, and $|b_1|$, $|b_2|$ and $|\sigma|$ are at most $c_0(1+x^*)$. By the Burkholder--Davis--Gundy inequality for $\RR^d$-valued continuous martingales, there is a constant $C$, which depends only on $p$ and $d$, such that
\[
\EE\Bigl[\sup_{r\in[t,t']}|x(r)-x(t)|^p\Bigr]\le Cc_0^p\,\EE\Bigl[(1+x^*)^p\Bigl((t'-t)^p+\ell^p+\ell^{p/2}\Bigr)\Bigr],\qquad\ell:=L_{(t'-s-a)^+}-L_{(t-s-a)^+} .
\]
The random variable $\ell$ is an increment of $L$ over an interval of length at most $t'-t$. By the Cauchy--Schwarz inequality, part (ii) with $2p$ in place of $p$, and Lemma \ref{L:2.2}(v), the right-hand side is at most $C_p(1+|y|^p)\bigl((t'-t)^p+\bigl(\EE[L_{t'-t}]\bigr)^{p}+\bigl(\EE[L_{t'-t}]\bigr)^{p/2}\bigr)$. Since $(t'-t)^p\le T^{p/2}(t'-t)^{p/2}$ and $\EE[L_{t'-t}]\le\EE[L_T]$, this gives \eqref{e:3.5b}.
\end{proof}

\begin{lemma}[Linear growth]\label{L:3.5}
The cost $J(s,y,a,u)$ is finite, and there is a constant $C$ such that $|J(s,y,a,u)|\le C(1+|y|)$ and $|J(s,y,a,u)-h(y)|\le C(1+|y|)\,\fm(T-s)$ for all $y\in\RR^d$ and $u\in\cU_a[s,T]$. Consequently $|V(s,y,a)|\le C(1+|y|)$.
\end{lemma}

\begin{proof}
By Hypothesis \ref{H:2.8}, $|f_1(t,x,u)|$, $|f_2(t,x,u)|$ and $|h(x)|$ are at most $c_0(1+|x|)$. Hence
\[
|J(s,y,a,u)|\le c_0\,\EE\Bigl[(T+L_T+1)\Bigl(1+\sup_{r\in[s,T]}|x^{u,s,y,a}(r)|\Bigr)\Bigr],
\]
and the Cauchy--Schwarz inequality, Lemma \ref{L:3.4} with $p=2$ and Lemma \ref{L:2.2}(vi) give the first estimate. Similarly, $|J(s,y,a,u)-h(y)|$ is at most
\[
c_0\,\EE\Bigl[\bigl(T-s+L_{(T-s-a)^+}\bigr)\Bigl(1+\sup_{r\in[s,T]}|x^{u,s,y,a}(r)|\Bigr)\Bigr]+c_0\,\EE\bigl|x^{u,s,y,a}(T)-y\bigr|,
\]
and the second estimate follows from the Cauchy--Schwarz inequality, Lemma \ref{L:3.4}, Lemma \ref{L:2.2}(v) and $\fm(T-s)^2\le\fm(T)\,\fm(T-s)$.
\end{proof}

\begin{proposition}\label{P:3.6}
There is a constant $C$ such that for all $y,\bar y\in\RR^d$ and $u\in\cU_a[s,T]$,
\begin{equation}\label{e:3.6}
\EE\Bigl[\sup_{t\in[s,T]}\bigl|x^{u,s,y,a}(t)-x^{u,s,\bar y,a}(t)\bigr|^2\Bigr]\le C|y-\bar y|^2 ,
\end{equation}
\begin{equation}\label{e:3.7}
|J(s,y,a,u)-J(s,\bar y,a,u)|\le C|y-\bar y|,\qquad|V(s,y,a)-V(s,\bar y,a)|\le C|y-\bar y| .
\end{equation}
More generally, let $x:=x^{u,s,y,a}$, $e\ge0$, $t_1\in(s,T]$ and $z_0\in\RR^d$, and let $z$ be a continuous $\{\cG_r\}$-adapted process on $[s,t_1]$ of the form
\[
z(r)=z_0+\int_s^r\wh b_1(v)\dd v+\int_s^r\wh b_2(v)\dd L_{(v-s-a)^+}+\int_s^r\wh\sigma_v\dd M_v ,
\]
where $\wh b_1$, $\wh b_2$ and $\wh\sigma$ are progressively measurable processes with values in $\RR^d$, $\RR^d$ and $\RR^{d\times m}$ such that
\[
\sum_{i=1}^2\bigl|\wh b_i(v)-b_i(v,x(v),u(v))\bigr|+\bigl|\wh\sigma_v-\sigma(v,x(v),u(v))\bigr|\le3c_0\bigl(e+|z(v)-x(v)|\bigr)\qquad\text{for all }v\in[s,t_1].
\]
Then
\begin{equation}\label{e:3.7b}
\EE\Bigl[\sup_{r\in[s,t_1]}|z(r)-x(r)|^2\Bigr]\le C\bigl(e^2+|z_0-y|^2\bigr).
\end{equation}
\end{proposition}

\begin{proof}
Let Hypothesis \ref{H:2.8} hold. We first prove \eqref{e:3.7b}. Let $x$, $z$, $e$, $t_1$ and $z_0$ be as in the statement, and put $\Delta(r):=z(r)-x(r)$ and $G(r):=(e^2+|\Delta(r)|^2)^4$ for $r\in[s,t_1]$. The function $g(\zeta):=(e^2+|\zeta|^2)^4$ on $\RR^d$ satisfies $|Dg(\zeta)|\le8(e^2+|\zeta|^2)^{7/2}$ and $\zeta'\cdot D^2g(\zeta)\zeta'\le56(e^2+|\zeta|^2)^3|\zeta'|^2$. By assumption, $|\wh b_1-b_1|+|\wh b_2-b_2|+|\wh\sigma-\sigma|\le3\sqrt2\,c_0(e^2+|\Delta(v)|^2)^{1/2}$ at every time $v$. The It\^o formula therefore gives, as in part (i) of the proof of Lemma \ref{L:3.4}, that $e^{-K\mathcal A_r}G(r)$, $r\in[s,t_1]$, is a nonnegative supermartingale, where $K:=24\sqrt2\,c_0+504c_0^2$, and that
\[
\EE\Bigl[\sup_{r\in[s,t_1]}\bigl(e^{-K\mathcal A_r}G(r)\bigr)^{1/2}\Bigr]\le2\,G(s)^{1/2}=2\bigl(e^2+|z_0-y|^2\bigr)^2 .
\]
Since $|\Delta(r)|^2\le G(r)^{1/4}\le e^{K\mathcal A_T/4}\bigl(e^{-K\mathcal A_r}G(r)\bigr)^{1/4}$, the Cauchy--Schwarz inequality and Lemma \ref{L:2.2}(vi) give
\[
\EE\Bigl[\sup_{r\in[s,t_1]}|\Delta(r)|^2\Bigr]\le\Bigl(\EE\bigl[e^{K(T+L_T)/2}\bigr]\Bigr)^{1/2}\Bigl(2\bigl(e^2+|z_0-y|^2\bigr)^2\Bigr)^{1/2}=C\bigl(e^2+|z_0-y|^2\bigr),
\]
which is \eqref{e:3.7b}.

By the Lipschitz continuity of $b_1$, $b_2$ and $\sigma$ in $x$, the process $z:=x^{u,s,\bar y,a}$ satisfies the assumptions of \eqref{e:3.7b} with $e=0$, $t_1=T$ and $z_0=\bar y$. This gives \eqref{e:3.6}. Write $x:=x^{u,s,y,a}$ and $\bar x:=x^{u,s,\bar y,a}$. By the Lipschitz continuity of $f_1$, $f_2$ and $h$, the Cauchy--Schwarz inequality, Lemma \ref{L:2.2}(vi) and \eqref{e:3.6}, $|J(s,y,a,u)-J(s,\bar y,a,u)|\le c_0\,\EE[(T+L_T+1)\sup_{t\in[s,T]}|x(t)-\bar x(t)|]\le C|y-\bar y|$. Hence
\[
J(s,\bar y,a,u)-C|y-\bar y|\le J(s,y,a,u)\le J(s,\bar y,a,u)+C|y-\bar y| ,
\]
and taking the infimum over $u\in\cU_a[s,T]$ gives $V(s,\bar y,a)-C|y-\bar y|\le V(s,y,a)\le V(s,\bar y,a)+C|y-\bar y|$.
\end{proof}

\subsection{Dependence on the overshoot}\label{SS:3.3}

The next lemma compares the cost of a control with the cost of its time-shifted version. Since $b_1$, $b_2$ and $\sigma$ depend on $t$, the process $x^{\bar u,s,y,\bar a}(\cdot+\delta)$ is not a solution of the original state equation, and the time shift has to be taken into account in the coefficients. Recall from \eqref{e:3.2} that every admissible control $u\in\cU_a[s,T]$ is written as $u(t)=\eta(t-s,\wt X^a_{\cdot\wedge(t-s)})$ with a representation $\eta$. Let $\gamma_a\in\bD$ denote the constant path with value $(0,a)$. Since $\wt X^a_0=(0,a)$, the value $u(s)=\eta(0,\gamma_a)$ is deterministic.

\begin{lemma}[Time shift of controls]\label{L:3.7}
Let $0\le a<\bar a$ and $\delta:=\bar a-a\le T$. Let $u\in\cU_a[s,T]$ and $\wt u\in\cU_{\bar a}[s,T]$ be admissible controls on the same probability space and with the same pair $(B,S)$, so that $\wt X^a=(X^a,R^a)$ and $\wt X^{\bar a}=(X^{\bar a},R^{\bar a})$ are the processes of Subsection \ref{SS:2.1} with the initial overshoots $a$ and $\bar a$. Define
\begin{equation}\label{e:3.8}
\bar u(t):=\begin{cases}u(s),&t\in[s,s+\delta),\\ u(t-\delta),&t\in[s+\delta,T],\end{cases}
\qquad\qquad
u_1(t):=\wt u\bigl((t+\delta)\wedge T\bigr),\quad t\in[s,T].
\end{equation}
Then $\bar u\in\cU_{\bar a}[s,T]$ and $u_1\in\cU_a[s,T]$, and there is a constant $C$ such that for all $y\in\RR^d$,
\begin{equation}\label{e:3.9}
\begin{gathered}
|J(s,y,a,u)-J(s,y,\bar a,\bar u)|\le C(1+|y|)\,\fm(\delta),\\
|J(s,y,a,u_1)-J(s,y,\bar a,\wt u)|\le C(1+|y|)\,\fm(\delta) .
\end{gathered}
\end{equation}
If $\eta$ is a representation of $u$ in the sense of \eqref{e:3.2}, then $\bar u$ has the representation $\bar\eta(w,\phi):=\eta(0,\gamma_a)$ for $w<\delta$ and $\bar\eta(w,\phi):=\eta(w-\delta,\phi(\cdot+\delta)_{\cdot\wedge(w-\delta)})$ for $w\ge\delta$.
\end{lemma}

\begin{proof}
Let Hypothesis \ref{H:2.8} hold, and let $\wt X^a$ and $\wt X^{\bar a}$ be as in the statement.

(i) We first show that $\bar u\in\cU_{\bar a}[s,T]$ and $u_1\in\cU_a[s,T]$. By \eqref{e:1.3} and by $X^{\bar a}_t=B_{L_{(t-\bar a)^+}}$, we have $\wt X^{\bar a}_t=(0,\bar a-t)$ for $t\le\delta$ and $\wt X^{\bar a}_t=\wt X^a_{t-\delta}$ for $t\ge\delta$. Hence $\cF^{\bar a}_t=\cF^a_{(t-\delta)^+}$ for all $t\ge0$. Therefore $\bar u(t)=u(t-\delta)$ is $\cF^a_{t-\delta-s}=\cF^{\bar a}_{t-s}$-measurable for $t\ge s+\delta$, and $\bar u(t)=u(s)$ is deterministic for $t<s+\delta$, which shows $\bar u\in\cU_{\bar a}[s,T]$. Similarly, $u_1(t)=\wt u(t+\delta)$ is $\cF^{\bar a}_{t+\delta-s}=\cF^a_{t-s}$-measurable for $t\le T-\delta$. For $t>T-\delta$ the random variable $u_1(t)=\wt u(T)$ is measurable with respect to $\cF^{\bar a}_{T-s}=\cF^a_{(T-s-\delta)^+}\subset\cF^a_{t-s}$. This gives $u_1\in\cU_a[s,T]$. The formula for $\bar\eta$ follows from $\wt X^{\bar a}_{(\cdot+\delta)}=\wt X^a$.

(ii) We next prove the first estimate in \eqref{e:3.9}. If $\delta\ge T-s$, then both estimates in \eqref{e:3.9} follow from the second estimate of Lemma \ref{L:3.5}, because $\fm(T-s)\le\fm(\delta)$. Let $\delta<T-s$. Put $x:=x^{u,s,y,a}$ and $\bar x:=x^{\bar u,s,y,\bar a}$. On $[s,s+\delta]$ the process $L_{(t-s-\bar a)^+}$ and the martingale $B_{L_{(t-s-\bar a)^+}}$ vanish, so $\bar x$ solves $\bar x'(t)=b_1(t,\bar x(t),u(s))$ with $\bar x(s)=y$. By Hypothesis \ref{H:2.8} and the Gronwall inequality,
\begin{equation}\label{e:3.10}
\sup_{t\in[s,s+\delta]}|\bar x(t)-y|\le C(1+|y|)\delta .
\end{equation}
Put $z(t):=\bar x(t+\delta)$ for $t\in[s,T-\delta]$. Since $L_{(t+\delta-s-\bar a)^+}=L_{(t-s-a)^+}$, the process $z$ solves
\begin{align*}
z(t)={}&\bar x(s+\delta)+\int_s^t b_1\bigl(r+\delta,z(r),u(r)\bigr)\dd r+\int_s^t b_2\bigl(r+\delta,z(r),u(r)\bigr)\dd L_{(r-s-a)^+}\\
&+\int_s^t\sigma\bigl(r+\delta,z(r),u(r)\bigr)\dd B_{L_{(r-s-a)^+}}
\end{align*}
for $t\in[s,T-\delta]$.
Subtract \eqref{e:2.6} for $x$. The initial difference is bounded by \eqref{e:3.10}, and by Hypothesis \ref{H:2.8} the difference of each coefficient is bounded by $c_0\delta+c_0|z(r)-x(r)|$. The estimate \eqref{e:3.7b} with $e=\delta$, $t_1=T-\delta$ and $z_0=\bar x(s+\delta)$ gives
\begin{equation}\label{e:3.11}
\EE\Bigl[\sup_{t\in[s,T-\delta]}|z(t)-x(t)|^2\Bigr]\le C(1+|y|^2)\delta^2 .
\end{equation}
The running cost of $\bar u$ splits as
\begin{align*}
\int_s^T f_1(t,\bar x(t),\bar u(t))\dd t&=\int_s^{s+\delta}f_1(t,\bar x(t),u(s))\dd t+\int_s^{T-\delta}f_1\bigl(t+\delta,z(t),u(t)\bigr)\dd t ,\\
\int_s^T f_2(t,\bar x(t),\bar u(t))\dd L_{(t-s-\bar a)^+}&=\int_s^{T-\delta}f_2\bigl(t+\delta,z(t),u(t)\bigr)\dd L_{(t-s-a)^+} ,
\end{align*}
because $L_{(t-s-\bar a)^+}=0$ for $t\in[s,s+\delta]$. We first compare the costs that contain $f_2$. By Hypothesis \ref{H:2.8}, the Cauchy--Schwarz inequality, Lemma \ref{L:3.4}, \eqref{e:3.11} and Lemma \ref{L:2.2}(v) and (vi),
\begin{align*}
&\EE\Bigl|\int_s^Tf_2(t,x(t),u(t))\dd L_{(t-s-a)^+}-\int_s^{T-\delta}f_2\bigl(t+\delta,z(t),u(t)\bigr)\dd L_{(t-s-a)^+}\Bigr|\\
&\qquad\le c_0\,\EE\Bigl[\Bigl(1+\sup_{r\in[s,T]}|x(r)|\Bigr)\bigl(L_{(T-s-a)^+}-L_{(T-\delta-s-a)^+}\bigr)\Bigr]\\
&\qquad\quad+c_0\,\EE\Bigl[\Bigl(\delta+\sup_{r\in[s,T-\delta]}|z(r)-x(r)|\Bigr)L_T\Bigr]\\
&\qquad\le C(1+|y|)\bigl(\EE[L_\delta]+\delta\bigr)=C(1+|y|)\,\fm(\delta)^2\le C(1+|y|)\,\fm(T)\,\fm(\delta) .
\end{align*}
The preceding estimate, Hypothesis \ref{H:2.8}, Lemma \ref{L:3.4}, \eqref{e:3.10} and \eqref{e:3.11} give
\begin{align*}
&|J(s,y,a,u)-J(s,y,\bar a,\bar u)|
\le\EE\int_s^{s+\delta}|f_1(t,\bar x(t),u(s))|\dd t+\EE\int_{T-\delta}^T|f_1(t,x(t),u(t))|\dd t\\
&\qquad+\EE\int_s^{T-\delta}\bigl|f_1(t,x(t),u(t))-f_1(t+\delta,z(t),u(t))\bigr|\dd t\\
&\qquad+c_0\,\EE\bigl|x(T)-x(T-\delta)\bigr|+c_0\,\EE\bigl|x(T-\delta)-z(T-\delta)\bigr|+C(1+|y|)\,\fm(\delta)\\
&\le C(1+|y|)\delta+C(1+|y|)\delta+c_0T\bigl(\delta+C(1+|y|)\delta\bigr)+C(1+|y|)\,\fm(\delta)+C(1+|y|)\delta ,
\end{align*}
where we used $\bar x(T)=z(T-\delta)$ and \eqref{e:3.5b}. Since $\delta\le\sqrt T\,\fm(\delta)$, this gives the first estimate in \eqref{e:3.9}.

(iii) We now prove the second estimate in \eqref{e:3.9}. Put $\wt x:=x^{\wt u,s,y,\bar a}$ and $x_1:=x^{u_1,s,y,a}$. The process $\wt x$ is deterministic on $[s,s+\delta]$ and satisfies \eqref{e:3.10} there. The process $\wt z(t):=\wt x(t+\delta)$, $t\in[s,T-\delta]$, solves the same equation as $z$ above with $u$ replaced by $u_1$ and with initial value $\wt x(s+\delta)$. The same argument gives \eqref{e:3.11} for $\wt z-x_1$ and then the second estimate in \eqref{e:3.9}.
\end{proof}

\begin{proposition}[Continuity in the overshoot]\label{P:3.8}
There is a constant $C$ such that for all $y\in\RR^d$ and $a,\bar a\ge0$,
\begin{equation}\label{e:3.12}
|V(s,y,a)-V(s,y,\bar a)|\le C(1+|y|)\,\fm\bigl(|a-\bar a|\wedge T\bigr) .
\end{equation}
\end{proposition}

\begin{proof}
Let Hypothesis \ref{H:2.8} hold. If $|a-\bar a|\ge T$, then \eqref{e:3.12} follows from Lemma \ref{L:3.5}, because $\fm(T)\ge\sqrt T$. Let $a<\bar a$ and $\delta:=\bar a-a<T$. For $u\in\cU_a[s,T]$ let $\bar u$ be given by \eqref{e:3.8}. By Lemma \ref{L:3.7}, $V(s,y,\bar a)\le J(s,y,\bar a,\bar u)\le J(s,y,a,u)+C(1+|y|)\,\fm(\delta)$, and taking the infimum over $u$ gives $V(s,y,\bar a)\le V(s,y,a)+C(1+|y|)\,\fm(\delta)$. For $\wt u\in\cU_{\bar a}[s,T]$ let $u_1$ be given by \eqref{e:3.8}. Then $V(s,y,a)\le J(s,y,a,u_1)\le J(s,y,\bar a,\wt u)+C(1+|y|)\,\fm(\delta)$, and taking the infimum over $\wt u$ gives the reverse inequality.
\end{proof}

\subsection{The dynamic programming principle}\label{SS:3.4}

\begin{theorem}[Dynamic programming principle]\label{T:3.9}
Assume Hypothesis \ref{H:2.8}. For all $0\le s<T$, $\bar s\in[s,T]$, $y\in\RR^d$ and $a\ge0$,
\begin{equation}\label{e:3.13}
\begin{aligned}
V(s,y,a)=\inf_{u\in\cU_a[s,T]}\EE\Bigl[\int_s^{\bar s}f_1\bigl(r,x(r),u(r)\bigr)\dd r&+\int_s^{\bar s}f_2\bigl(r,x(r),u(r)\bigr)\dd L_{(r-s-a)^+}\\
&+V\bigl(\bar s,\,x(\bar s),\,R^a_{\bar s-s}\bigr)\Bigr],
\end{aligned}
\end{equation}
where $x=x^{u,s,y,a}$.
\end{theorem}

\begin{proof}
Let Hypothesis \ref{H:2.8} hold. For $\bar s=s$ and for $\bar s=T$ the identity is the definition of $V$. Let $s<\bar s<T$, put $\rho:=R^a_{\bar s-s}$, and denote the right-hand side of \eqref{e:3.13} by $\bar V(s,y,a)$. The random variable $V(\bar s,x(\bar s),\rho)$ is measurable because $V(\bar s,\cdot,\cdot)$ is continuous by Propositions \ref{P:3.6} and \ref{P:3.8}, and it is integrable by Lemma \ref{L:3.5}.

For $u\in\cU_a[s,T]$ and $x:=x^{u,s,y,a}$ we denote by
\[
F_u:=\int_s^{\bar s}f_1\bigl(r,x(r),u(r)\bigr)\dd r+\int_s^{\bar s}f_2\bigl(r,x(r),u(r)\bigr)\dd L_{(r-s-a)^+}
\]
the running cost on $[s,\bar s]$.

(i) We first prove that $V\ge\bar V$. Let $u\in\cU_a[s,T]$ and $x:=x^{u,s,y,a}$. By Lemma \ref{L:3.3},
\[
J(s,y,a,u)=\EE\bigl[F_u\bigr]+\EE\bigl[J(\bar s,x(\bar s),\rho,\bar u_\omega)\bigr]\ge\EE\bigl[F_u+V(\bar s,x(\bar s),\rho)\bigr]\ge\bar V(s,y,a),
\]
because $\bar u_\omega\in\cU_{\rho(\omega)}[\bar s,T]$ for every $\omega$. Taking the infimum over $u$ gives $V\ge\bar V$.

(ii) We next prove that $V\le\bar V$. Fix $u\in\cU_a[s,T]$ with representation $\eta$, $\varepsilon>0$, $\varepsilon_1\in(0,1)$ and $\varepsilon_2\in(0,1\wedge T)$; the last restriction ensures that the time shifts $\delta$ that occur in this proof satisfy $\delta\le T$, as required in Lemma \ref{L:3.7}. Let $N$ be the smallest integer with $N\varepsilon_2\ge T-\bar s$. For $j\in\mathbb Z^d$ and $k\in\{0,\dots,N\}$ put $y_j:=\varepsilon_1 j$, $a_k:=k\varepsilon_2$, $I_j:=y_j+[0,\varepsilon_1)^d$, $A_k:=[a_k,a_{k+1})$ for $k<N$ and $A_N:=[a_N,\infty)$. The sets $I_j\times A_k$ form a partition of $\RR^d\times[0,\infty)$, and $|y-y_j|\le\sqrt d\,\varepsilon_1$ for $y\in I_j$. For each $(j,k)$ choose $u_{jk}\in\cU_{a_k}[\bar s,T]$ with
\begin{equation}\label{e:3.14}
J(\bar s,y_j,a_k,u_{jk})\le V(\bar s,y_j,a_k)+\varepsilon ,
\end{equation}
and let $\eta_{jk}$ be a representation of $u_{jk}$. Since $a_N\ge T-\bar s$, the control $u_{jN}$ is a deterministic function by Remark \ref{R:2.10}.

Let $x:=x^{u,s,y,a}$, $D_{jk}:=\{x(\bar s)\in I_j,\ \rho\in A_k\}\in\cG_{\bar s}$, and let $\bar X_w:=(X^a_{\bar s-s+w}-X^a_{\bar s-s},R^a_{\bar s-s+w})$, $w\ge0$. Define a process $\wh u$ on $[s,T]$ by $\wh u(t):=u(t)$ for $t\in[s,\bar s)$ and, on $D_{jk}$ with $k<N$, with the random time shift $\delta:=\rho-a_k\in[0,\varepsilon_2)$,
\begin{equation}\label{e:3.15}
\begin{aligned}
\wh u(t)&:=\eta_{jk}(0,\gamma_{a_k})\ \text{ for }t\in[\bar s,\bar s+\delta),\\
\wh u(t)&:=\eta_{jk}\bigl(t-\bar s-\delta,\ \bar X_{(\cdot+\delta)\wedge(t-\bar s)}\bigr)\ \text{ for }t\in[\bar s+\delta,T],
\end{aligned}
\end{equation}
and, on $D_{jN}$, $\wh u(t):=u_{jN}(t)$ for $t\in[\bar s,T]$. Here $\gamma_{a_k}$ is the constant path with value $(0,a_k)$, so that $\eta_{jk}(0,\gamma_{a_k})=u_{jk}(\bar s)$ is deterministic.
We claim that $\wh u\in\cU_a[s,T]$. The random variables $\rho$, $\delta$ and $\ind_{D_{jk}}$ are $\cG_{\bar s}$-measurable. Let $t_1\in[\bar s,T]$. The process $\bar X$ is adapted to $\{\cG_{\bar s+v}\}_{v\ge0}$ and has right-continuous paths, so its restriction to $[0,t_1-\bar s]\times\Omega$ is $\cB([0,t_1-\bar s])\otimes\cG_{t_1}$-measurable. For every $w\ge0$, the map $(t,\omega)\mapsto\bigl(w+\delta(\omega)\bigr)\wedge(t-\bar s)$ on $[\bar s,t_1]\times\Omega$ is $\cB([\bar s,t_1])\otimes\cG_{\bar s}$-measurable with values in $[0,t_1-\bar s]$. By composition, $(t,\omega)\mapsto\bar X_{(w+\delta)\wedge(t-\bar s)}(\omega)$ is $\cB([\bar s,t_1])\otimes\cG_{t_1}$-measurable on $[\bar s,t_1]\times\Omega$. This holds for every $w$, and so the stopped path $\bar X_{(\cdot+\delta)\wedge(t-\bar s)}$ is a $\bD$-valued function on $[\bar s,t_1]\times\Omega$ with the same measurability. Since $\eta_{jk}$ is jointly measurable, the restriction of $\wh u$ to $[\bar s,t_1]\times\Omega$ is $\cB([\bar s,t_1])\otimes\cG_{t_1}$-measurable. Hence $\wh u$ is $\{\cG_t\}$-progressively measurable. This proves the claim.

On $[s,\bar s]$ the controls $u$ and $\wh u$ coincide, so the state process $\wh x:=x^{\wh u,s,y,a}$ satisfies $\wh x=x$ on $[s,\bar s]$ and $F_{\wh u}=F_u$. Apply Lemma \ref{L:3.3} to $\wh u$. On $D_{jk}$ with $k<N$, the control $\wh u_\omega$ given by \eqref{e:3.3} is, by \eqref{e:3.15} and the last assertion of Lemma \ref{L:3.7}, the control $\bar u$ of \eqref{e:3.8} with $\delta=\delta(\omega)$ and with $u$ replaced by $u^{(k)}(t):=\eta_{jk}(t-\bar s,\bar X^{(a_k)}_{\cdot\wedge(t-\bar s)})$, which has the same law jointly with $\bar X^{(a_k)}$ as $u_{jk}$ has jointly with $\wt X^{a_k}$. Hence by \eqref{e:3.4}, Lemma \ref{L:3.7}, Proposition \ref{P:3.6}, \eqref{e:3.14} and Proposition \ref{P:3.8}, for almost every $\omega\in D_{jk}$,
\begin{align*}
&\EE\Bigl[\int_{\bar s}^Tf_1\bigl(t,\wh x(t),\wh u(t)\bigr)\dd t+\int_{\bar s}^Tf_2\bigl(t,\wh x(t),\wh u(t)\bigr)\dd L_{(t-s-a)^+}+h\bigl(\wh x(T)\bigr)\,\Big|\,\cG_{\bar s}\Bigr]=J\bigl(\bar s,x(\bar s),\rho,\wh u_\omega\bigr)\\
&\qquad\le J\bigl(\bar s,x(\bar s),a_k,u_{jk}\bigr)+C(1+|x(\bar s)|)\fm(\varepsilon_2)\\
&\qquad\le J\bigl(\bar s,y_j,a_k,u_{jk}\bigr)+C\sqrt d\,\varepsilon_1+C(1+|x(\bar s)|)\fm(\varepsilon_2)\\
&\qquad\le V\bigl(\bar s,y_j,a_k\bigr)+\varepsilon+C\sqrt d\,\varepsilon_1+C(1+|x(\bar s)|)\fm(\varepsilon_2)\\
&\qquad\le V\bigl(\bar s,x(\bar s),\rho\bigr)+\varepsilon+2C\sqrt d\,\varepsilon_1+2C(1+|x(\bar s)|)\fm(\varepsilon_2) ,
\end{align*}
where all quantities are evaluated at $\omega$. On $D_{jN}$ the same inequalities hold without the terms containing $\fm(\varepsilon_2)$, because $u_{jN}$ is deterministic and $J(\bar s,y',a',u_{jN})$ and $V(\bar s,y',a')$ do not depend on $a'\ge T-\bar s$ by Remark \ref{R:2.10}. Taking expectations and using $\EE|x(\bar s)|\le C(1+|y|)$ from Lemma \ref{L:3.4}, we obtain
\[
V(s,y,a)\le J(s,y,a,\wh u)\le\EE\bigl[F_u+V(\bar s,x(\bar s),\rho)\bigr]+\varepsilon+2C\sqrt d\,\varepsilon_1+2C(1+|y|)\fm(\varepsilon_2) .
\]
Let $\varepsilon,\varepsilon_1,\varepsilon_2\downarrow0$ and take the infimum over $u\in\cU_a[s,T]$. This gives $V\le\bar V$.
\end{proof}

\begin{theorem}[Regularity of the value function]\label{T:3.10}
Assume Hypothesis \ref{H:2.8}. There is a constant $C$ such that for all $s,\bar s\in[0,T]$, $y,\bar y\in\RR^d$ and $a,\bar a\ge0$,
\begin{equation}\label{e:3.16}
|V(s,y,a)-V(\bar s,\bar y,\bar a)|\le C\bigl(1+|y|+|\bar y|\bigr)\Bigl(|y-\bar y|+\fm\bigl(|s-\bar s|\bigr)+\fm\bigl(|a-\bar a|\wedge T\bigr)\Bigr).
\end{equation}
In particular, $V$ is continuous on $[0,T]\times\RR^d\times[0,\infty)$.
\end{theorem}

\begin{proof}
Let Hypothesis \ref{H:2.8} hold. By Proposition \ref{P:3.8} it suffices to prove \eqref{e:3.16} for $a=\bar a$, and by Proposition \ref{P:3.6} it suffices to prove it for $a=\bar a$ and $y=\bar y$. Let $s<\bar s<T$ and $\delta:=\bar s-s$; the case $\bar s=T$ is treated at the end. We compare the costs of one strategy at the two initial times. Let $\eta$ be a representation as in \eqref{e:3.2}, defined on one probability space with the same $(B,S)$ for both problems. The state $x$ from $(s,y,a)$ solves \eqref{e:2.6} on $[s,T]$ with the control $u(v)=\eta(v-s,\wt X^a_{\cdot\wedge(v-s)})$ and the driving process $X^a_{v-s}$, and the state $\bar x$ from $(\bar s,y,a)$ solves \eqref{e:2.6} on $[\bar s,T]$ with the control $\bar u(v)=\eta(v-\bar s,\wt X^a_{\cdot\wedge(v-\bar s)})$ and the driving process $X^a_{v-\bar s}$. Put $z(v):=\bar x(v+\delta)$ for $v\in[s,T-\delta]$. Then $\bar u(v+\delta)=u(v)$ and $X^a_{v+\delta-\bar s}=X^a_{v-s}$, so
\begin{align*}
z(v)={}&y+\int_s^vb_1\bigl(r+\delta,z(r),u(r)\bigr)\dd r+\int_s^vb_2\bigl(r+\delta,z(r),u(r)\bigr)\dd L_{(r-s-a)^+}\\
&+\int_s^v\sigma\bigl(r+\delta,z(r),u(r)\bigr)\dd M_r,\qquad v\in[s,T-\delta],
\end{align*}
with the martingale $M_r=X^a_{r-s}$ of \eqref{e:2.6}. The processes $z$ and $x$ have the same initial value, the same control and the same driving process, and by Hypothesis \ref{H:2.8} each of their coefficients differs by at most $c_0\delta+c_0|z-x|$. The estimate \eqref{e:3.7b} with $e=\delta$, $t_1=T-\delta$ and $z_0=y$ gives $\EE\sup_{v\in[s,T-\delta]}|z(v)-x(v)|^2\le C\delta^2$. The cost of $\bar u$ is
\[
\EE\Bigl[\int_s^{T-\delta}f_1\bigl(v+\delta,z(v),u(v)\bigr)\dd v+\int_s^{T-\delta}f_2\bigl(v+\delta,z(v),u(v)\bigr)\dd L_{(v-s-a)^+}+h\bigl(z(T-\delta)\bigr)\Bigr],
\]
and comparing it with the cost of $u$ as in the proof of Lemma \ref{L:3.7}, with Hypothesis \ref{H:2.8}, \eqref{e:3.5} and \eqref{e:3.5b}, gives
\[
|J(s,y,a,u)-J(\bar s,y,a,\bar u)|\le C(1+|y|)\,\fm(\delta) .
\]
Every $u\in\cU_a[s,T]$ and every $\bar u\in\cU_a[\bar s,T]$ arise in this way from a representation $\eta$, so taking infima gives $|V(s,y,a)-V(\bar s,y,a)|\le C(1+|y|)\,\fm(\bar s-s)$. If $\bar s=T$, then $V(T,y,a)=h(y)$, and for every $u\in\cU_a[s,T]$ the cost $J(s,y,a,u)$ differs from $h(y)$ by at most $C(1+|y|)\,\fm(T-s)$ by Lemma \ref{L:3.5}. Combining the three estimates proves \eqref{e:3.16}.
\end{proof}

\begin{remark}\label{R:3.11}
(i) By Lemma \ref{L:2.2}(i), Theorem \ref{T:3.10} gives H\"older continuity of order $1/2$ in $s$ and in $a$ if $\kappa>0$. If $S$ is a $\beta$-stable subordinator with $\Phi(\lambda)=\lambda^\beta$, then
\[
\EE[L_\delta^p]=\frac{\Gamma(p+1)}{\Gamma(\beta p+1)}\,\delta^{\beta p}\qquad\text{for all }p>0\text{ and }\delta\ge0
\]
by \cite[(2.8)]{ZC}. Hence $\fm(\delta)\le C\delta^{\beta/2}$ for $\delta\le T$, and $V$ is H\"older continuous of order $\beta/2$ in $s$ and in $a$. For a general subordinator, $\lambda\mapsto\Phi(\lambda)/\lambda$ is nonincreasing, so $\delta\le T\Phi(1/T)/\Phi(1/\delta)$ for $\delta\in(0,T]$. By \eqref{e:2.4b}, $\fm(\delta)$ is then bounded from above and from below by constant multiples of $\Phi(1/\delta)^{-1/2}$.

(ii) In the Brownian case, that is, for $\kappa=1$, $\nu=0$ and $a=\bar a=0$, Theorem \ref{T:3.10} is \cite[Chapter 4, Proposition 3.1]{YZ}. The proof given there uses the same control process at two initial times. By Remark \ref{R:2.7}(ii) this is not possible here. The proof of Theorem \ref{T:3.10} applies the same representation $\eta$ to the driving process of each problem instead.
\end{remark}

\section{The Hamilton--Jacobi--Bellman Equation}\label{S:4}

Throughout this section we assume Hypothesis \ref{H:2.8}. We write $Q_T:=[0,T]\times\RR^d\times[0,\infty)$, and for a function $w$ on $Q_T$ we write $w_0(t,x):=w(t,x,0)$ for its restriction to $\{a=0\}$.

\subsection{HJB equation and notion of viscosity solution}\label{SS:4.1}

For $(t,x,u)\in[0,T]\times\RR^d\times U$, $p\in\RR^d$ and $P\in\Sd$ define
\begin{equation}\label{e:4.1}
\begin{aligned}
G_1(t,x,u,p)&:=b_1(t,x,u)\cdot p-f_1(t,x,u),\\
G_2(t,x,u,p,P)&:=\kappa\,G_1(t,x,u,p)+b_2(t,x,u)\cdot p-f_2(t,x,u)+\frac12\tr\bigl(\sigma\sigma^{\trp}(t,x,u)P\bigr),
\end{aligned}
\end{equation}
where $\sigma\sigma^{\trp}(t,x,u):=\sigma(t,x,u)\sigma(t,x,u)^{\trp}$. For $d=m=1$ the last term is $\frac12\sigma^2(t,x,u)P$.
The Hamiltonians are
\[
H_1(t,x,p):=\sup_{u\in U}G_1(t,x,u,p),\qquad H_2(t,x,p,P):=\sup_{u\in U}G_2(t,x,u,p,P).
\]
They are finite because, by Hypothesis \ref{H:2.8}, $|b_1|$, $|b_2|$, $|\sigma|$, $|f_1|$ and $|f_2|$ are at most $c_0(1+|x|)$, uniformly in $u\in U$. Moreover, for all $t,s\in[0,T]$, $x,y,p,q\in\RR^d$ and $P,Q\in\Sd$,
\begin{align}
|H_1(t,x,p)-H_1(s,y,q)|&\le c_0\bigl(1+|x|\vee|y|\bigr)|p-q|\notag\\
&\quad+c_0\bigl(|t-s|+|x-y|\bigr)\bigl(1+|p|\vee|q|\bigr),\label{e:4.2}\\
|H_2(t,x,p,P)-H_2(s,y,q,Q)|&\le\kappa\sup_{u\in U}\bigl|G_1(t,x,u,p)-G_1(s,y,u,q)\bigr|\notag\\
&\quad{}+\sup_{u\in U}\bigl|b_2(t,x,u)\cdot p-f_2(t,x,u)-b_2(s,y,u)\cdot q+f_2(s,y,u)\bigr|\notag\\
&\quad+\frac12\sup_{u\in U}\bigl|\tr\bigl(\sigma\sigma^{\trp}(t,x,u)P-\sigma\sigma^{\trp}(s,y,u)Q\bigr)\bigr| .\label{e:4.3}
\end{align}
Each of the first two suprema in \eqref{e:4.3} is bounded by the right-hand side of \eqref{e:4.2}. In particular $H_1$ and $H_2$ are continuous.

For a function $w$ on $Q_T$ and $(t,x)\in[0,T]\times\RR^d$ we define the nonlocal operator
\begin{equation}\label{e:4.4}
\Dnu w(t,x,0):=\int_{(0,\infty)}\bigl(w(t,x,z)-w(t,x,0)\bigr)\,\nu(\dd z),
\end{equation}
whenever the integral converges absolutely. It is the generator of the driftless subordinator $S^0$ applied to the function $z\mapsto w(t,x,z)$ and evaluated at $z=0$.

The HJB equation for the value function is the system
\begin{equation}\label{e:4.5}
\begin{cases}
w_a-w_t+H_1(t,x,-D_xw)=0 &\text{on }[0,T)\times\RR^d\times(0,\infty),\\
-\Dnu w-\kappa\,w_t+H_2(t,x,-D_xw,-D_x^2w)=0 &\text{on }[0,T)\times\RR^d\times\{0\},\\
w(T,x,a)=h(x) &\text{on }\RR^d\times[0,\infty).
\end{cases}
\end{equation}
The subscript $a$ in $\Dnu$ indicates that the operator acts on the third variable $a$ of $w$, as in \eqref{e:4.4}. 

The first equation in \eqref{e:4.5} is the interior equation, and the second one is the boundary equation. The interior equation is the Bellman equation of a deterministic control problem. It describes the time intervals on which the overshoot is positive and the sub-diffusion is inactive. The overshoot decreases at unit speed, which gives the term $w_a$. The boundary equation describes the times at which the overshoot is zero. In this equation time is measured by $L$. During an increment $\dd L$ of $L$, the martingale part of the state has the quadratic covariation $\sigma\sigma^{\trp}\dd L$ by Lemma \ref{L:2.4}, the overshoot jumps from $0$ to $z$ at the rate $\nu(\dd z)\dd L$, and the physical time increases by $\kappa\dd L$ by Lemma \ref{L:2.1}. These three effects give the terms $\frac12\tr(\sigma\sigma^{\trp} D_x^2w)$, $\Dnu w$ and $\kappa(w_t+b_1\cdot D_xw+f_1)$. The drift $b_2\dd L$ and the running cost $f_2\dd L$ give the terms $b_2\cdot D_xw$ and $f_2$. If $\kappa>0$, one can divide the boundary equation by $\kappa$; it then becomes $-\kappa^{-1}\Dnu w-w_t+\kappa^{-1}H_2(t,x,-D_xw,-D_x^2w)=0$, which is the same equation with time measured by the physical time. If $\kappa=0$, the boundary equation contains neither $w_t$ nor $b_1$ nor $f_1$, because by Lemma \ref{L:2.1} the overshoot is zero only on a set of times of Lebesgue measure zero. The two Hamiltonians $H_1$ and $H_2$ correspond to the two optimality conditions of the stochastic maximum principle in \cite[Theorem 5.1]{ZhangChenSMPg}. The first condition involves the Hamiltonian with the coefficients $b_1$ and $f_1$ and holds at the times at which the sub-diffusion is inactive. The second condition combines $\kappa$ times this Hamiltonian with the coefficients $b_2$, $f_2$ and $\sigma$, and holds at the times at which the sub-diffusion is active; see \cite[Remark 5.12(ii)]{ZhangChenSMPg}. The admissible controls in \cite{ZhangChenSMPg} are adapted to the filtration of the sub-diffusion alone.

We introduce the class of functions in which uniqueness holds. For $K>0$ let $\cV_K$ be the set of continuous functions $w:Q_T\to\RR$ such that for all $(t,x,a)\in Q_T$,
\begin{equation}
|w(t,x,a)|\le K(1+|x|).\tag{G}\label{e:G}
\end{equation}
Thus $\bigcup_{K>0}\cV_K$ is the set of all continuous functions on $Q_T$ that have linear growth in $x$, uniformly in $(t,a)$. We say that a function $w$ on $Q_T$ satisfies \eqref{e:R} with the constant $K$ if for all $(t,x,a),(s,y,\bar a)\in Q_T$,
\begin{equation}
|w(t,x,a)-w(s,y,\bar a)|\le K\bigl(1+|x|+|y|\bigr)\Bigl(|x-y|+\fm\bigl(|t-s|\bigr)+\fm\bigl(|a-\bar a|\wedge T\bigr)\Bigr).\tag{R}\label{e:R}
\end{equation}
By Lemma \ref{L:3.5} and Theorem \ref{T:3.10}, there is $K$ such that the value function $V$ belongs to $\cV_K$ and satisfies \eqref{e:R} with the constant $K$. The condition \eqref{e:R} is not part of the definition of $\cV_K$.

The integral in \eqref{e:4.4} need not converge for $w\in\cV_K$, and not even for the value function $V$. By \eqref{e:R} we only have $|V(t,x,z)-V(t,x,0)|\le K(1+2|x|)\,\fm(z\wedge T)$, and $\int_{(0,1]}\fm(z)\,\nu(\dd z)$ may be infinite. The fractional derivative $\Dnu w$ in the system \eqref{e:4.5} is therefore formal and has to be suitably interpreted. Motivated by Barles and Imbert \cite[Definition 2]{BarlesImbert}, we use a viscosity solution formulation for this nonlocal operator; see Definition \ref{D:4.1} below.

Denote by $\cC^{1,2,1}$ the set of functions $\varphi\in C^{1,2,1}(Q_T)$, in the sense of Section \ref{S:1}, such that $\varphi$, $\varphi_t$, $D_x\varphi$, $D_x^2\varphi$ and $\varphi_a$ are bounded by a polynomial in $(x,a)$, uniformly in $t$. Let $\cC^{1,2}$ be the set of functions $\varphi\in C^{1,2}([0,T]\times\RR^d)$ such that $\varphi$, $\varphi_t$, $D_x\varphi$ and $D_x^2\varphi$ are bounded by a polynomial in $x$, uniformly in $t$. The functions in $\cC^{1,2,1}$ and in $\cC^{1,2}$ are called \emph{test functions}.

Let $\cB([0,T];U)$ be the set of Borel functions $u:[0,T]\to U$. For $(t,x)\in[0,T]\times\RR^d$ and $u\in\cB([0,T];U)$ let $\xi^{t,x,u}$ be the unique solution of
\begin{equation}\label{e:4.6}
\xi'(r)=b_1\bigl(r,\xi(r),u(r)\bigr),\quad r\in[t,T],\qquad\xi(t)=x .
\end{equation}
By Hypothesis \ref{H:2.8} and the Gronwall inequality there is a constant $C_b\ge1$, which depends only on $c_0$ and $T$, such that for all $u\in\cB([0,T];U)$ and $r\in[t,T]$,
\begin{equation}\label{e:4.6b}
|\xi^{t,x,u}(r)|\le C_b(1+|x|),\qquad|\xi^{t,x,u}(r)-x|\le C_b(1+|x|)(r-t).
\end{equation}
For $z\ge0$ we write $t_z:=(t+z)\wedge T$. For a continuous function $\varphi$ on $[0,T]\times\RR^d$ that is bounded by a polynomial in $x$ uniformly in $t$, we define
\begin{equation}\label{e:4.6c}
\cT_z\varphi(t,x):=\inf_{u\in\cB([0,T];U)}\Bigl\{\int_t^{t_z}f_1\bigl(r,\xi^{t,x,u}(r),u(r)\bigr)\dd r+\varphi\bigl(t_z,\xi^{t,x,u}(t_z)\bigr)\Bigr\}.
\end{equation}
This is the value at $(t,x)$ of the deterministic control problem on $[t,t_z]$ with the terminal cost $\varphi(t_z,\cdot)$. It is finite by \eqref{e:4.6b}. The operators $\cT_z$, $z\ge0$, extend a continuous function $\varphi(t,x)$ on $[0,T]\times\RR^d$ to the function $(t,x,z)\mapsto\cT_z\varphi(t,x)$ on $Q_T=[0,T]\times\RR^d\times[0,\infty)$.

For $\varphi\in\cC^{1,2}$ we put
\[
\Lambda^\varphi(r,x,u):=f_1(r,x,u)+\varphi_t(r,x)+b_1(r,x,u)\cdot D_x\varphi(r,x),\qquad(r,x,u)\in[0,T]\times\RR^d\times U .
\]

\begin{lemma}[Transport along the interior dynamics]\label{L:4.1T}
Assume Hypothesis \ref{H:2.8}. The following statements hold.
\begin{enumerate}
\item[(i)] If $\varphi\le\psi$, then $\cT_z\varphi\le\cT_z\psi$. For every constant $c$, $\cT_z(\varphi+c)=\cT_z\varphi+c$. Moreover $\cT_0\varphi=\varphi$.
\item[(ii)] $V(t,x,a)=\cT_aV_0(t,x)$ for all $(t,x,a)\in Q_T$, where $V_0(t,x):=V(t,x,0)$.
\item[(iii)] Let $\varphi\in\cC^{1,2}$. Then for all $(t,x)\in[0,T]\times\RR^d$ and $z\ge0$,
\begin{equation}\label{e:4.6d}
\cT_z\varphi(t,x)-\varphi(t,x)=\inf_{u\in\cB([0,T];U)}\int_t^{t_z}\Lambda^\varphi\bigl(r,\xi^{t,x,u}(r),u(r)\bigr)\dd r ,
\end{equation}
and there are constants $C_\varphi\ge0$ and $q\ge1$ such that for all $(t,x)\in[0,T]\times\RR^d$ and $z,z'\ge0$,
\begin{equation}\label{e:4.6e}
\begin{aligned}
|\cT_z\varphi(t,x)-\varphi(t,x)|&\le C_\varphi(1+|x|^q)(z\wedge T),\\
|\cT_z\varphi(t,x)-\cT_{z'}\varphi(t,x)|&\le C_\varphi(1+|x|^q)\,|z-z'| .
\end{aligned}
\end{equation}
Moreover, for every compact set $\mathcal K\subset\RR^d$ there is a modulus of continuity $\omega_{\mathcal K}$ such that for all $z\ge0$, $t,t'\in[0,T]$ and $x,x'\in\mathcal K$,
\begin{equation}\label{e:4.6f}
\bigl|(\cT_z\varphi-\varphi)(t,x)-(\cT_z\varphi-\varphi)(t',x')\bigr|\le\omega_{\mathcal K}\bigl(|t-t'|+|x-x'|\bigr).
\end{equation}
\end{enumerate}
\end{lemma}

\begin{proof}
Let Hypothesis \ref{H:2.8} hold. Part (i) follows from \eqref{e:4.6c}.

(ii) For $t=T$ and for $a=0$ both sides are equal by definition, because $V(T,x,a)=h(x)=V_0(T,x)$. Let $t<T$ and $a>0$, and recall $t_a=(t+a)\wedge T$. By Remark \ref{R:2.7}(i), every $u\in\cU_a[t,T]$ agrees on $[t,t_a]$ with a Borel function, up to a $\dd r\otimes\PP$-null set. On $[t,t_a]$ the martingale in \eqref{e:2.6} and $L_{(r-t-a)^+}$ vanish, so the state process is $\xi^{t,x,u}$, the integral of $f_2$ vanishes, and $R^a_{t_a-t}=a-(t_a-t)$. Conversely, every $u\in\cB([0,T];U)$ is an element of $\cU_a[t,T]$. Hence Theorem \ref{T:3.9} gives
\[
V(t,x,a)=\inf_{u\in\cB([0,T];U)}\Bigl\{\int_t^{t_a}f_1\bigl(r,\xi^{t,x,u}(r),u(r)\bigr)\dd r+V\bigl(t_a,\xi^{t,x,u}(t_a),a-(t_a-t)\bigr)\Bigr\}.
\]
If $t+a\le T$, then $a-(t_a-t)=0$. If $t+a>T$, then $t_a=T$ and $V(T,\cdot,\cdot)=h=V_0(T,\cdot)$. In both cases the last term is $V_0(t_a,\xi^{t,x,u}(t_a))$, which proves (ii).

(iii) Let $\varphi\in\cC^{1,2}$ and write $\xi:=\xi^{t,x,u}$. The function $r\mapsto\varphi(r,\xi(r))$ is absolutely continuous with derivative $\varphi_t(r,\xi(r))+b_1(r,\xi(r),u(r))\cdot D_x\varphi(r,\xi(r))$ for almost every $r$. Integrating over $[t,t_z]$ and inserting the result in \eqref{e:4.6c} gives \eqref{e:4.6d}. By Hypothesis \ref{H:2.8}, \eqref{e:4.6b} and the polynomial bounds on $\varphi_t$ and $D_x\varphi$, there are $C_\varphi$ and $q$ with $|\Lambda^\varphi(r,\xi(r),u(r))|\le C_\varphi(1+|x|^q)$ for all $u\in\cB([0,T];U)$ and $r\in[t,T]$. Since $t_z-t\le z\wedge T$ and $|t_z-t_{z'}|\le|z-z'|$, the inequality $|\inf_uA_u-\inf_uB_u|\le\sup_u|A_u-B_u|$ gives \eqref{e:4.6e}.

For \eqref{e:4.6f} let $t\le t'$ and $x,x'\in\mathcal K$. To $u\in\cB([0,T];U)$ we associate $u'\in\cB([0,T];U)$ with $u'(r)=u(r-t'+t)$ for $r\in[t',T]$, and to $u'\in\cB([0,T];U)$ we associate $u\in\cB([0,T];U)$ with $u(r)=u'((r+t'-t)\wedge T)$; in both cases $u'(r+t'-t)=u(r)$ for $r\in[t,T-t'+t]$. Put $\xi:=\xi^{t,x,u}$ and $\bar\xi(r):=\xi^{t',x',u'}(r+t'-t)$ for $r\in[t,T-t'+t]$. Then $\bar\xi'(r)=b_1(r+t'-t,\bar\xi(r),u(r))$ and $\bar\xi(t)=x'$, so Hypothesis \ref{H:2.8} and the Gronwall inequality give $\sup_{r\in[t,T-t'+t]}|\bar\xi(r)-\xi(r)|\le C(|x-x'|+t'-t)$, where $C$ depends on $\mathcal K$. A change of variables gives
\[
\int_{t'}^{t'_z}\Lambda^\varphi\bigl(r,\xi^{t',x',u'}(r),u'(r)\bigr)\dd r=\int_t^{(t+z)\wedge(T-t'+t)}\Lambda^\varphi\bigl(r+t'-t,\bar\xi(r),u(r)\bigr)\dd r .
\]
By \eqref{e:4.6b} all trajectories that start in $\mathcal K$ stay in a compact set $\mathcal K'$. On $[0,T]\times\mathcal K'$ the functions $\Lambda^\varphi(\cdot,\cdot,u)$ are bounded and equicontinuous, uniformly in $u\in U$, by Hypothesis \ref{H:2.8} and the continuity of $\varphi_t$ and $D_x\varphi$. The integration ranges $[t,t_z]$ and $[t,(t+z)\wedge(T-t'+t)]$ differ by an interval of length at most $t'-t$. Hence the integrals in \eqref{e:4.6d} for $(t,x,u)$ and for $(t',x',u')$ differ by at most $\omega_{\mathcal K}(t'-t+|x-x'|)$ for a modulus $\omega_{\mathcal K}$ that does not depend on $u$, $u'$ and $z$. Taking the infimum gives \eqref{e:4.6f}.
\end{proof}

For $\delta>0$, $\varphi\in\cC^{1,2}$, $w\in\cV_K$ and $(t,x)\in[0,T]\times\RR^d$, we define the \emph{$\delta$-approximate fractional derivative} of the pair $(\varphi,w)$ by
\begin{equation}\label{e:4.6g}
\begin{aligned}
\Dd[\varphi,w](t,x):={}&\int_{(0,\delta]}\bigl(\cT_z\varphi(t,x)-\varphi(t,x)\bigr)\,\nu(\dd z)\\
&+\int_{(\delta,\infty)}\bigl(w(t,x,z)-w(t,x,0)\bigr)\,\nu(\dd z).
\end{aligned}
\end{equation}
The first integral converges absolutely by \eqref{e:4.6e} and the fact that $\int_{(0,\infty)}(z\wedge T)\,\nu(\dd z)<\infty$. The second integral converges absolutely by \eqref{e:G} and $\nu((\delta,\infty))<\infty$. By \eqref{e:4.6f}, the continuity of $w$, \eqref{e:G} and dominated convergence, $(t,x)\mapsto\Dd[\varphi,w](t,x)$ is continuous. No condition on the L\'evy measure is needed.

\begin{definition}[Viscosity solution]\label{D:4.1}
Let $w\in\cV_K$ for some $K>0$. The function $w$ is a \emph{viscosity subsolution} of \eqref{e:4.5} if $w(T,x,a)\le h(x)$ for all $(x,a)$ and the following two conditions hold.
\begin{enumerate}
\item[(i)] If $(t_0,x_0,a_0)\in[0,T)\times\RR^d\times(0,\infty)$, $\varphi\in\cC^{1,2,1}$ and $w-\varphi$ attains a global maximum on $Q_T$ at $(t_0,x_0,a_0)$, then
\[
\varphi_a(t_0,x_0,a_0)-\varphi_t(t_0,x_0,a_0)+H_1\bigl(t_0,x_0,-D_x\varphi(t_0,x_0,a_0)\bigr)\le0 .
\]
\item[(ii)] If $(t_0,x_0)\in[0,T)\times\RR^d$, $\varphi\in\cC^{1,2}$ and $w_0-\varphi$ attains a global maximum on $[0,T]\times\RR^d$ at $(t_0,x_0)$, then for every $\delta>0$,
\[
-\Dd[\varphi,w](t_0,x_0)-\kappa\,\varphi_t(t_0,x_0)+H_2\bigl(t_0,x_0,-D_x\varphi(t_0,x_0),-D_x^2\varphi(t_0,x_0)\bigr)\le0 .
\]
\end{enumerate}
The function $w$ is a \emph{viscosity supersolution} if $w(T,x,a)\ge h(x)$ and (i), (ii) hold with maxima replaced by minima and the inequalities $\le0$ replaced by $\ge0$. It is a \emph{viscosity solution} if it is both a subsolution and a supersolution.
\end{definition}

\begin{remark}\label{R:4.1b}
(i) The definition of $\Dd[\varphi,w]$ is motivated by the identity $V(t,x,z)=\cT_zV_0(t,x)$ in Lemma \ref{L:4.1T}(ii). For the jumps of the overshoot of size at most $\delta$ we use $\cT_z\varphi-\varphi$ in place of $w(t,x,z)-w(t,x,0)$, and for the larger jumps we use $w$ itself.

(ii) Assume that $\int_{(0,1]}\fm(z)\,\nu(\dd z)<\infty$. Then for every $w\in\cV_K$ that satisfies \eqref{e:R} the integral in \eqref{e:4.4} converges absolutely, and \eqref{e:4.6e} and dominated convergence give $\lim_{\delta\downarrow0}\Dd[\varphi,w](t,x)=\Dnu w(t,x,0)$ for every $\varphi\in\cC^{1,2}$. Hence the inequalities in Definition \ref{D:4.1}(ii) hold with $\Dnu w(t_0,x_0,0)$ in place of $\Dd[\varphi,w](t_0,x_0)$. By Lemma \ref{L:4.1T}(ii),
\[
\Dnu V(t,x,0)=\int_{(0,\infty)}\bigl(\cT_zV_0(t,x)-V_0(t,x)\bigr)\,\nu(\dd z).
\]
If $\kappa>0$, then $\sqrt z\le\fm(z)\le(1+\kappa^{-1})^{1/2}\sqrt z$ by Lemma \ref{L:2.2}(i), and the condition is $\int_{(0,1]}z^{1/2}\,\nu(\dd z)<\infty$. Without this condition the operator $\Dnu$ is not defined for all such functions. For instance, if $\kappa>0$ and $\nu(\dd z)=\ind_{(0,1)}(z)z^{-1-\beta}\dd z$ with $\beta\in[1/2,1)$, then $w(t,x,a):=\sqrt{a\wedge1}$ belongs to $\cV_K$ and satisfies \eqref{e:R} for some $K$, but $\int_{(0,1)}\sqrt z\,\nu(\dd z)=\infty$. If $\kappa=0$ and $S$ is a $\beta$-stable subordinator, then $\fm(z)\ge\bigl(\EE[L_z]\bigr)^{1/2}=(\EE[L_{1}]z^\beta)^{1/2}$ by Remark \ref{R:3.11}(i), and $\int_{(0,1]}\fm(z)\,\nu(\dd z)=\infty$ for every $\beta\in(0,1)$.

(iii) In condition (i) of Definition \ref{D:4.1}, requiring a global maximum is equivalent to requiring a local maximum, by the usual modification of the test function away from the point where the maximum is attained. In condition (ii) the maximum has to be global, because the nonlocal term depends on the values of the test function away from $(t_0,x_0)$.

(iv) Let $w\in\cV_K$ be a viscosity solution such that $w_0\in\cC^{1,2}$. Taking $\varphi=w_0$ in Definition \ref{D:4.1}(ii) shows that for every $\delta>0$ the boundary equation in \eqref{e:4.5} holds pointwise with $\Dd[w_0,w]$ in place of $\Dnu w$.
\end{remark}

\subsection{Value function is a viscosity solution}\label{SS:4.2}

We fix $(t_0,x_0)\in[0,T)\times\RR^d$. For $u\in\cU_0[t_0,T]$ we write $x^u:=x^{u,t_0,x_0,0}$. The next lemma gives the limits, as $t\downarrow0$, of the terms that contain the overshoot in the dynamic programming identity on $[t_0,t_0+t]$. The convergence is uniform over all admissible controls. We write $x_t:=x^u(t_0+t)$.

\begin{lemma}\label{L:4.2}
Let $w\in\cV_K$ satisfy \eqref{e:R} with the constant $K$, let $\varphi\in\cC^{1,2}$ and $\delta>0$. Then
\begin{equation}\label{e:4.7}
\begin{aligned}
\lim_{t\downarrow0}\ \sup_{u\in\cU_0[t_0,T]}\ \Bigl|&\frac1{\EE[L_t]}\,\EE\Bigl[\bigl(\cT_{R_t}\varphi-\varphi\bigr)(t_0+t,x_t)\,\ind_{\{0<R_t\le\delta\}}\Bigr]\\
&\qquad-\int_{(0,\delta]}\bigl(\cT_z\varphi-\varphi\bigr)(t_0,x_0)\,\nu(\dd z)\Bigr|=0
\end{aligned}
\end{equation}
and
\begin{equation}\label{e:4.7b}
\begin{aligned}
\lim_{t\downarrow0}\ \sup_{u\in\cU_0[t_0,T]}\ \Bigl|&\frac1{\EE[L_t]}\,\EE\Bigl[\bigl(w(t_0+t,x_t,R_t)-w(t_0+t,x_t,0)\bigr)\ind_{\{R_t>\delta\}}\Bigr]\\
&\qquad-\int_{(\delta,\infty)}\bigl(w(t_0,x_0,z)-w(t_0,x_0,0)\bigr)\,\nu(\dd z)\Bigr|=0 .
\end{aligned}
\end{equation}
Moreover, for every continuous $\Lambda:[0,T]\times\RR^d\to\RR$ that is bounded by a polynomial in $x$, uniformly in the time variable,
\begin{equation}\label{e:4.8}
\lim_{t\downarrow0}\ \sup_{u\in\cU_0[t_0,T]}\ \EE\Bigl[\sup_{r\in[t_0,t_0+t]}\bigl|\Lambda\bigl(r,x^u(r)\bigr)-\Lambda(t_0,x_0)\bigr|^2\Bigr]=0 .
\end{equation}
\end{lemma}

\begin{proof}
Let Hypothesis \ref{H:2.8} hold, and let $w$, $\varphi$ and $\delta$ be as in the statement. Fix $u\in\cU_0[t_0,T]$ and $t\in(0,1)$ with $t_0+t<T$, and put $D_t:=\sup_{r\in[t_0,t_0+t]}|x^u(r)-x_0|$. All constants $C$ below are independent of $u$ and $t$; they may depend on $t_0$, $x_0$, $K$, $\varphi$ and $\delta$. By Lemma \ref{L:3.4}, $\EE[D_t^p]\le C_p\,\fm(t)^{p}$ for every $p\ge2$. Hence, by the Cauchy--Schwarz and Chebyshev inequalities, for every $q\ge1$ and $\varrho\in(0,1]$,
\begin{equation}\label{e:4.9}
\EE\bigl[(1+D_t^q)\ind_{\{D_t>\varrho\}}\bigr]\le C\,\PP(D_t>\varrho)^{1/2}\le C\varrho^{-4}\,\fm(t)^4 .
\end{equation}
By Lemma \ref{L:2.2}(i),
\begin{equation}\label{e:4.9b}
\lim_{t\downarrow0}\frac{\fm(t)^4}{\EE[L_t]}=\lim_{t\downarrow0}\EE[L_t]\Bigl(\frac t{\EE[L_t]}+1\Bigr)^2=0 .
\end{equation}

(i) We first prove \eqref{e:4.7b}. Put $g(z):=w(t_0,x_0,z)-w(t_0,x_0,0)$ and $\Delta_t:=w(t_0+t,x_t,R_t)-w(t_0+t,x_t,0)$. By \eqref{e:G} and \eqref{e:R}, $|g(z)|\le C$ and $|g(z)-g(z')|\le C\,\fm(|z-z'|\wedge T)$ for $z,z'\ge0$. Lemma \ref{L:2.2}(ii), applied to the positive and negative parts of $g\ind_{(\delta,\infty)}$, gives
\[
\EE\bigl[g(R_t)\ind_{\{R_t>\delta\}}\bigr]=\EE\int_0^{L_t}F(t-S_r)\dd r,\qquad\text{where }\ F(s):=\int_{(\delta+s,\infty)}g(z-s)\,\nu(\dd z)
\]
for $s\in[0,t]$. Note that $0\le t-S_r\le t$ for $r<L_t$. We have
\begin{align*}
|F(s)-F(0)|&\le\int_{(\delta+s,\infty)}|g(z-s)-g(z)|\,\nu(\dd z)+\int_{(\delta,\delta+s]}|g(z)|\,\nu(\dd z)\\
&\le C\,\fm(s)\,\nu((\delta,\infty))+C\,\nu((\delta,\delta+s]) ,
\end{align*}
and both terms tend to $0$ as $s\downarrow0$, because $\nu((\delta,\infty))<\infty$. It follows that
\begin{equation}\label{e:4.11}
\lim_{t\downarrow0}\frac1{\EE[L_t]}\,\EE\bigl[g(R_t)\ind_{\{R_t>\delta\}}\bigr]=F(0)=\int_{(\delta,\infty)}g(z)\,\nu(\dd z) .
\end{equation}
This limit does not involve $u$. By \eqref{e:R}, on $\{R_t>\delta\}$,
\begin{align*}
|\Delta_t-g(R_t)|&\le|w(t_0+t,x_t,R_t)-w(t_0,x_0,R_t)|+|w(t_0+t,x_t,0)-w(t_0,x_0,0)|\\
&\le 2K\bigl(1+|x_t|+|x_0|\bigr)\bigl(|x_t-x_0|+\fm(t)\bigr).
\end{align*}
The H\"older inequality with the exponents $4$ and $4/3$, Lemma \ref{L:3.4} and Lemma \ref{L:2.2}(iii) give
\begin{equation}\label{e:4.12}
\EE\bigl[|\Delta_t-g(R_t)|\ind_{\{R_t>\delta\}}\bigr]\le C\,\fm(t)\,\PP(R_t>\delta)^{3/4}\le C\,\fm(t)\,\bigl(\EE[L_t]\,\nu((\delta,\infty))\bigr)^{3/4}.
\end{equation}
Since $\fm(t)\,\bigl(\EE[L_t]\bigr)^{3/4}=\EE[L_t]\,(\fm(t)^4/\EE[L_t])^{1/4}$, the right-hand side is $o(\EE[L_t])$ as $t\downarrow0$ by \eqref{e:4.9b}, uniformly in $u$. Together with \eqref{e:4.11} this proves \eqref{e:4.7b}.

(ii) We next prove \eqref{e:4.7}. Put $\psi(s,x,z):=\cT_z\varphi(s,x)-\varphi(s,x)$. Let $C_\varphi$ and $q$ be as in \eqref{e:4.6e}, and let $\omega$ be the modulus of continuity in \eqref{e:4.6f} for the closed unit ball $\mathcal K$ around $x_0$. Fix $\varepsilon\in(0,\delta\wedge1)$ and $\varrho\in(0,1]$.

On $\{D_t\le1\}$ we have $|\psi(t_0+t,x_t,R_t)|\le CR_t$ by \eqref{e:4.6e}, and on $\{D_t>1\}$ we have $|\psi(t_0+t,x_t,R_t)|\le C(1+D_t^q)$. By Lemma \ref{L:2.2}(iv) applied to the function $z\mapsto z$ and by \eqref{e:4.9},
\begin{equation}\label{e:4.10}
\EE\bigl[|\psi(t_0+t,x_t,R_t)|\ind_{\{0<R_t\le\varepsilon\}}\bigr]\le C\,\EE[L_t]\int_{(0,\varepsilon+t]}z\,\nu(\dd z)+C\,\fm(t)^4 .
\end{equation}
Next, by Lemma \ref{L:2.2}(ii) applied to the positive and negative parts of $\psi(t_0,x_0,\cdot)\ind_{(\varepsilon,\delta]}$,
\[
\EE\bigl[\psi(t_0,x_0,R_t)\ind_{\{\varepsilon<R_t\le\delta\}}\bigr]=\EE\int_0^{L_t}F_\varphi(t-S_r)\dd r,
\]
where
\[
F_\varphi(s):=\int_{(\varepsilon+s,\delta+s]}\psi(t_0,x_0,z-s)\,\nu(\dd z),\qquad s\in[0,t].
\]
By \eqref{e:4.6e}, $|F_\varphi(s)-F_\varphi(0)|\le Cs\,\nu((\varepsilon,\infty))+C\nu((\varepsilon,\varepsilon+s])+C\nu((\delta,\delta+s])$, which tends to $0$ as $s\downarrow0$. As in the proof of \eqref{e:4.11},
\begin{equation}\label{e:4.10b}
\lim_{t\downarrow0}\frac1{\EE[L_t]}\,\EE\bigl[\psi(t_0,x_0,R_t)\ind_{\{\varepsilon<R_t\le\delta\}}\bigr]=\int_{(\varepsilon,\delta]}\psi(t_0,x_0,z)\,\nu(\dd z),
\end{equation}
and this limit does not involve $u$. On $\{D_t\le\varrho\}$ we have $|\psi(t_0+t,x_t,R_t)-\psi(t_0,x_0,R_t)|\le\omega(t+\varrho)$ by \eqref{e:4.6f}, and on $\{D_t>\varrho\}$ this difference is at most $C(1+D_t^q)$. By Lemma \ref{L:2.2}(iii) and \eqref{e:4.9},
\begin{equation}\label{e:4.10c}
\EE\bigl[|\psi(t_0+t,x_t,R_t)-\psi(t_0,x_0,R_t)|\ind_{\{\varepsilon<R_t\le\delta\}}\bigr]\le\omega(t+\varrho)\,\EE[L_t]\,\nu((\varepsilon,\infty))+C\varrho^{-4}\,\fm(t)^4 .
\end{equation}
Finally $|\int_{(0,\varepsilon]}\psi(t_0,x_0,z)\,\nu(\dd z)|\le C\int_{(0,\varepsilon]}z\,\nu(\dd z)$ by \eqref{e:4.6e}. Combining this with \eqref{e:4.10}--\eqref{e:4.10c} and \eqref{e:4.9b}, the upper limit as $t\downarrow0$ of the supremum in \eqref{e:4.7} is at most
\[
C\int_{(0,\varepsilon]}z\,\nu(\dd z)+\nu((\varepsilon,\infty))\,\omega(2\varrho).
\]
Letting $\varrho\downarrow0$ and then $\varepsilon\downarrow0$ gives \eqref{e:4.7}, because $\int_{(0,1]}z\,\nu(\dd z)<\infty$.

(iii) We now prove \eqref{e:4.8}. Let $|\Lambda(s,x)|\le C_\Lambda(1+|x|^q)$ and let $\omega_\Lambda$ be a modulus of continuity of $\Lambda$ on $[0,T]\times\mathcal K$. On $\{D_t\le\varrho\}$ the supremum in \eqref{e:4.8} is at most $\omega_\Lambda(t+\varrho)$, and on $\{D_t>\varrho\}$ it is at most $2C_\Lambda(1+|x_0|^q+D_t^q)$. By \eqref{e:4.9} with $2q$ in place of $q$,
\[
\EE\Bigl[\sup_{r\in[t_0,t_0+t]}\bigl|\Lambda(r,x^u(r))-\Lambda(t_0,x_0)\bigr|^2\Bigr]\le\omega_\Lambda(t+\varrho)^2+C\varrho^{-4}\,\fm(t)^4 ,
\]
with $C$ independent of $u$. Let $t\downarrow0$ and then $\varrho\downarrow0$.
\end{proof}

\begin{theorem}\label{T:4.3}
Assume Hypothesis \ref{H:2.8}. The value function $V$ is a viscosity solution of \eqref{e:4.5} in the sense of Definition \ref{D:4.1}.
\end{theorem}

\begin{proof}
Let Hypothesis \ref{H:2.8} hold. By Lemma \ref{L:3.5} and Theorem \ref{T:3.10}, $V\in\cV_K$ and $V$ satisfies \eqref{e:R} for some $K$, so that Lemma \ref{L:4.2} applies to $w=V$, and $V(T,x,a)=h(x)$ by definition.

(i) We first prove the interior subsolution property. Let $(t_0,x_0,a_0)\in[0,T)\times\RR^d\times(0,\infty)$, $\varphi\in\cC^{1,2,1}$, and let $V-\varphi$ attain a global maximum at $(t_0,x_0,a_0)$. Fix $u\in U$ and let $t\in(0,a_0\wedge(T-t_0))$. By Remark \ref{R:2.7}(i), every control in $\cU_{a_0}[t_0,T]$ is deterministic on $[t_0,t_0+t]$, and $R^{a_0}_{r-t_0}=a_0-(r-t_0)$ and $L_{(r-t_0-a_0)^+}=0$ for $r\in[t_0,t_0+t]$. Let $x$ solve $x'(r)=b_1(r,x(r),u)$ on $[t_0,t_0+t]$ with $x(t_0)=x_0$. Theorem \ref{T:3.9} with $\bar s=t_0+t$ and the constant control $u$ gives
\[
V(t_0,x_0,a_0)\le\int_{t_0}^{t_0+t}f_1(r,x(r),u)\dd r+V\bigl(t_0+t,x(t_0+t),a_0-t\bigr).
\]
Since $V\le\varphi+V(t_0,x_0,a_0)-\varphi(t_0,x_0,a_0)$ on $Q_T$,
\begin{align*}
0&\le\int_{t_0}^{t_0+t}f_1(r,x(r),u)\dd r+\varphi\bigl(t_0+t,x(t_0+t),a_0-t\bigr)-\varphi(t_0,x_0,a_0)\\
&=\int_{t_0}^{t_0+t}\bigl(f_1+\varphi_t+b_1\cdot D_x\varphi-\varphi_a\bigr)\bigl(r,x(r),u,a_0-(r-t_0)\bigr)\dd r ,
\end{align*}
where the integrand is evaluated at $(r,x(r),u)$ for $f_1$ and $b_1$ and at $(r,x(r),a_0-(r-t_0))$ for the derivatives of $\varphi$. Dividing by $t$ and letting $t\downarrow0$ gives $0\le f_1(t_0,x_0,u)+\varphi_t+b_1(t_0,x_0,u)\cdot D_x\varphi-\varphi_a$ at $(t_0,x_0,a_0)$. Since $u\in U$ is arbitrary, $\varphi_a-\varphi_t+H_1(t_0,x_0,-D_x\varphi)\le0$.

(ii) We next prove the interior supersolution property. Let $V-\varphi$ attain a global minimum at $(t_0,x_0,a_0)$ with $a_0>0$. Fix $\varepsilon>0$ and $t\in(0,a_0\wedge(T-t_0))$. By Theorem \ref{T:3.9} and Remark \ref{R:2.7}(i) there is a Borel function $u_t:[t_0,t_0+t]\to U$ such that, with $\xi_t$ the solution of $\xi_t'(r)=b_1(r,\xi_t(r),u_t(r))$, $\xi_t(t_0)=x_0$,
\[
V(t_0,x_0,a_0)+\varepsilon t\ge\int_{t_0}^{t_0+t}f_1(r,\xi_t(r),u_t(r))\dd r+V\bigl(t_0+t,\xi_t(t_0+t),a_0-t\bigr).
\]
Using $V\ge\varphi+V(t_0,x_0,a_0)-\varphi(t_0,x_0,a_0)$ and the chain rule,
\begin{align*}
\varepsilon t&\ge\int_{t_0}^{t_0+t}\bigl(f_1+\varphi_t+b_1\cdot D_x\varphi-\varphi_a\bigr)\dd r\\
&\ge\int_{t_0}^{t_0+t}\Bigl(\varphi_t-\varphi_a+\inf_{u\in U}\bigl(f_1(r,\xi_t(r),u)+b_1(r,\xi_t(r),u)\cdot D_x\varphi\bigr)\Bigr)\dd r ,
\end{align*}
where $f_1$ and $b_1$ in the first line are evaluated at $(r,\xi_t(r),u_t(r))$ and the derivatives of $\varphi$ at $(r,\xi_t(r),a_0-(r-t_0))$. By Hypothesis \ref{H:2.8}, $\sup_{r\le t_0+t}|\xi_t(r)-x_0|\le C(1+|x_0|)t$ with $C$ independent of $u_t$, and the integrand in the second line is a continuous function of $(r,\xi_t(r))$, because the infimum is taken over functions that are Lipschitz continuous in $(r,\xi)$ on bounded sets, uniformly in $u$. Dividing by $t$ and letting $t\downarrow0$ gives $\varepsilon\ge\varphi_t-\varphi_a-H_1(t_0,x_0,-D_x\varphi)$ at $(t_0,x_0,a_0)$. Since $\varepsilon>0$ is arbitrary, $\varphi_a-\varphi_t+H_1(t_0,x_0,-D_x\varphi)\ge0$.

(iii) We now prove the boundary subsolution property. Let $(t_0,x_0)\in[0,T)\times\RR^d$, $\varphi\in\cC^{1,2}$ and $\delta>0$, let $V_0-\varphi$ attain a global maximum on $[0,T]\times\RR^d$ at $(t_0,x_0)$, and put $c:=V_0(t_0,x_0)-\varphi(t_0,x_0)$. Since $V_0\le\varphi+c$, Lemma \ref{L:4.1T}(i) and (ii) give
\begin{equation}\label{e:4.13a}
V(s,x,a)=\cT_aV_0(s,x)\le\cT_a\varphi(s,x)+c\qquad\text{for all }(s,x,a)\in Q_T .
\end{equation}
Fix $u\in U$ and $t\in(0,T-t_0)$, and let $x:=x^{u}$ be the state process for the constant control $u$ in $\cU_0[t_0,T]$. Put $x_t:=x(t_0+t)$ and
\[
\Delta_t:=V(t_0+t,x_t,R_t)-V(t_0+t,x_t,0).
\]
On $\{R_t\le\delta\}$ we use \eqref{e:4.13a} and $\cT_0\varphi=\varphi$. On $\{R_t>\delta\}$ we use $V(t_0+t,x_t,R_t)=V_0(t_0+t,x_t)+\Delta_t$ and $V_0\le\varphi+c$. This gives
\[
V(t_0+t,x_t,R_t)\le\varphi(t_0+t,x_t)+c+\bigl(\cT_{R_t}\varphi-\varphi\bigr)(t_0+t,x_t)\ind_{\{0<R_t\le\delta\}}+\Delta_t\ind_{\{R_t>\delta\}} .
\]
By Theorem \ref{T:3.9} and $V(t_0,x_0,0)=\varphi(t_0,x_0)+c$,
\begin{equation}\label{e:4.13}
\begin{aligned}
&0\le\EE\Bigl[\int_{t_0}^{t_0+t}f_1(r,x(r),u)\dd r+\int_{t_0}^{t_0+t}f_2(r,x(r),u)\dd L_{r-t_0}\Bigr]\\
&\quad+\EE\bigl[\varphi(t_0+t,x_t)\bigr]-\varphi(t_0,x_0)+\EE\Bigl[\bigl(\cT_{R_t}\varphi-\varphi\bigr)(t_0+t,x_t)\ind_{\{0<R_t\le\delta\}}\Bigr]+\EE\bigl[\Delta_t\ind_{\{R_t>\delta\}}\bigr].
\end{aligned}
\end{equation}
The process $x$ is a continuous $\RR^d$-valued semimartingale with $\dd x(r)=b_1\,\dd r+b_2\dd L_{r-t_0}+{}\sigma\,\dd M_r$ and $\dd\langle x^i,x^j\rangle_r=(\sigma\sigma^{\trp})_{ij}\dd L_{r-t_0}$ by Lemma \ref{L:2.4}. The It\^o formula gives
\begin{align}
\EE\bigl[\varphi(t_0+t,x_t)\bigr]-\varphi(t_0,x_0)
&=\EE\int_{t_0}^{t_0+t}\bigl(\varphi_t+b_1\cdot D_x\varphi\bigr)(r,x(r))\dd r\notag\\
&\quad+\EE\int_{t_0}^{t_0+t}\Bigl(b_2\cdot D_x\varphi+{}\frac12\tr\bigl(\sigma\sigma^{\trp} D_x^2\varphi\bigr)\Bigr)(r,x(r))\dd L_{r-t_0} ,\label{e:4.14}
\end{align}
where $b_1$, $b_2$ and $\sigma$ are evaluated at $(r,x(r),u)$; the stochastic integral has zero mean because $D_x\varphi$ has polynomial growth and $x$ has moments of all orders by Lemma \ref{L:3.4}. Put
\begin{align*}
\Lambda_1(r,x')&:=f_1(r,x',u)+\varphi_t(r,x')+b_1(r,x',u)\cdot D_x\varphi(r,x'),\\
\Lambda_2(r,x')&:=f_2(r,x',u)+b_2(r,x',u)\cdot D_x\varphi(r,x')+{}\frac12\tr\bigl(\sigma\sigma^{\trp}(r,x',u)D_x^2\varphi(r,x')\bigr).
\end{align*} By \eqref{e:4.8}, $t^{-1}\EE\int_{t_0}^{t_0+t}\Lambda_1(r,x(r))\dd r\to\Lambda_1(t_0,x_0)$ as $t\downarrow0$. The Cauchy--Schwarz inequality and Lemma \ref{L:2.2}(v) give
\begin{align*}
&\Bigl|\EE\int_{t_0}^{t_0+t}\Lambda_2(r,x(r))\dd L_{r-t_0}-\Lambda_2(t_0,x_0)\,\EE[L_t]\Bigr|\le\EE\Bigl[L_t\sup_{r\in[t_0,t_0+t]}|\Lambda_2(r,x(r))-\Lambda_2(t_0,x_0)|\Bigr]\\
&\qquad\le C\,\EE[L_t]\Bigl(\EE\Bigl[\sup_{r\in[t_0,t_0+t]}|\Lambda_2(r,x(r))-\Lambda_2(t_0,x_0)|^2\Bigr]\Bigr)^{1/2},
\end{align*}
and the last expectation tends to $0$ by \eqref{e:4.8}. Finally, by \eqref{e:4.7}, \eqref{e:4.7b} and \eqref{e:4.6g}, the sum of the last two terms in \eqref{e:4.13}, divided by $\EE[L_t]$, converges to $\Dd[\varphi,V](t_0,x_0)$. We divide \eqref{e:4.13} by $\EE[L_t]$ and let $t\downarrow0$. Since $\lim_{t\downarrow0}t/\EE[L_t]=\kappa$ by Lemma \ref{L:2.2}(i), we obtain
\begin{align*}
0\le{}&\kappa\bigl(f_1(t_0,x_0,u)+\varphi_t(t_0,x_0) +b_1(t_0,x_0,u)\cdot D_x\varphi(t_0,x_0)\bigr)\\
&{}+f_2(t_0,x_0,u)+b_2(t_0,x_0,u)\cdot D_x\varphi(t_0,x_0)\\
&+\frac12\tr\bigl(\sigma\sigma^{\trp}(t_0,x_0,u)D_x^2\varphi(t_0,x_0)\bigr)+\Dd[\varphi,V](t_0,x_0).
\end{align*}
Taking the supremum over $u\in U$ of the negative of the right-hand side gives $-\Dd[\varphi,V]-\kappa\,\varphi_t+H_2(t_0,x_0,-D_x\varphi,-D_x^2\varphi)\le0$ at $(t_0,x_0)$.

(iv) Finally we prove the boundary supersolution property. Let $\varphi\in\cC^{1,2}$ and $\delta>0$, let $V_0-\varphi$ attain a global minimum on $[0,T]\times\RR^d$ at $(t_0,x_0)$, and put $c:=V_0(t_0,x_0)-\varphi(t_0,x_0)$. Now $V_0\ge\varphi+c$, so $V(s,x,a)\ge\cT_a\varphi(s,x)+c$ for all $(s,x,a)\in Q_T$ by Lemma \ref{L:4.1T}, and as above,
\[
V(t_0+t,x_t,R_t)\ge\varphi(t_0+t,x_t)+c+\bigl(\cT_{R_t}\varphi-\varphi\bigr)(t_0+t,x_t)\ind_{\{0<R_t\le\delta\}}+\Delta_t\ind_{\{R_t>\delta\}}
\]
for every admissible control. Fix $\varepsilon>0$ and $t\in(0,T-t_0)$. By Theorem \ref{T:3.9} there is $u_t\in\cU_0[t_0,T]$ such that, with $x:=x^{u_t}$, $x_t:=x(t_0+t)$ and $\Delta_t$ as above,
\begin{align*}
\varepsilon\,\EE[L_t]\ge{}&\EE\Bigl[\int_{t_0}^{t_0+t}f_1(r,x(r),u_t(r))\dd r+\int_{t_0}^{t_0+t}f_2(r,x(r),u_t(r))\dd L_{r-t_0}\Bigr]\\
&+\EE\bigl[\varphi(t_0+t,x_t)\bigr]-\varphi(t_0,x_0)
+\EE\Bigl[\bigl(\cT_{R_t}\varphi-\varphi\bigr)(t_0+t,x_t)\ind_{\{0<R_t\le\delta\}}\Bigr]+\EE\bigl[\Delta_t\ind_{\{R_t>\delta\}}\bigr].
\end{align*}
Denote the sum of the last two terms by $N_t$. Define
\begin{align*}
\Lambda_3(r,x')&:=\varphi_t(r,x')+\inf_{u\in U}\bigl(f_1(r,x',u)+b_1(r,x',u)\cdot D_x\varphi(r,x')\bigr),\\
\Lambda_4(r,x')&:=\kappa\,\varphi_t(r,x')
+\inf_{u\in U}\Bigl(\kappa(f_1+b_1\cdot D_x\varphi){}+f_2+b_2\cdot D_x\varphi+\frac12\tr(\sigma\sigma^{\trp} D_x^2\varphi)\Bigr)(r,x',u).
\end{align*}
Both are continuous with polynomial growth, by Hypothesis \ref{H:2.8} and the polynomial bounds on the derivatives of $\varphi$. We apply the It\^o formula as in \eqref{e:4.14} with the control $u_t$. By Lemma \ref{L:2.1}, almost surely $\dd r=\kappa\dd L_{r-t_0}+\ind_{\{R_{r-t_0}>0\}}\dd r$ as measures on $[t_0,T]$. We use this decomposition in the integral of $f_1+\varphi_t+b_1\cdot D_x\varphi$ with respect to $\dd r$. With respect to $\dd L_{r-t_0}$ the total integrand is then $\kappa(f_1+\varphi_t+b_1\cdot D_x\varphi){}+f_2+b_2\cdot D_x\varphi+\frac12\tr(\sigma\sigma^{\trp} D_x^2\varphi)$, which is at least $\Lambda_4(r,x(r))$, and on $\{R_{r-t_0}>0\}$ the integrand with respect to $\dd r$ is at least $\Lambda_3(r,x(r))$. Hence
\begin{equation}\label{e:4.15}
\varepsilon\,\EE[L_t]\ge\EE\int_{t_0}^{t_0+t}\Lambda_4(r,x(r))\dd L_{r-t_0}
 +\EE\int_{t_0}^{t_0+t}\ind_{\{R_{r-t_0}>0\}}\Lambda_3(r,x(r))\dd r+N_t .
\end{equation}
By Lemma \ref{L:2.1}, $\EE\int_{t_0}^{t_0+t}\ind_{\{R_{r-t_0}>0\}}\dd r=t-\kappa\,\EE[L_t]$. Since $|\Lambda_3(r,x')|\le C(1+|x'|^q)$, the Cauchy--Schwarz inequality in $\dd r\otimes\dd\PP$ and Lemma \ref{L:3.4} give
\[
\Bigl|\EE\int_{t_0}^{t_0+t}\ind_{\{R_{r-t_0}>0\}}\Lambda_3(r,x(r))\dd r\Bigr|\le\bigl(t-\kappa\,\EE[L_t]\bigr)^{1/2}(C t)^{1/2}=\EE[L_t]\Bigl(\Bigl(\frac t{\EE[L_t]}-\kappa\Bigr)\frac{Ct}{\EE[L_t]}\Bigr)^{1/2},
\]
uniformly in $u_t$, and the right-hand side is $o(\EE[L_t])$ as $t\downarrow0$ by Lemma \ref{L:2.2}(i). By \eqref{e:4.8} and Lemma \ref{L:2.2}(v), as in the subsolution case, we have, uniformly in $u_t$,
\[
\lim_{t\downarrow0}\frac1{\EE[L_t]}\,\EE\int_{t_0}^{t_0+t}\Lambda_4(r,x(r))\dd L_{r-t_0}=\Lambda_4(t_0,x_0),
\]
and $\bigl(\EE[L_t]\bigr)^{-1}N_t\to\Dd[\varphi,V](t_0,x_0)$ uniformly in $u_t$ by \eqref{e:4.7} and \eqref{e:4.7b}. Dividing \eqref{e:4.15} by $\EE[L_t]$ and letting $t\downarrow0$ gives
$\varepsilon\ge\Lambda_4(t_0,x_0)+\Dd[\varphi,V](t_0,x_0)$. Since $\Lambda_4(t_0,x_0)=\kappa\,\varphi_t(t_0,x_0)-H_2(t_0,x_0,-D_x\varphi,-D_x^2\varphi)$ and $\varepsilon>0$ is arbitrary, we obtain $-\Dd[\varphi,V]-\kappa\,\varphi_t+H_2(t_0,x_0,-D_x\varphi,-D_x^2\varphi)\ge0$ at $(t_0,x_0)$.
\end{proof}

\subsection{Comparison principle and uniqueness}\label{SS:4.3}

The proof of the comparison principle compares a subsolution and a supersolution at two different points, as is standard in the theory of viscosity solutions. Instead of the difference $\uw(t,x,a)-\ow(t,x,a)$ of a subsolution $\uw$ and a supersolution $\ow$, one maximizes $\uw(t,x,a)-\ow(s,y,a)$ minus the penalty $\frac n2(|t-s|^2+|x-y|^2)$, which forces the distance between the two points to tend to $0$ as $n\to\infty$.

\begin{lemma}\label{L:4.4}
There is a nondecreasing function $\chi\in C^1([0,\infty))$ such that
\begin{equation}\label{e:4.16}
\chi(0)=0,\qquad\lim_{r\to\infty}\chi(r)=\infty,\qquad0\le\chi'\le1,\qquad K_\nu:=\int_{(0,\infty)}\chi(r)\,\nu(\dd r)<\infty .
\end{equation}
\end{lemma}

\begin{proof}
Since $\nu([1,\infty))<\infty$, we can choose $2\le z_1<z_2<\cdots$ with $z_{k+1}-z_k\ge1$ and $\nu([z_k,\infty))\le2^{-k}$ for all $k\ge1$. Define the piecewise linear function $\wt\chi$ on $\RR$ by
\[
\wt\chi(r):=r\ \text{ for }r\le\tfrac32,\qquad
\wt\chi(r):=\tfrac32+\sum_{k\ge1}\frac{(r\wedge z_{k+1}-z_k)^+}{z_{k+1}-z_k}\ \text{ for }r>\tfrac32 .
\]
Then $\wt\chi$ is nondecreasing and Lipschitz continuous with constant $1$, it is constant on $[\frac32,z_1]$, and $\wt\chi(r)=\frac32+k$ for $r\in[z_{k+1},z_{k+2}]$, so $\wt\chi(r)\to\infty$ as $r\to\infty$. Let $\varrho$ be an even smooth probability density on $\RR$ supported in $[-\frac12,\frac12]$, and put $\chi:=\varrho*\wt\chi$ restricted to $[0,\infty)$. Then $\chi\in C^\infty$, $\chi$ is nondecreasing, $0\le\chi'\le1$, and $\wt\chi(r-\frac12)\le\chi(r)\le\wt\chi(r+\frac12)\le\wt\chi(r)+\frac12$. Since $\wt\chi$ is linear on $[-\frac12,\frac32]$ and $\varrho$ is even, $\chi(r)=r$ on $[0,1]$; in particular $\chi(0)=0$. Finally, $\chi\le3$ on $(1,z_2)$ and $\chi\le k+2$ on $[z_k,z_{k+1})$ for $k\ge2$, hence
\begin{align*}
\int_{(0,\infty)}\chi\,\dd\nu&\le\int_{(0,1]}r\,\nu(\dd r)+3\,\nu((1,\infty))+\sum_{k\ge2}(k+2)\,\nu([z_k,\infty))\\
&\le\int_{(0,1]}r\,\nu(\dd r)+3\,\nu((1,\infty))+\sum_{k\ge2}\frac{k+2}{2^{k}}<\infty .
\qedhere
\end{align*}
\end{proof}

We fix $\chi$ as in Lemma \ref{L:4.4} for the rest of the section. Next we modify a supersolution so that it satisfies the supersolution inequalities with a strictly positive right-hand side. Such a function is called a strict supersolution. Let $c_1:=\int_{(0,\infty)}(z\wedge T)\,\nu(\dd z)<\infty$ and $C_1:=2C_b(C_b+1)$ with the constant $C_b$ of \eqref{e:4.6b}, and recall that $\Phi(\mu)-\kappa\mu=\int_{(0,\infty)}(1-e^{-\mu z})\,\nu(\dd z)$ for $\mu>0$. We fix constants $\mu\ge1$ and $\lambda\ge\mu+4c_0+1$ such that
\begin{equation}\label{e:4.17a}
\Phi(\mu)-\kappa\mu+2\kappa\lambda\ge2C_1c_1+8\kappa c_0{}+8c_0+4c_0^2+2 .
\end{equation}
This is possible. If $\kappa>0$, we take $\mu=1$ and $\lambda$ large. If $\kappa=0$, then $\nu$ is an infinite measure, so that $\lim_{\mu\to\infty}\Phi(\mu)=\infty$ by monotone convergence, and we take $\mu$ large and $\lambda:=\mu+4c_0+1$. We also fix $\delta_1>0$ such that
\begin{equation}\label{e:4.17b}
\int_{(\delta_1,\infty)}(1-e^{-\mu z})\,\nu(\dd z)\ge\Phi(\mu)-\kappa\mu-1 ,
\end{equation}
and we put
\begin{equation}\label{e:4.17}
\Theta_*(t,x):=e^{\lambda(T-t)}(1+|x|^2),\qquad\Theta(t,x,a):=\Theta_*(t,x)\bigl(1+e^{-\mu a}\bigr).
\end{equation}
The factor $1+e^{-\mu a}$ is needed for $\kappa=0$. In that case the boundary equation in \eqref{e:4.5} contains no derivative in $t$, and the strict inequality on $\{a=0\}$ is obtained from the jumps of the overshoot.

\begin{lemma}[Strict supersolutions]\label{L:4.5}
Let $\ow\in\cV_K$ be a viscosity supersolution of \eqref{e:4.5} and $\varepsilon>0$. Put $\ow^\varepsilon:=\ow+\varepsilon\Theta$. Then $\ow^\varepsilon$ is continuous on $Q_T$, $\ow^\varepsilon(T,x,a)\ge h(x)+\varepsilon(1+|x|^2)$, and the following two statements hold.
\begin{enumerate}
\item[(i)] If $(t_0,x_0,a_0)\in[0,T)\times\RR^d\times(0,\infty)$, $\phi\in\cC^{1,2,1}$ and $\ow^\varepsilon-\phi$ attains a global minimum at $(t_0,x_0,a_0)$, then
$\phi_a-\phi_t+H_1(t_0,x_0,-D_x\phi)\ge\varepsilon\Theta_*(t_0,x_0)$ at $(t_0,x_0,a_0)$.
\item[(ii)] If $(t_0,x_0)\in[0,T)\times\RR^d$, $\phi\in\cC^{1,2}$ and $\ow^\varepsilon_0-\phi$ attains a global minimum on $[0,T]\times\RR^d$ at $(t_0,x_0)$, then for every $\delta\in(0,\delta_1]$,
\[
-\Dd[\phi,\ow^\varepsilon](t_0,x_0)-\kappa\,\phi_t(t_0,x_0)+H_2\bigl(t_0,x_0,-D_x\phi,-D_x^2\phi\bigr)\ge\varepsilon\Theta_*(t_0,x_0) .
\]
Here $\Dd[\phi,\ow^\varepsilon]$ is defined by \eqref{e:4.6g} with $w=\ow^\varepsilon$. The second integral in \eqref{e:4.6g} converges absolutely, because $|\ow^\varepsilon(t,x,z)-\ow^\varepsilon(t,x,0)|\le2K(1+|x|)+\varepsilon\Theta_*(t,x)$.
\end{enumerate}
\end{lemma}

\begin{proof}
Let Hypothesis \ref{H:2.8} hold and let $\ow$, $\varepsilon$ be as in the statement. We have $\Theta_t=-\lambda\Theta$, $D_x\Theta=2xe^{\lambda(T-t)}(1+e^{-\mu a})$ and $D_x^2\Theta=2e^{\lambda(T-t)}(1+e^{-\mu a})I$, where $I$ is the $d\times d$ identity. By Hypothesis \ref{H:2.8} and $\tr(\sigma\sigma^{\trp})=|\sigma|^2$, for all $u\in U$,
\begin{equation}\label{e:4.18}
\begin{aligned}
|b_i(t,x,u)\cdot D_x\Theta(t,x,a)|&\le 4c_0\,\Theta(t,x,a),\qquad i=1,2,\\
\frac12\bigl|\tr\bigl(\sigma\sigma^{\trp}(t,x,u)D_x^2\Theta(t,x,a)\bigr)\bigr|&\le2c_0^2\,\Theta(t,x,a).
\end{aligned}
\end{equation}
Moreover, for $(t,x)\in[0,T]\times\RR^d$, $u\in\cB([0,T];U)$, $z\ge0$ and $\xi:=\xi^{t,x,u}$, \eqref{e:4.6b} gives
\begin{equation}\label{e:4.18b}
\Theta_*\bigl(t_z,\xi(t_z)\bigr)-\Theta_*(t,x)\le e^{\lambda(T-t)}\bigl(|\xi(t_z)|+|x|\bigr)\,\bigl|\xi(t_z)-x\bigr|\le C_1(z\wedge T)\,\Theta_*(t,x),
\end{equation}
because $e^{\lambda(T-t_z)}\le e^{\lambda(T-t)}$ and $(1+|x|)^2\le2(1+|x|^2)$. The continuity of $\ow^\varepsilon$ follows from the continuity of $\ow$ and $\Theta$. The terminal inequality follows from $\ow(T,x,a)\ge h(x)$ and $\Theta(T,x,a)\ge1+|x|^2$.

(i) Let $\phi$ be as in (i) and put $\psi:=\phi-\varepsilon\Theta\in\cC^{1,2,1}$. Then $\ow-\psi$ attains a global minimum at $(t_0,x_0,a_0)$, so $\psi_a-\psi_t+H_1(t_0,x_0,-D_x\psi)\ge0$ there. We have $\psi_a=\phi_a+\varepsilon\mu e^{-\mu a}\Theta_*$, $\psi_t=\phi_t+\varepsilon\lambda\Theta$ and $-D_x\psi=-D_x\phi+\varepsilon D_x\Theta$. The inequality $|\sup_uA_u-\sup_uB_u|\le\sup_u|A_u-B_u|$ and \eqref{e:4.18} give $H_1(t_0,x_0,-D_x\phi+\varepsilon D_x\Theta)\le H_1(t_0,x_0,-D_x\phi)+4c_0\varepsilon\Theta$. Since $\Theta_*\le\Theta$, $e^{-\mu a}\le1$ and $\lambda\ge\mu+4c_0+1$, it follows that
\[
\phi_a-\phi_t+H_1(t_0,x_0,-D_x\phi)\ge\varepsilon(\lambda-4c_0)\Theta-\varepsilon\mu e^{-\mu a_0}\Theta_*\ge\varepsilon(\lambda-4c_0-\mu)\Theta_*\ge\varepsilon\Theta_*(t_0,x_0) .
\]

(ii) Let $\phi$ be as in (ii) and $\delta\in(0,\delta_1]$. Note that $\Theta(t,x,0)=2\Theta_*(t,x)$, and put $\psi:=\phi-2\varepsilon\Theta_*\in\cC^{1,2}$. Then $\ow_0-\psi$ attains a global minimum at $(t_0,x_0)$, so
\begin{equation}\label{e:4.18c}
-\Dd[\psi,\ow](t_0,x_0)-\kappa\,\psi_t(t_0,x_0)+H_2\bigl(t_0,x_0,-D_x\psi,-D_x^2\psi\bigr)\ge0 .
\end{equation}
We compare the three terms with those for $\phi$. First, $-\kappa\,\psi_t=-\kappa\,\phi_t-2\varepsilon\kappa\lambda\Theta_*$. Second, by \eqref{e:4.1} and \eqref{e:4.18}, $H_2(t_0,x_0,-D_x\psi,-D_x^2\psi)\le H_2(t_0,x_0,-D_x\phi,-D_x^2\phi)+2\varepsilon(4\kappa c_0{}+4c_0+2c_0^2)\Theta_*$. Third, by \eqref{e:4.6c} and \eqref{e:4.18b}, for every $z>0$,
\begin{align*}
\cT_z\psi(t_0,x_0)&\ge\cT_z\phi(t_0,x_0)-2\varepsilon\sup_{u\in\cB([0,T];U)}\Theta_*\bigl((t_0)_z,\xi^{t_0,x_0,u}((t_0)_z)\bigr)\\
&\ge\cT_z\phi(t_0,x_0)-2\varepsilon\bigl(1+C_1(z\wedge T)\bigr)\Theta_*(t_0,x_0),
\end{align*}
so $\cT_z\psi-\psi\ge\cT_z\phi-\phi-2\varepsilon C_1(z\wedge T)\Theta_*$ at $(t_0,x_0)$. Moreover $\ow(t_0,x_0,z)-\ow(t_0,x_0,0)=\ow^\varepsilon(t_0,x_0,z)-\ow^\varepsilon(t_0,x_0,0)+\varepsilon(1-e^{-\mu z})\Theta_*(t_0,x_0)$. By \eqref{e:4.6g} and \eqref{e:4.17b},
\[
\Dd[\psi,\ow](t_0,x_0)\ge\Dd[\phi,\ow^\varepsilon](t_0,x_0)-2\varepsilon C_1c_1\Theta_*(t_0,x_0)+\varepsilon\bigl(\Phi(\mu)-\kappa\mu-1\bigr)\Theta_*(t_0,x_0).
\]
Inserting these three facts in \eqref{e:4.18c} and using \eqref{e:4.17a}, we obtain
\begin{align*}
&-\Dd[\phi,\ow^\varepsilon](t_0,x_0)-\kappa\,\phi_t+H_2\bigl(t_0,x_0,-D_x\phi,-D_x^2\phi\bigr)\\
&\qquad\ge\varepsilon\bigl(\Phi(\mu)-\kappa\mu-1+2\kappa\lambda-2C_1c_1-8\kappa c_0{}-8c_0-4c_0^2\bigr)\Theta_*(t_0,x_0)\ge\varepsilon\Theta_*(t_0,x_0).\qedhere
\end{align*}
\end{proof}

\begin{lemma}\label{L:4.6}
Let $\uw,\ow\in\cV_K$ with $\uw(T,\cdot,\cdot)\le h\le \ow(T,\cdot,\cdot)$, let $\varepsilon,\eta>0$, $\ow^\varepsilon:=\ow+\varepsilon\Theta$, and for $n\ge1$ and $(t,x,a),(s,y,a)\in Q_T$ put
\begin{equation}\label{e:4.19}
\Phi_n(t,x,s,y,a):=\uw(t,x,a)-\ow^\varepsilon(s,y,a)-\frac n2\bigl(|t-s|^2+|x-y|^2\bigr)-\eta\chi(a) .
\end{equation}
Assume that $\sup_{Q_T}(\uw-\ow^\varepsilon-\eta\chi)>0$. Then for every $n$ the function $\Phi_n$ attains its maximum at some point $(t_n,x_n,s_n,y_n,a_n)$, all these points lie in a compact set independent of $n$, and along a subsequence
\begin{equation}\label{e:4.20}
(t_n,x_n,s_n,y_n,a_n)\to(\bar t,\bar x,\bar t,\bar x,\bar a),\qquad n\bigl(|t_n-s_n|^2+|x_n-y_n|^2\bigr)\to0,\qquad\bar t<T .
\end{equation}
In particular $t_n<T$ and $s_n<T$ for all sufficiently large $n$ in the subsequence.
\end{lemma}

\begin{proof}
Let $\uw,\ow$ be as in the statement. By \eqref{e:G}, $\Phi_n\le K(2+|x|+|y|)-\varepsilon(1+|y|^2)-\frac12|x-y|^2-\eta\chi(a)$ for $n\ge1$. The right-hand side tends to $-\infty$ as $|x|+|y|+a\to\infty$, because $|x|\le|y|+|x-y|$ and $\chi(a)\to\infty$. The function $\Phi_n$ is continuous and positive at some point. Therefore it attains its maximum, and the maximizers lie in a compact set $\mathcal K$ independent of $n$. Take a subsequence along which they converge, to $(\bar t,\bar x,\bar s,\bar y,\bar a)$ say. Since $\Phi_n(t_n,x_n,s_n,y_n,a_n)>0$ and $\uw-\ow^\varepsilon-\eta\chi$ is bounded on $\mathcal K$, we have $n(|t_n-s_n|^2+|x_n-y_n|^2)\le C$, so $\bar s=\bar t$ and $\bar y=\bar x$. Comparing the maximum of $\Phi_n$ with its value at the point $(s_n,y_n,s_n,y_n,a_n)$ gives $\frac n2(|t_n-s_n|^2+|x_n-y_n|^2)\le \uw(t_n,x_n,a_n)-\uw(s_n,y_n,a_n)$, and the right-hand side tends to $0$ by the uniform continuity of $\uw$ on $\mathcal K$. Passing to the limit in $\Phi_n(t_n,x_n,s_n,y_n,a_n)\ge\sup_{Q_T}(\uw-\ow^\varepsilon-\eta\chi)>0$ shows that $(\uw-\ow^\varepsilon-\eta\chi)(\bar t,\bar x,\bar a)>0$. At $t=T$ we have $\uw-\ow^\varepsilon-\eta\chi\le h-h-\varepsilon(1+|x|^2)<0$, hence $\bar t<T$.
\end{proof}

The boundary equation in \eqref{e:4.5} is of second order in $x$. The next lemma provides second-order information at a maximum point of the function $(t,x,s,y)\mapsto \uw_0(t,x)-\ow^\varepsilon_0(s,y)$ penalized by $\frac n2(|t-s|^2+|x-y|^2)$, where $\uw_0$ and $\ow^\varepsilon_0$ are the restrictions to $\{a=0\}$. We write $\cO:=[0,T]\times\RR^d$ and $\widehat z=(\widehat t,\widehat x)$ for the points of $\cO$, and we denote by $D$ and $D^2$ the gradient and the Hessian with respect to $(t,x)\in\RR^{1+d}$.

We recall the notion of semijets from \cite[Section 2]{CIL}. For a function $\psi$ on $\cO$ and $\widehat z\in\cO$, the second-order \emph{superjet} $J^{2,+}\psi(\widehat z)$ is the set of pairs $(\mathfrak p,\mathcal X)$ of a vector $\mathfrak p\in\RR^{1+d}$ and a symmetric $(1+d)\times(1+d)$ matrix $\mathcal X$ such that
\[
\psi(z)\le\psi(\widehat z)+\mathfrak p\cdot(z-\widehat z)+\tfrac12(z-\widehat z)\cdot\mathcal X(z-\widehat z)+o\bigl(|z-\widehat z|^2\bigr)\qquad\text{as }z\to\widehat z,\ z\in\cO ,
\]
and the second-order \emph{subjet} is $J^{2,-}\psi(\widehat z):=-J^{2,+}(-\psi)(\widehat z)$. Superjets and subjets are together called \emph{semijets}. They play the role of the pair $(D\psi(\widehat z),D^2\psi(\widehat z))$ for functions that are not differentiable: if $\psi$ is twice continuously differentiable in a neighborhood of $\widehat z$ in $\cO$, then this pair belongs to both $J^{2,+}\psi(\widehat z)$ and $J^{2,-}\psi(\widehat z)$. For $\mathfrak p\in\RR^{1+d}$ we write $\mathfrak p=(q,p)$ with $q\in\RR$ and $p\in\RR^d$, and for a symmetric $(1+d)\times(1+d)$ matrix $\mathcal X$ we denote by $X\in\Sd$ its block that corresponds to the $x$-variables.

The theorem of sums \cite[Theorem 3.2]{CIL} provides only semijets of the two functions at such a maximum point. The first integral in \eqref{e:4.6g} depends on the test function, so we also need test functions whose first derivatives are bounded. We therefore use the nonlocal version of the theorem of sums of Barles and Imbert \cite[Lemma 1]{BarlesImbert}, applied in the variables $(t,x)$.

\begin{lemma}[Semijets and test functions at the boundary]\label{L:4.7}
Let $\uw\in\cV_K$ satisfy the subsolution condition of Definition \ref{D:4.1}(ii). Let $\ow\in\cV_K$ satisfy the supersolution condition of Definition \ref{D:4.1}(ii), let $\varepsilon>0$ and $\ow^\varepsilon:=\ow+\varepsilon\Theta$. Let $n\ge1$ and let the function
\[
(t,x,s,y)\mapsto \uw_0(t,x)-\ow^\varepsilon_0(s,y)-\frac n2\bigl(|t-s|^2+|x-y|^2\bigr)
\]
attain its maximum over $\cO\times\cO$ at $(t_n,x_n,s_n,y_n)$ with $t_n<T$ and $s_n<T$. Put $q_n:=n(t_n-s_n)$ and $p_n:=n(x_n-y_n)\in\RR^d$. Then there are $\alpha_0>0$ and a function $\varrho:(0,\alpha_0]\to[0,\infty)$ with $\lim_{\alpha\downarrow0}\varrho(\alpha)=0$ such that for every $\alpha\in(0,\alpha_0]$ there are $X,Y\in\Sd$ and constants $C\ge0$ and $\delta_0\in(0,\delta_1]$ with the following properties. For all $\zeta,\zeta'\in\RR^d$,
\begin{equation}\label{e:4.21}
\zeta^{\trp} X\zeta-\zeta'^{\trp} Y\zeta'\le n|\zeta-\zeta'|^2+\varrho(\alpha)\bigl(|\zeta|^2+|\zeta'|^2\bigr),
\end{equation}
and for every $\delta\in(0,\delta_0]$,
\begin{equation}\label{e:4.22}
\begin{aligned}
&-\int_{(\delta,\infty)}\bigl(\uw(t_n,x_n,r)-\uw(t_n,x_n,0)\bigr)\nu(\dd r)-\kappa\,q_n+H_2(t_n,x_n,-p_n,-X)\\
&\qquad\le C\int_{(0,\delta]}r\,\nu(\dd r),
\end{aligned}
\end{equation}
\begin{equation}\label{e:4.23}
\begin{aligned}
&-\int_{(\delta,\infty)}\bigl(\ow^\varepsilon(s_n,y_n,r)-\ow^\varepsilon(s_n,y_n,0)\bigr)\nu(\dd r)-\kappa\,q_n+H_2(s_n,y_n,-p_n,-Y)\\
&\qquad\ge\varepsilon\Theta_*(s_n,y_n)-C\int_{(0,\delta]}r\,\nu(\dd r).
\end{aligned}
\end{equation}
\end{lemma}

\begin{proof}
Let Hypothesis \ref{H:2.8} hold and let $\uw$, $\ow$, $\varepsilon$ and $n$ be as in the statement.

(i) We first relate semijets to test functions. We claim the following. Let $\widehat z=(\widehat t,\widehat x)\in\cO$ with $\widehat t<T$, and let $\varphi\in\cC^{1,2}$ be twice continuously differentiable in $(t,x)$ in a neighborhood of $\widehat z$ in $\cO$.
\begin{enumerate}
\item[(a)] If $\uw_0-\varphi$ attains a global maximum on $\cO$ at $\widehat z$, and $(\mathfrak p,\mathcal X)\in J^{2,+}\uw_0(\widehat z)$ with $\mathfrak p=D\varphi(\widehat z)$ and $\mathcal X\le D^2\varphi(\widehat z)$, then for every $\delta>0$,
\[
-\Dd[\varphi,\uw](\widehat z)-\kappa\,q+H_2(\widehat t,\widehat x,-p,-X)\le0 .
\]
\item[(b)] If $\ow^\varepsilon_0-\varphi$ attains a global minimum on $\cO$ at $\widehat z$, and $(\mathfrak p,\mathcal Y)\in J^{2,-}\ow^\varepsilon_0(\widehat z)$ with $\mathfrak p=D\varphi(\widehat z)$ and $\mathcal Y\ge D^2\varphi(\widehat z)$, then for every $\delta\in(0,\delta_1]$,
\[
-\Dd[\varphi,\ow^\varepsilon](\widehat z)-\kappa\,q+H_2(\widehat t,\widehat x,-p,-Y)\ge\varepsilon\Theta_*(\widehat z) .
\]
\end{enumerate}
To prove (a), let $\vartheta>0$, put $c:=\uw_0(\widehat z)-\varphi(\widehat z)$, and define on $\cO$
\[
\varphi^\vartheta(z):=\varphi(z)+\vartheta|z-\widehat z|^2,\qquad\psi(z):=\uw_0(\widehat z)+\mathfrak p\cdot(z-\widehat z)+\tfrac12(z-\widehat z)\cdot(\mathcal X+\vartheta I)(z-\widehat z).
\]
By the definition of the superjet there is $\varsigma>0$ such that $\uw_0\le\psi$ on $\cO\cap B(\widehat z,\varsigma)$, where $B(\widehat z,\varsigma)$ is the ball in $\RR^{1+d}$. The function $\varphi^\vartheta+c-\psi$ vanishes at $\widehat z$ together with its gradient, and its Hessian at $\widehat z$ is $D^2\varphi(\widehat z)-\mathcal X+\vartheta I\ge\vartheta I$. Hence, after decreasing $\varsigma$, $\psi\le\varphi^\vartheta+c$ on $\cO\cap B(\widehat z,\varsigma)$. Let $\beta$ be a smooth function on $\RR^{1+d}$ with $0\le\beta\le1$, $\beta=1$ on $B(\widehat z,\varsigma/4)$ and $\beta=0$ outside $B(\widehat z,\varsigma/2)$, and put
\[
\wt\varphi:=\beta\,\psi+(1-\beta)\,(\varphi^\vartheta+c).
\]
Then $\wt\varphi\in\cC^{1,2}$, $\wt\varphi=\psi$ near $\widehat z$, and $\uw_0\le\wt\varphi\le\varphi^\vartheta+c$ on $\cO$ with equalities at $\widehat z$, because $\uw_0\le\varphi+c\le\varphi^\vartheta+c$ on $\cO$. Thus $\uw_0-\wt\varphi$ attains a global maximum at $\widehat z$, and Definition \ref{D:4.1}(ii) with the test function $\wt\varphi$ gives
\[
-\Dd[\wt\varphi,\uw](\widehat z)-\kappa\,q+H_2\bigl(\widehat t,\widehat x,-p,-X-\vartheta I\bigr)\le0 ,
\]
where $I$ is the $d\times d$ identity. By Lemma \ref{L:4.1T}(i), $\cT_r\wt\varphi(\widehat z)-\wt\varphi(\widehat z)\le\cT_r\varphi^\vartheta(\widehat z)-\varphi^\vartheta(\widehat z)$. Moreover, \eqref{e:4.6c} and \eqref{e:4.6b} give $\cT_r\varphi^\vartheta(\widehat z)\le\cT_r\varphi(\widehat z)+\vartheta\,C(r\wedge T)$ with a constant $C$ that depends only on $\widehat x$, $c_0$ and $T$. Hence $\Dd[\wt\varphi,\uw](\widehat z)\le\Dd[\varphi,\uw](\widehat z)+\vartheta Cc_1$, and
\[
-\Dd[\varphi,\uw](\widehat z)-\kappa\,q+H_2\bigl(\widehat t,\widehat x,-p,-X-\vartheta I\bigr)\le\vartheta Cc_1 .
\]
Letting $\vartheta\downarrow0$ and using the continuity of $H_2$ gives (a). The proof of (b) is the same, with $\varphi^\vartheta:=\varphi-\vartheta|z-\widehat z|^2$, $\psi(z):=\ow^\varepsilon_0(\widehat z)+\mathfrak p\cdot(z-\widehat z)+\frac12(z-\widehat z)\cdot(\mathcal Y-\vartheta I)(z-\widehat z)$, all inequalities reversed, and Lemma \ref{L:4.5}(ii) in place of Definition \ref{D:4.1}(ii).

(ii) We next apply the nonlocal version of the theorem of sums. Write $\bar z:=(t_n,x_n)$, $\bar z':=(s_n,y_n)$ and $\varphi(z,z'):=\frac n2|z-z'|^2+c_n$ for $z,z'\in\RR^{1+d}$, where the constant $c_n$ is chosen such that the maximum of $\uw_0(z)-\ow^\varepsilon_0(z')-\varphi(z,z')$ over $\cO\times\cO$, which is attained at $(\bar z,\bar z')$, is zero. We apply \cite[Lemma 1]{BarlesImbert} to the functions $\uw_0$ and $\ow^\varepsilon_0$ on the closed set $\cO\subset\RR^{1+d}$; see \cite[Remark 3]{BarlesImbert} for functions defined on a closed set. It provides $\alpha_0>0$ such that for every $\alpha\in(0,\alpha_0]$ there are a function $\varphi_\alpha$ on $\RR^{1+d}\times\RR^{1+d}$, which is twice continuously differentiable in the ball $B((\bar z,\bar z'),1)$, sequences $z_k\to\bar z$ and $z'_k\to\bar z'$ in $\cO$, symmetric matrices $\mathcal X_k$, $\mathcal Y_k$ and continuous functions $\varphi_k$ on $\RR^{1+d}\times\RR^{1+d}$ with the following properties.
\begin{enumerate}
\item[(1)] $\varphi_k\to\varphi_\alpha$ uniformly on $\RR^{1+d}\times\RR^{1+d}$ and in $C^2(B((\bar z,\bar z'),1))$.
\item[(2)] $(z_k,z'_k)$ is a global maximum point of $\uw_0(z)-\ow^\varepsilon_0(z')-\varphi_k(z,z')$ over $\cO\times\cO$.
\item[(3)] $(\mathfrak p_k,\mathcal X_k)\in J^{2,+}\uw_0(z_k)$ and $(\mathfrak p'_k,\mathcal Y_k)\in J^{2,-}\ow^\varepsilon_0(z'_k)$, where $\mathfrak p_k:=D_z\varphi_k(z_k,z'_k)$ and $\mathfrak p'_k:=-D_{z'}\varphi_k(z_k,z'_k)$.
\item[(4)] $-\alpha^{-1}I\le\begin{psmallmatrix}\mathcal X_k&0\\0&-\mathcal Y_k\end{psmallmatrix}\le D^2\varphi_k(z_k,z'_k)$, where $D^2\varphi_k$ is the Hessian in $(z,z')$.
\item[(5)] $D\varphi_\alpha(\bar z,\bar z')=D\varphi(\bar z,\bar z')$ and $D^2\varphi_\alpha(\bar z,\bar z')=D^2\varphi(\bar z,\bar z')+E_\alpha$ with $\lim_{\alpha\downarrow0}|E_\alpha|=0$.
\end{enumerate}
The function $\varphi_\alpha$ is the regularization of $\varphi$ defined in \cite[Subsection 4.1]{BarlesImbert}; it satisfies $0\le\varphi_\alpha(z,z')-c_n\le C_n(1+|z|^2+|z'|^2)$. Property (5) is \cite[(31) in Corollary 1]{BarlesImbert}. The identities for $\mathfrak p_k$ and $\mathfrak p'_k$ in (3) follow from the proof of \cite[Lemma 1]{BarlesImbert}, where the elements of the semijets are obtained from the derivatives of regularized functions at a maximum point; they are used in \cite[Corollary 1]{BarlesImbert}. Put $\varrho(\alpha):=|E_\alpha|$.

(iii) We now construct global test functions. Fix $\alpha\in(0,\alpha_0]$. By (1), for all large $k$ we have $|\varphi_k-\varphi_\alpha|\le1$, and $\varphi_k(\cdot,z'_k)$ and $\varphi_k(z_k,\cdot)$ are twice continuously differentiable in $B(\bar z,3/4)$ and in $B(\bar z',3/4)$, respectively, with first and second derivatives that are bounded there uniformly in $k$. Let $G(z):=C'_n(1+|z|^2)$ with a constant $C'_n$ so large that $G\ge|\varphi_k(\cdot,z'_k)|+|\varphi_k(z_k,\cdot)|$ on $\RR^{1+d}$ for all large $k$. Let $\beta$ and $\beta'$ be smooth functions on $\RR^{1+d}$ with values in $[0,1]$, with $\beta=1$ on $B(\bar z,1/2)$, $\beta=0$ outside $B(\bar z,3/4)$, $\beta'=1$ on $B(\bar z',1/2)$ and $\beta'=0$ outside $B(\bar z',3/4)$. Define on $\cO$
\[
\wh\varphi_k:=\beta\,\varphi_k(\cdot,z'_k)+(1-\beta)\,G,\qquad\wh\psi_k:=-\beta'\,\varphi_k(z_k,\cdot)-(1-\beta')\,G .
\]
Then $\wh\varphi_k,\wh\psi_k\in\cC^{1,2}$, $\wh\varphi_k\ge\varphi_k(\cdot,z'_k)$ with equality on $B(\bar z,1/2)$, and $\wh\psi_k\le-\varphi_k(z_k,\cdot)$ with equality on $B(\bar z',1/2)$. By (2), $\uw_0-\wh\varphi_k$ attains a global maximum on $\cO$ at $z_k$ and $\ow^\varepsilon_0-\wh\psi_k$ attains a global minimum on $\cO$ at $z'_k$, for all large $k$. It follows from (3) and (4) that $\mathfrak p_k=D\wh\varphi_k(z_k)$, $\mathcal X_k\le D^2\wh\varphi_k(z_k)$, $\mathfrak p'_k=D\wh\psi_k(z'_k)$ and $\mathcal Y_k\ge D^2\wh\psi_k(z'_k)$. Write $\mathfrak p_k=(q_k,p_k)$, $\mathfrak p'_k=(q'_k,p'_k)$, and let $X_k$, $Y_k$ be the blocks of $\mathcal X_k$, $\mathcal Y_k$ that correspond to the $x$-variables. The claims (a) and (b) give, for every $\delta\in(0,\delta_1]$,
\begin{equation}\label{e:4.23b}
\begin{aligned}
-\Dd[\wh\varphi_k,\uw](z_k)-\kappa\,q_k+H_2(z_k,-p_k,-X_k)&\le0,\\
-\Dd[\wh\psi_k,\ow^\varepsilon](z'_k)-\kappa\,q'_k+H_2(z'_k,-p'_k,-Y_k)&\ge\varepsilon\Theta_*(z'_k).
\end{aligned}
\end{equation}

(iv) We next estimate the small jumps. Since $t_n<T$ and $s_n<T$, by \eqref{e:4.6b} there is $\delta_0\in(0,\delta_1]$ such that for all large $k$, all $u\in\cB([0,T];U)$ and all $r\in(0,\delta_0]$ the curves $v\mapsto(v,\xi^{z_k,u}(v))$ and $v\mapsto(v,\xi^{z'_k,u}(v))$, $v$ in the interval of length $r$ that starts at the time component of $z_k$ or $z'_k$, stay in $B(\bar z,1/2)$ and in $B(\bar z',1/2)$, respectively, and do not reach the time $T$. On these balls the first derivatives of $\wh\varphi_k$ and $\wh\psi_k$ are bounded uniformly in $k$. Hence \eqref{e:4.6d} and Hypothesis \ref{H:2.8} give a constant $C$, which depends on $n$ and $\alpha$ and not on $k$, such that for $r\in(0,\delta_0]$,
\[
\bigl|\cT_r\wh\varphi_k(z_k)-\wh\varphi_k(z_k)\bigr|\le Cr,\qquad\bigl|\cT_r\wh\psi_k(z'_k)-\wh\psi_k(z'_k)\bigr|\le Cr .
\]
Inserting this in \eqref{e:4.23b} and using \eqref{e:4.6g}, we obtain for $\delta\in(0,\delta_0]$
\begin{align*}
&-\int_{(\delta,\infty)}\bigl(\uw(z_k,r)-\uw(z_k,0)\bigr)\nu(\dd r)-\kappa\,q_k+H_2(z_k,-p_k,-X_k)\le C\int_{(0,\delta]}r\,\nu(\dd r),\\
&-\int_{(\delta,\infty)}\bigl(\ow^\varepsilon(z'_k,r)-\ow^\varepsilon(z'_k,0)\bigr)\nu(\dd r)-\kappa\,q'_k+H_2(z'_k,-p'_k,-Y_k)\ge\varepsilon\Theta_*(z'_k)-C\int_{(0,\delta]}r\,\nu(\dd r),
\end{align*}
where $\uw(z_k,r)$ stands for $\uw(t,x,r)$ with $(t,x)=z_k$.

(v) Finally we pass to the limit. By (1), (3) and (5), $\mathfrak p_k\to D_z\varphi(\bar z,\bar z')=n(\bar z-\bar z')=(q_n,p_n)$ and $\mathfrak p'_k\to-D_{z'}\varphi(\bar z,\bar z')=(q_n,p_n)$ as $k\to\infty$. The matrices $\mathcal X_k$ and $\mathcal Y_k$ are bounded because of (1) and (4). Along a subsequence they converge to matrices $\mathcal X$ and $\mathcal Y$, and by (4) and (5),
\[
\begin{pmatrix}\mathcal X&0\\0&-\mathcal Y\end{pmatrix}\le D^2\varphi_\alpha(\bar z,\bar z')=n\begin{pmatrix}I&-I\\-I&I\end{pmatrix}+E_\alpha ,
\]
where $I$ is the $(1+d)\times(1+d)$ identity. Let $X,Y\in\Sd$ be the blocks of $\mathcal X$ and $\mathcal Y$ that correspond to the $x$-variables. Applying the matrix inequality to the vectors $(0,\zeta,0,\zeta')$ with $\zeta,\zeta'\in\RR^d$ gives \eqref{e:4.21}. For fixed $\delta$ the two integrals over $(\delta,\infty)$ are continuous functions of $z_k$ and $z'_k$ by the continuity of $\uw$ and $\ow^\varepsilon$, \eqref{e:G}, the local boundedness of $\Theta_*$ and dominated convergence, and $H_2$ and $\Theta_*$ are continuous. Letting $k\to\infty$ along the subsequence in the last two inequalities gives \eqref{e:4.22} and \eqref{e:4.23}.
\end{proof}

\begin{theorem}[Comparison principle]\label{T:4.8}
Assume Hypothesis \ref{H:2.8}. Let $\uw\in\cV_K$ be a viscosity subsolution and $\ow\in\cV_K$ a viscosity supersolution of \eqref{e:4.5}. Then $\uw\le \ow$ on $Q_T$.
\end{theorem}

\begin{proof}
Let Hypothesis \ref{H:2.8} hold and let $\uw,\ow$ be as in the statement. Fix $\varepsilon>0$ and put $\ow^\varepsilon:=\ow+\varepsilon\Theta$ with $\Theta$ as in \eqref{e:4.17}. We prove $\uw\le \ow^\varepsilon$; letting $\varepsilon\downarrow0$ then gives $\uw\le \ow$. Suppose, to the contrary, that $M_\varepsilon:=\sup_{Q_T}(\uw-\ow^\varepsilon)>0$. Choose $(\bar t,\bar x,\bar a)$ with $(\uw-\ow^\varepsilon)(\bar t,\bar x,\bar a)>\frac34M_\varepsilon$ and then $\eta>0$ so small that
\begin{equation}\label{e:4.24}
\eta\chi(\bar a)<\tfrac14M_\varepsilon\qquad\text{and}\qquad\eta K_\nu<\varepsilon ,
\end{equation}
where $K_\nu$ is the constant in \eqref{e:4.16}. Then $\sup_{Q_T}(\uw-\ow^\varepsilon-\eta\chi)>\frac12M_\varepsilon>0$, and Lemma \ref{L:4.6} provides maximizers $(t_n,x_n,s_n,y_n,a_n)$ of $\Phi_n$ with the properties \eqref{e:4.20}. Along the subsequence of Lemma \ref{L:4.6}, either $a_n>0$ for infinitely many $n$ (the \emph{interior case}) or $a_n=0$ for infinitely many $n$ (the \emph{boundary case}). We show that both cases lead to a contradiction.

(i) We first consider the interior case. Fix $n$ in the subsequence with $a_n>0$, $t_n<T$ and $s_n<T$. For $j\ge1$ define on $Q_T\times Q_T$
\begin{align*}
\Psi_j(t,x,a,s,y,\bar a):={}&\uw(t,x,a)-\ow^\varepsilon(s,y,\bar a)-\frac n2\bigl(|t-s|^2+|x-y|^2\bigr)-\frac j2|a-\bar a|^2-\eta\chi(a)\\
&-\bigl(|t-t_n|^2+|x-x_n|^2+|a-a_n|^2+|s-s_n|^2+|y-y_n|^2+|\bar a-a_n|^2\bigr).
\end{align*}
As in Lemma \ref{L:4.6}, $\Psi_j$ attains its maximum, at $P_j:=(t_j,x_j,a_j,s_j,y_j,\bar a_j)$ say, and all $P_j$ lie in a compact set $\mathcal K_n$. Put $P_n:=(t_n,x_n,a_n,s_n,y_n,a_n)$. Then $\Psi_j(P_j)\ge\Psi_j(P_n)=\Phi_n(t_n,x_n,s_n,y_n,a_n)$, while
\begin{align*}
\Psi_j(P_j)\le{}&\Phi_n(t_j,x_j,s_j,y_j,a_j)+\bigl(\ow^\varepsilon(s_j,y_j,a_j)-\ow^\varepsilon(s_j,y_j,\bar a_j)\bigr)
-\frac j2|a_j-\bar a_j|^2-|P_j-P_n|^2 .
\end{align*}
Since $\Phi_n(t_j,x_j,s_j,y_j,a_j)\le\Phi_n(t_n,x_n,s_n,y_n,a_n)$, we obtain with the modulus of continuity $\omega$ of $\ow^\varepsilon$ in the variable $a$ on $\mathcal K_n$ that
\[
\frac j2|a_j-\bar a_j|^2+|P_j-P_n|^2\le\omega(|a_j-\bar a_j|)\le C .
\]
Hence $|a_j-\bar a_j|\to0$, then $|P_j-P_n|\to0$ and $j|a_j-\bar a_j|^2\to0$ as $j\to\infty$. In particular $a_j,\bar a_j>0$ and $t_j,s_j<T$ for all large $j$.

For such $j$, the function $(t,x,a)\mapsto\Psi_j(t,x,a,s_j,y_j,\bar a_j)$ attains its maximum at $(t_j,x_j,a_j)$, so $\uw-\phi$ attains a global maximum there with the test function
\begin{align*}
\phi(t,x,a):={}&\ow^\varepsilon(s_j,y_j,\bar a_j)+\frac n2\bigl(|t-s_j|^2+|x-y_j|^2\bigr)+\frac j2|a-\bar a_j|^2+\eta\chi(a)\\
&+|t-t_n|^2+|x-x_n|^2+|a-a_n|^2\ \in\cC^{1,2,1}.
\end{align*}
Similarly $\ow^\varepsilon-\psi$ attains a global minimum at $(s_j,y_j,\bar a_j)$ with
\begin{align*}
\psi(s,y,\bar a):={}&\uw(t_j,x_j,a_j)-\frac n2\bigl(|t_j-s|^2+|x_j-y|^2\bigr)-\frac j2|a_j-\bar a|^2-\eta\chi(a_j)\\
&-|s-s_n|^2-|y-y_n|^2-|\bar a-a_n|^2\ \in\cC^{1,2,1}.
\end{align*}
Definition \ref{D:4.1}(i) for $\uw$ and Lemma \ref{L:4.5}(i) for $\ow^\varepsilon$ give
\[
\phi_a-\phi_t+H_1(t_j,x_j,-D_x\phi)\le0,\qquad\psi_{\bar a}-\psi_s+H_1(s_j,y_j,-D_y\psi)\ge\varepsilon\Theta_*(s_j,y_j),
\]
where $\phi_a=j(a_j-\bar a_j)+\eta\chi'(a_j)+2(a_j-a_n)$, $\phi_t=n(t_j-s_j)+2(t_j-t_n)$, $D_x\phi=n(x_j-y_j)+2(x_j-x_n)$, $\psi_{\bar a}=j(a_j-\bar a_j)-2(\bar a_j-a_n)$, $\psi_s=n(t_j-s_j)-2(s_j-s_n)$ and $D_y\psi=n(x_j-y_j)-2(y_j-y_n)$. Subtracting the two inequalities and using $\chi'\ge0$,
\begin{align*}
\varepsilon\Theta_*(s_j,y_j)\le{}&2\bigl(|a_j-a_n|+|\bar a_j-a_n|+|t_j-t_n|+|s_j-s_n|\bigr)\\
&+H_1(s_j,y_j,-D_y\psi)-H_1(t_j,x_j,-D_x\phi).
\end{align*}
As $j\to\infty$, $P_j\to P_n$, $-D_y\psi\to-p_n$ and $-D_x\phi\to-p_n$ with $p_n:=n(x_n-y_n)\in\RR^d$. By the continuity of $H_1$,
\begin{equation}\label{e:4.25}
\varepsilon\Theta_*(s_n,y_n)\le H_1(s_n,y_n,-p_n)-H_1(t_n,x_n,-p_n).
\end{equation}
It follows from \eqref{e:4.2} that the right-hand side of \eqref{e:4.25} is at most $c_0(|t_n-s_n|+|x_n-y_n|)(1+n|x_n-y_n|)$, and
\[
n|x_n-y_n|\bigl(|t_n-s_n|+|x_n-y_n|\bigr)\le\frac n2|t_n-s_n|^2+\frac{3n}2|x_n-y_n|^2\to0
\]
by \eqref{e:4.20}. Since $\Theta_*\ge1$, letting $n\to\infty$ in \eqref{e:4.25} along the subsequence gives $\varepsilon\le0$, a contradiction.

(ii) We next consider the boundary case. Fix $n$ in the subsequence with $a_n=0$, $t_n<T$ and $s_n<T$. Since $\Phi_n$ attains its maximum at $(t_n,x_n,s_n,y_n,0)$ and $\chi(0)=0$, the function $(t,x,s,y)\mapsto \uw_0(t,x)-\ow^\varepsilon_0(s,y)-\frac n2(|t-s|^2+|x-y|^2)$ attains its maximum over $\cO\times\cO$ at $(t_n,x_n,s_n,y_n)$, and for every $r>0$,
\[
\uw(t_n,x_n,r)-\ow^\varepsilon(s_n,y_n,r)-\eta\chi(r)\le \uw(t_n,x_n,0)-\ow^\varepsilon(s_n,y_n,0).
\]
Rearranging and integrating against $\nu$ over $(\delta,\infty)$ gives, for every $\delta>0$,
\begin{equation}\label{e:4.26}
\begin{aligned}
&\int_{(\delta,\infty)}\bigl(\uw(t_n,x_n,r)-\uw(t_n,x_n,0)\bigr)\nu(\dd r) -\int_{(\delta,\infty)}\bigl(\ow^\varepsilon(s_n,y_n,r)-\ow^\varepsilon(s_n,y_n,0)\bigr)\nu(\dd r)\\
&\qquad\le\eta\int_{(\delta,\infty)}\chi\,\dd\nu\le\eta K_\nu ,
\end{aligned}
\end{equation}
by \eqref{e:4.16}. Both integrals converge absolutely by \eqref{e:G}, the boundedness of $a\mapsto\Theta(s_n,y_n,a)$ and $\nu((\delta,\infty))<\infty$. The bound \eqref{e:4.26} does not depend on $\delta$, although the two integrals may diverge as $\delta\downarrow0$. Let $\alpha\in(0,\alpha_0]$ and let $X$, $Y$, $C$ and $\delta_0$ be given by Lemma \ref{L:4.7}. Subtracting \eqref{e:4.22} from \eqref{e:4.23} and using \eqref{e:4.26}, we obtain for every $\delta\in(0,\delta_0]$
\[
\varepsilon\Theta_*(s_n,y_n)\le\eta K_\nu+H_2(s_n,y_n,-p_n,-Y)-H_2(t_n,x_n,-p_n,-X)+2C\int_{(0,\delta]}z\,\nu(\dd z).
\]
Letting $\delta\downarrow0$ gives
\begin{equation}\label{e:4.27}
\varepsilon\Theta_*(s_n,y_n)\le\eta K_\nu+H_2(s_n,y_n,-p_n,-Y)-H_2(t_n,x_n,-p_n,-X).
\end{equation}
For fixed $u\in U$ we write $\sigma_t:=\sigma(t_n,x_n,u)$, $\sigma_s:=\sigma(s_n,y_n,u)$ and $e_n:=|t_n-s_n|+|x_n-y_n|$. By \eqref{e:4.1},
\begin{align*}
&G_2(s_n,y_n,u,-p_n,-Y)-G_2(t_n,x_n,u,-p_n,-X)\\
&\qquad=\kappa\bigl(p_n\cdot(b_1(t_n,x_n,u)-b_1(s_n,y_n,u))+f_1(t_n,x_n,u)-f_1(s_n,y_n,u)\bigr)\\
&\qquad\quad{}+p_n\cdot(b_2(t_n,x_n,u)-b_2(s_n,y_n,u))+f_2(t_n,x_n,u)-f_2(s_n,y_n,u)\\
&\qquad\quad+\frac12\bigl(\tr(\sigma_t\sigma_t^{\trp} X)-\tr(\sigma_s\sigma_s^{\trp} Y)\bigr).
\end{align*}
Let $\sigma_t^{(l)},\sigma_s^{(l)}\in\RR^d$ be the $l$-th columns of $\sigma_t,\sigma_s$. Then
\[
\tr(\sigma_t\sigma_t^{\trp} X)-\tr(\sigma_s\sigma_s^{\trp} Y)=\sum_{l=1}^m\bigl((\sigma_t^{(l)})^{\trp} X\sigma_t^{(l)}-(\sigma_s^{(l)})^{\trp} Y\sigma_s^{(l)}\bigr),
\]
and \eqref{e:4.21} with $(\zeta,\zeta')=(\sigma_t^{(l)},\sigma_s^{(l)})$ together with Hypothesis \ref{H:2.8} gives
\[
\tr(\sigma_t\sigma_t^{\trp} X)-\tr(\sigma_s\sigma_s^{\trp} Y)\le n|\sigma_t-\sigma_s|^2+\varrho(\alpha)\bigl(|\sigma_t|^2+|\sigma_s|^2\bigr)\le nc_0^2e_n^2+2c_0^2(1+|x_n|+|y_n|)^2\varrho(\alpha) .
\]
Hence, uniformly in $u\in U$,
\begin{align*}
&G_2(s_n,y_n,u,-p_n,-Y)-G_2(t_n,x_n,u,-p_n,-X)\\
&\qquad\le (\kappa+1)c_0\bigl(|p_n|+1\bigr)e_n+\frac{c_0^2}2ne_n^2+c_0^2(1+|x_n|+|y_n|)^2\varrho(\alpha) .
\end{align*}
Taking the supremum over $u$ in \eqref{e:4.27} and then letting $\alpha\downarrow0$, we obtain
\[
\varepsilon\Theta_*(s_n,y_n)\le\eta K_\nu+(\kappa+1)c_0\bigl(|p_n|+1\bigr)e_n+\frac{c_0^2}2ne_n^2 .
\]
By \eqref{e:4.20}, $e_n\to0$, $ne_n^2\le2n(|t_n-s_n|^2+|x_n-y_n|^2)\to0$ and $|p_n|e_n=n|x_n-y_n|e_n\to0$ as $n\to\infty$. Since $\Theta_*\ge1$, this yields $\varepsilon\le\eta K_\nu$, which contradicts \eqref{e:4.24}.

Both cases are impossible. Hence $M_\varepsilon\le0$, that is, $\uw\le \ow+\varepsilon\Theta$ on $Q_T$ for every $\varepsilon>0$, and $\uw\le \ow$ follows.
\end{proof}

\begin{theorem}[Uniqueness]\label{T:4.11}
Assume Hypothesis \ref{H:2.8}. The value function $V$ is the unique viscosity solution of \eqref{e:4.5} in the class $\bigcup_{K>0}\cV_K$ of all continuous functions on $Q_T$ with linear growth. Moreover, if $w\in\bigcup_{K>0}\cV_K$ is a viscosity subsolution of \eqref{e:4.5}, then $w\le V$, and if $w\in\bigcup_{K>0}\cV_K$ is a viscosity supersolution, then $w\ge V$.
\end{theorem}

\begin{proof}
Let Hypothesis \ref{H:2.8} hold. By Lemma \ref{L:3.5}, Theorem \ref{T:3.10} and Theorem \ref{T:4.3}, $V$ is a viscosity solution of \eqref{e:4.5} in $\cV_{K'}$ for some $K'$. Let $w\in\cV_K$. Then $w$ and $V$ belong to $\cV_{K\vee K'}$. If $w$ is a viscosity subsolution, then Theorem \ref{T:4.8} with $(\uw,\ow)=(w,V)$ gives $w\le V$. If $w$ is a viscosity supersolution, then Theorem \ref{T:4.8} with $(\uw,\ow)=(V,w)$ gives $w\ge V$. If $w$ is a viscosity solution, both inequalities hold, so $w=V$.
\end{proof}

\begin{remark}\label{R:4.10}
(i) In Lemma \ref{L:4.6} the subsolution and the supersolution are compared at two points with the same overshoot. If different overshoots were allowed from the beginning, one of the two maximizing points could lie in $\{a>0\}$ and the other one in $\{a=0\}$, and the interior equation cannot be compared with the boundary equation. Different overshoots are therefore used only in the interior case of the proof of Theorem \ref{T:4.8}, in which both overshoots are positive.

(ii) Compared with \cite{BarlesImbert}, two points are specific to the present equation. First, the test functions on $\{a=0\}$ do not depend on $a$, the variable in which the nonlocal operator acts, so they are first extended to $\{a>0\}$ by the operators $\cT_z$. The monotonicity of $\cT_z$ in Lemma \ref{L:4.1T}(i) plays the role of the nonlocal ellipticity in \cite{BarlesImbert}. Second, the large jumps of the subsolution and of the supersolution are compared through \eqref{e:4.26}, whose bound is uniform in $\delta$, although the contributions of the two functions near $z=0$ may diverge separately.

(iii) The comparison principle uses only the continuity and the linear growth \eqref{e:G} of $\uw$ and $\ow$. The condition \eqref{e:R} is used only for the value function, in Lemma \ref{L:4.2}. Semicontinuous subsolutions and supersolutions are not covered: the proof of Lemma \ref{L:4.6} and the interior case in the proof of Theorem \ref{T:4.8} use the continuity of both functions.

(iv) The Lipschitz continuity of $b_1$, $b_2$, $\sigma$, $f_1$ and $f_2$ in $t$ in Hypothesis \ref{H:2.8} is used in the proof of Theorem \ref{T:4.8}, through \eqref{e:4.2} and the estimate of $\sigma_t-\sigma_s$. There the two points have different time coordinates, whose difference is penalized in the same way as the difference of the state variables, so that a weaker modulus of continuity in $t$ would produce terms that are not controlled by \eqref{e:4.20}. In Section \ref{S:3} the dependence on $t$ enters only through bounds of order $\fm(\delta)\ge\sqrt\delta$, for which H\"older continuity of order $1/2$ in $t$ would suffice.

(v) By Lemma \ref{L:4.1T}(ii), the value function is determined by its restriction $V_0$ to $\{a=0\}$, and the system \eqref{e:4.5} could formally be replaced by the single equation $-\int_{(0,\infty)}(\cT_zw_0-w_0)\,\nu(\dd z)-\kappa\,\partial_tw_0+H_2(t,x,-D_xw_0,-D_x^2w_0)=0$ for $w_0$ on $[0,T)\times\RR^d$. We keep the system for two reasons. First, it follows directly from the DPP, with one equation for the inactive periods and one equation for the times at which the overshoot is zero. Second, the operator $\cT_z$ is itself the value of a control problem, whereas the system \eqref{e:4.5} involves only the Hamiltonians and the linear operator $\Dnu$.
\end{remark}

\begin{remark}[Relation to time fractional derivatives]\label{R:4.13}
Let $\bar\nu(x):=\nu((x,\infty))$ for $x>0$. For a locally Lipschitz function $g$ on $[0,\infty)$, the generalized time fractional derivative of Chen \cite[(8)]{Chen2024} is $\partial^{\bar\nu}_rg(r):=\frac{\dd}{\dd r}\int_0^r\bar\nu(r-s)(g(s)-g(0))\dd s$, and by \cite[Lemma 2]{Chen2024},
\[
\partial^{\bar\nu}_rg(r)=\int_0^r\bar\nu(r-s)\,g'(s)\dd s\qquad\text{for almost every }r>0 .
\]
(In \cite{Chen2024} the weight is $\nu([x,\infty))$; it differs from $\bar\nu(x)$ only at countably many $x$, which does not change the integrals.) For the $\beta$-stable subordinator, $\bar\nu(x)=x^{-\beta}/\Gamma(1-\beta)$ and $\partial^{\bar\nu}_r$ is the Caputo derivative of order $\beta$ \cite[Remark 3]{Chen2024}.

The operator $\Dnu$ of \eqref{e:4.4} is this derivative after the change of variable $r=T-t-a$ in the overshoot variable. Let $(t,x)\in[0,T)\times\RR^d$ and let $w$ be a function on $Q_T$ such that $a\mapsto w(t,x,a)$ is locally Lipschitz and constant on $[T-t,\infty)$; the value function has the latter property by \eqref{e:2.9}. Put $g(r):=w(t,x,T-t-r)$ for $r\in[0,T-t]$. Then $w(t,x,z)=g((T-t-z)^+)$ for $z>0$ and $g(T-t)=w(t,x,0)$. Since $g(T-t)-g((T-t-z)^+)=\int_{(T-t-z)^+}^{T-t} g'(s)\dd s$, the Fubini theorem gives
\[
\Dnu w(t,x,0)=\int_{(0,\infty)}\bigl(g((T-t-z)^+)-g(T-t)\bigr)\nu(\dd z)=-\int_0^{T-t}\bar\nu(T-t-s)\,g'(s)\dd s .
\]
Thus $\Dnu w(t,x,0)$ is minus the generalized time fractional derivative of $g$ in the form \cite[(9)]{Chen2024}, evaluated at $T-t$.

Suppose that $b_1=0$ and $f_1=0$. Then the solution of \eqref{e:4.6} is constant, $\cT_z\varphi(t,x)=\varphi(t_z,x)$, and Lemma \ref{L:4.1T}(ii) gives
\begin{equation}\label{e:4.31a}
V(t,x,a)=V_0\bigl((t+a)\wedge T,x\bigr)\qquad\text{for all }(t,x,a)\in Q_T .
\end{equation}
The single equation in Remark \ref{R:4.10}(v) becomes
\[
-\int_{(0,\infty)}\bigl(w_0(t_z,x)-w_0(t,x)\bigr)\,\nu(\dd z)-\kappa\,\partial_tw_0+H_2(t,x,-D_xw_0,-D_x^2w_0)=0 .
\]
By the identity above, its first term is the generalized time fractional derivative of the function $r\mapsto w_0(T-r,x)$, evaluated at $r=T-t$. For the $\beta$-stable subordinator we have $\kappa=0$, and the first term is a Caputo derivative of order $\beta$. Equations of this type were derived heuristically in \cite{KolVer}.
\end{remark}

\subsection{Classical solutions and examples}\label{SS:4.4}

We call a function $w\in\bigcup_{K>0}\cV_K$ a \emph{classical solution} of \eqref{e:4.5} if it has the following four properties.
\begin{enumerate}
\item[(a)] $w(T,x,a)=h(x)$ for all $(x,a)\in\RR^d\times[0,\infty)$.
\item[(b)] The derivatives $w_t$, $D_xw$ and $w_a$ exist and are continuous on $[0,T)\times\RR^d\times(0,\infty)$, and the interior equation in \eqref{e:4.5} holds there.
\item[(c)] The restriction $w_0$ of $w$ to $\{a=0\}$ belongs to $\cC^{1,2}$.
\item[(d)] For every $(t,x)\in[0,T)\times\RR^d$ the integral in \eqref{e:4.4} converges absolutely, and the boundary equation in \eqref{e:4.5} holds at $(t,x,0)$, with the derivatives of $w_0$ in place of those of $w$.
\end{enumerate}

\begin{proposition}[Classical solutions]\label{P:4.14}
Assume Hypothesis \ref{H:2.8}. Every classical solution $w$ of \eqref{e:4.5} is a viscosity solution of \eqref{e:4.5} in the sense of Definition \ref{D:4.1}. Consequently $w=V$.
\end{proposition}

\begin{proof}
Let Hypothesis \ref{H:2.8} hold and let $w$ be a classical solution. The last assertion follows from the first one and Theorem \ref{T:4.11}.

(i) We first prove that $w(t,x,a)=\cT_aw_0(t,x)$ for all $(t,x,a)\in Q_T$. For $t=T$ and for $a=0$ this holds by (a) and Lemma \ref{L:4.1T}(i). Let $t<T$ and $a>0$, and recall that $t_a=(t+a)\wedge T$. For $\vartheta\in(0,a\wedge(T-t))$ put $t^\vartheta:=t_a-\vartheta$. For $u\in\cB([0,T];U)$ write $\xi:=\xi^{t,x,u}$ and $\alpha(r):=a-(r-t)$. For $r\in[t,t^\vartheta]$ we have $r<T$ and $\alpha(r)\ge\alpha(t^\vartheta)>0$. Put
\[
g(r,y,a',u'):=f_1(r,y,u')+w_t(r,y,a')+b_1(r,y,u')\cdot D_xw(r,y,a')-w_a(r,y,a')
\]
for $(r,y,a')\in[0,T)\times\RR^d\times(0,\infty)$ and $u'\in U$. By (b) and the definition of $H_1$,
\begin{equation}\label{e:4.28}
\inf_{u'\in U}g(r,y,a',u')=0 .
\end{equation}
The function $r\mapsto w(r,\xi(r),\alpha(r))$ is absolutely continuous on $[t,t^\vartheta]$ because of (b), and its derivative is $g(r,\xi(r),\alpha(r),u(r))-f_1(r,\xi(r),u(r))$ for almost every $r$. Hence
\begin{equation}\label{e:4.29}
w(t,x,a)=\int_t^{t^\vartheta}\bigl(f_1(r,\xi(r),u(r))-g(r,\xi(r),\alpha(r),u(r))\bigr)\dd r+w\bigl(t^\vartheta,\xi(t^\vartheta),\alpha(t^\vartheta)\bigr).
\end{equation}
By \eqref{e:4.6b} the points $(r,\xi(r),\alpha(r))$, $r\in[t,t_a]$, lie in a compact subset of $Q_T$ that does not depend on $u$, and $|\xi(t_a)-\xi(t^\vartheta)|\le C\vartheta$ with a constant $C$ that does not depend on $u$. Moreover $w(t_a,\xi(t_a),\alpha(t_a))=w_0(t_a,\xi(t_a))$: if $t+a\le T$, then $\alpha(t_a)=0$, and if $t+a>T$, then $t_a=T$ and (a) applies. The function $w$ is uniformly continuous on compact sets, and $f_1$ is bounded along the trajectories. Therefore there is a function $\varrho_0$ with $\lim_{\vartheta\downarrow0}\varrho_0(\vartheta)=0$ such that for all $u\in\cB([0,T];U)$,
\begin{equation}\label{e:4.30}
\Bigl|\int_{t^\vartheta}^{t_a}f_1(r,\xi(r),u(r))\dd r+w_0\bigl(t_a,\xi(t_a)\bigr)-w\bigl(t^\vartheta,\xi(t^\vartheta),\alpha(t^\vartheta)\bigr)\Bigr|\le\varrho_0(\vartheta).
\end{equation}
Since $g\ge0$ by \eqref{e:4.28}, the identities \eqref{e:4.29} and \eqref{e:4.30} give $w(t,x,a)\le\int_t^{t_a}f_1(r,\xi(r),u(r))\dd r+w_0(t_a,\xi(t_a))+\varrho_0(\vartheta)$. Letting $\vartheta\downarrow0$ and taking the infimum over $u$ gives $w(t,x,a)\le\cT_aw_0(t,x)$.

For the reverse inequality fix $\varepsilon>0$ and $\vartheta$ as above. Let $\mathcal K$ be the set of all $(r,y,a')$ with $r\in[t,t^\vartheta]$, $|y|\le C_b(1+|x|)$ and $a'\in[\alpha(t^\vartheta),a]$. It is a compact subset of $[0,T)\times\RR^d\times(0,\infty)$. By Hypothesis \ref{H:2.8} and the continuity of the derivatives of $w$, the functions $g(\cdot,u')$, $u'\in U$, are equicontinuous on $\mathcal K$. Hence there is an integer $N\ge1$ such that, with $\tau_k:=t+k(t^\vartheta-t)/N$, the following holds: if $u$ is constant on $[\tau_k,\tau_{k+1})$, then $|g(r,\xi(r),\alpha(r),u(r))-g(\tau_k,\xi(\tau_k),\alpha(\tau_k),u(\tau_k))|\le\varepsilon$ for $r\in[\tau_k,\tau_{k+1})$. We define $u$ successively on the intervals $[\tau_k,\tau_{k+1})$, $k=0,\dots,N-1$: given $\xi(\tau_k)$, we choose by \eqref{e:4.28} a point $u_k\in U$ with $g(\tau_k,\xi(\tau_k),\alpha(\tau_k),u_k)\le\varepsilon$ and put $u:=u_k$ on $[\tau_k,\tau_{k+1})$. We put $u:=u_{N-1}$ on $[t^\vartheta,T]$ and $u:=u_0$ on $[0,t)$. Then $g(r,\xi(r),\alpha(r),u(r))\le2\varepsilon$ on $[t,t^\vartheta)$, and \eqref{e:4.29} and \eqref{e:4.30} give
\[
w(t,x,a)\ge\int_t^{t_a}f_1(r,\xi(r),u(r))\dd r+w_0\bigl(t_a,\xi(t_a)\bigr)-2\varepsilon T-\varrho_0(\vartheta)\ge\cT_aw_0(t,x)-2\varepsilon T-\varrho_0(\vartheta).
\]
Letting $\vartheta\downarrow0$ and then $\varepsilon\downarrow0$ gives $w(t,x,a)\ge\cT_aw_0(t,x)$.

(ii) We next verify condition (i) of Definition \ref{D:4.1}. Let $(t_0,x_0,a_0)\in[0,T)\times\RR^d\times(0,\infty)$ and $\varphi\in\cC^{1,2,1}$, and let $w-\varphi$ attain a global maximum at $(t_0,x_0,a_0)$. Then $\varphi_a=w_a$ and $D_x\varphi=D_xw$ at this point. Moreover $\varphi_t=w_t$ if $t_0>0$, and $\varphi_t\ge w_t$ if $t_0=0$. Hence, by (b),
\[
\varphi_a-\varphi_t+H_1(t_0,x_0,-D_x\varphi)\le w_a-w_t+H_1(t_0,x_0,-D_xw)=0\qquad\text{at }(t_0,x_0,a_0).
\]
At a global minimum we have $\varphi_t\le w_t$, and the reverse inequality follows.

(iii) Finally we verify condition (ii) of Definition \ref{D:4.1}. Let $(t_0,x_0)\in[0,T)\times\RR^d$, $\varphi\in\cC^{1,2}$ and $\delta>0$, let $w_0-\varphi$ attain a global maximum at $(t_0,x_0)$, and put $c:=w_0(t_0,x_0)-\varphi(t_0,x_0)$. By (c), at $(t_0,x_0)$ we have $D_x\varphi=D_xw_0$, $D_x^2\varphi\ge D_x^2w_0$ and $\varphi_t\ge\partial_tw_0$. The function $H_2(t,x,p,P)$ is nondecreasing in $P$, and hence $H_2(t_0,x_0,-D_x\varphi,-D_x^2\varphi)\le H_2(t_0,x_0,-D_xw_0,-D_x^2w_0)$. Since $w_0\le\varphi+c$, Lemma \ref{L:4.1T}(i) and part (i) of this proof give $w(t_0,x_0,z)=\cT_zw_0(t_0,x_0)\le\cT_z\varphi(t_0,x_0)+c$ for all $z>0$, that is,
\[
w(t_0,x_0,z)-w(t_0,x_0,0)\le\cT_z\varphi(t_0,x_0)-\varphi(t_0,x_0).
\]
Integrating over $(0,\delta]$ with respect to $\nu$ and using (d) and \eqref{e:4.6g} gives $\Dnu w(t_0,x_0,0)\le\Dd[\varphi,w](t_0,x_0)$. Therefore, by (d),
\begin{align*}
&-\Dd[\varphi,w](t_0,x_0)-\kappa\,\varphi_t(t_0,x_0)+H_2\bigl(t_0,x_0,-D_x\varphi,-D_x^2\varphi\bigr)\\
&\qquad\le-\Dnu w(t_0,x_0,0)-\kappa\,\partial_tw_0(t_0,x_0)+H_2\bigl(t_0,x_0,-D_xw_0,-D_x^2w_0\bigr)=0 .
\end{align*}
At a global minimum all inequalities are reversed. The terminal condition holds by (a).
\end{proof}

\begin{example}[No control]\label{X:4.15}
Let $m=d$, let $U$ consist of a single point, and let $b_1=b_2=0$, $\sigma=I$ and $f_1=f_2=0$, where $I$ is the $d\times d$ identity matrix. Let $h$ be Lipschitz continuous. Then Hypothesis \ref{H:2.8} holds, and
\[
V(t,x,a)=\EE\bigl[h\bigl(x+B_{L_{(T-t-a)^+}}\bigr)\bigr].
\]
Here $H_1=0$ and $H_2(t,x,p,P)=\frac12\tr P$. By Theorems \ref{T:4.3} and \ref{T:4.11}, $V$ is the unique viscosity solution with linear growth of
\[
\begin{cases}
w_a-w_t=0 &\text{on }[0,T)\times\RR^d\times(0,\infty),\\
-\Dnu w-\kappa\,w_t-\tfrac12\Delta_xw=0 &\text{on }[0,T)\times\RR^d\times\{0\},
\end{cases}
\]
with $w(T,x,a)=h(x)$, where $\Delta_x$ is the Laplace operator in $x$. Put $g(r,x):=V_0(T-r,x)=\EE[h(x+B_{L_r})]$ for $r\in[0,T]$. If $r\mapsto g(r,x)$ is locally Lipschitz, then $\Dnu V(t,x,0)=-\partial^{\bar\nu}_rg(T-t,x)$ for almost every $t$ by Remark \ref{R:4.13}, and the boundary equation formally becomes
\[
\bigl(\kappa\,\partial_r+\partial^{\bar\nu}_r\bigr)g=\tfrac12\Delta_xg,\qquad g(0,x)=h(x).
\]
This is the time fractional equation that is associated with the sub-diffusion $B_{L_t}$; compare \cite{Chen2017}.
\end{example}

\begin{example}[Control of the volatility]\label{X:4.16}
Let $d=m=1$, $U=[\underline\sigma,\overline\sigma]$ with constants $0\le\underline\sigma<\overline\sigma$, $b_1=b_2=0$, $\sigma(t,x,u)=u$ and $f_1=f_2=0$. Let $h$ be convex and Lipschitz continuous. Then Hypothesis \ref{H:2.8} holds. We claim that the constant control $u\equiv\underline\sigma$ is optimal, that is,
\begin{equation}\label{e:4.31}
V(t,x,a)=\EE\bigl[h\bigl(x+\underline\sigma\,B_{L_{(T-t-a)^+}}\bigr)\bigr]\qquad\text{for all }(t,x,a)\in Q_T .
\end{equation}
Denote the right-hand side of \eqref{e:4.31} by $w(t,x,a)$. It is the value function of the problem with the control set $\{\underline\sigma\}$. For both control sets we have $H_1=0$ and $\cT_z\varphi(t,x)=\varphi(t_z,x)$. The Hamiltonian $H_2$ is $\frac12\underline\sigma^2P$ for the control set $\{\underline\sigma\}$, and $H_2(t,x,p,P)=\frac12\max\{\underline\sigma^2P,\overline\sigma^2P\}$ for the control set $U$. By Theorem \ref{T:4.3}, $w$ is a viscosity solution of \eqref{e:4.5} for the control set $\{\underline\sigma\}$. We show that $w$ is a viscosity solution of \eqref{e:4.5} for the control set $U$. Condition (i) of Definition \ref{D:4.1} and the terminal condition are the same for both control sets. Since $\frac12\underline\sigma^2P\le H_2(t,x,p,P)$, the supersolution inequality in condition (ii) for $\{\underline\sigma\}$ implies the one for $U$. For the subsolution inequality, let $w_0-\varphi$ attain a global maximum at $(t_0,x_0)$ with $\varphi\in\cC^{1,2}$. The function $x\mapsto w_0(t_0,x)$ is convex, because $h$ is convex. Hence for all $y\in\RR$,
\[
\varphi(t_0,x_0+y)+\varphi(t_0,x_0-y)-2\varphi(t_0,x_0)\ge w_0(t_0,x_0+y)+w_0(t_0,x_0-y)-2w_0(t_0,x_0)\ge0 ,
\]
so that $\varphi_{xx}(t_0,x_0)\ge0$ and $H_2(t_0,x_0,-\varphi_x,-\varphi_{xx})=-\frac12\underline\sigma^2\varphi_{xx}(t_0,x_0)$. Thus the subsolution inequality for $\{\underline\sigma\}$ is the one for $U$. Since $h$ is Lipschitz continuous, $w$ has linear growth, and Theorem \ref{T:4.11} gives $w=V$, which is \eqref{e:4.31}. While the sub-diffusion is inactive, the state does not move, and the choice of the control has no effect.
\end{example}

\begin{example}[Costly reduction of the volatility]\label{X:4.17}
Let $d$, $m$, $U$, $b_1$, $b_2$, $\sigma$ and $h$ be as in Example \ref{X:4.16}, and let $f_1(t,x,u)=c\,(\overline\sigma-u)$ with a constant $c>0$ and $f_2=0$. Then Hypothesis \ref{H:2.8} holds. The controller can reduce the volatility below $\overline\sigma$, at a cost that is proportional to the reduction and accrues in physical time. Denote the right-hand side of \eqref{e:4.31} by $w(t,x,a)$. We claim that for all $(t,x,a)\in Q_T$,
\begin{equation}\label{e:4.32}
w(t,x,a)\le V(t,x,a)\le w(t,x,a)+c\,\kappa\,(\overline\sigma-\underline\sigma)\,\EE[L_{(T-t-a)^+}].
\end{equation}
In particular, $V=w$ if $\kappa=0$.

Let $t<T$; for $t=T$ all three terms equal $h(x)$. Since $f_1\ge0$, every $u\in\cU_a[t,T]$ satisfies $J(t,x,a,u)\ge\EE[h(x^{u,t,x,a}(T))]\ge w(t,x,a)$, where the second inequality is Example \ref{X:4.16}. This gives the first inequality in \eqref{e:4.32}. For the second inequality we use the control
\[
u^*(r):=\underline\sigma\,\ind_{\{R^a_{r-t}=0\}}+\overline\sigma\,\ind_{\{R^a_{r-t}>0\}},\qquad r\in[t,T].
\]
It belongs to $\cU_a[t,T]$, because $R^a$ is right-continuous and adapted to $\{\cF^a_r\}_{r\ge0}$. By \eqref{e:1.3}, $R^a_r=a-r>0$ for $r<a$ and $R^a_r=R_{r-a}$ for $r\ge a$. Hence, by Lemma \ref{L:2.1}, the running cost of $u^*$ is
\[
c\,(\overline\sigma-\underline\sigma)\int_0^{(T-t-a)^+}\ind_{\{R_v=0\}}\dd v=c\,\kappa\,(\overline\sigma-\underline\sigma)\,L_{(T-t-a)^+}.
\]
By \eqref{e:2.3b}, the stochastic integral of $u^*-\underline\sigma$ with respect to $B_{L_{(\cdot-t-a)^+}}$ has quadratic variation zero, and $x^{u^*,t,x,a}(T)=x+\underline\sigma\,B_{L_{(T-t-a)^+}}$ almost surely. Taking expectations gives $J(t,x,a,u^*)=w(t,x,a)+c\,\kappa\,(\overline\sigma-\underline\sigma)\,\EE[L_{(T-t-a)^+}]$, which proves \eqref{e:4.32}.

Let $\kappa=0$. Then $u^*$ is an optimal control, and $V$ is the value function of Example \ref{X:4.16}, in which there is no running cost. The control $u^*$ depends on the overshoot only through the set $\{r:R^a_{r-t}=0\}$. By \cite[Lemma 2.3 and Remark 2.5(ii)]{ZhangChenSMPg}, for every sample path this set differs by at most countably many points from the zero set of the undershoot process of the sub-diffusion, and the undershoot process is adapted to the filtration of the sub-diffusion. A change of a control on a countable set of times changes neither the state process nor the cost. Hence, for every $\kappa\ge0$, the value $J(t,x,a,u^*)$ is also attained by a control that is adapted to the filtration of the sub-diffusion alone; compare \cite[Lemma 4.7 and Remark 4.8]{ZhangChenSMPg}. The control $u^*$ is the feedback control given by the maximizers in the two Hamiltonians of the HJB equation \eqref{e:4.5}: the supremum in $H_1(t,x,p)=\sup_{u\in U}\{-c\,(\overline\sigma-u)\}=0$ is attained at $u=\overline\sigma$, and the supremum in $H_2(t,x,p,P)=\sup_{u\in U}\frac12u^2P$ is attained at $u=\underline\sigma$ for $P=-\partial_x^2w_0\le0$. If $\kappa>0$, the set $\{r:R^a_{r-t}=0\}$ has positive Lebesgue measure, and there is a trade-off between the running cost and the volatility. By \eqref{e:4.32} and Lemma \ref{L:2.2}(i), the effect on the value function is at most $c\,(\overline\sigma-\underline\sigma)(T-t-a)^+$.

The conclusion for $\kappa=0$ depends on whether the running cost is an integral with respect to $\dd t$ or with respect to $\dd L_{(t-s-a)^+}$. Suppose instead that $f_1=0$ and $f_2(t,x,u)=c\,(\overline\sigma-u)$. By \eqref{e:2.3b}, the running cost of $u^*$ is then $c\,(\overline\sigma-\underline\sigma)\,\EE[L_{(T-t-a)^+}]$ for every $\kappa\ge0$, which is positive if $t+a<T$. In this case $H_1=0$ and $H_2(t,x,p,P)=\sup_{u\in U}\{\frac12u^2P-c\,(\overline\sigma-u)\}$, and there is a trade-off between the running cost and the volatility also for $\kappa=0$.

Finally let $\kappa=0$, let $S$ be the $\beta$-stable subordinator of Remark \ref{R:4.13}, so that $\EE[e^{-\lambda S_1}]=e^{-\lambda^\beta}$ for $\lambda\ge0$, let $h(x)=|x|$, and let $f_1(t,x,u)=c\,(\overline\sigma-u)$ and $f_2=0$ as at the beginning of this example. By Remark \ref{R:3.11}(i), $\EE[L_r]=r^\beta/\Gamma(1+\beta)$ and $\EE[L_r^{1/2}]=r^{\beta/2}\,\Gamma(3/2)/\Gamma(1+\beta/2)$ for $r\ge0$. Since $B$ is independent of $L$ and $\EE|B_1|=1/(\sqrt2\,\Gamma(3/2))$, we obtain
\[
V(t,0,a)=\underline\sigma\,\EE|B_1|\,\EE\bigl[L_{(T-t-a)^+}^{1/2}\bigr]=\frac{\underline\sigma}{\sqrt2\,\Gamma(1+\beta/2)}\,\bigl((T-t-a)^+\bigr)^{\beta/2}.
\]
Here $\fm(\delta)\le C\delta^{\beta/2}$ for $\delta\le T$. Thus, if $\underline\sigma>0$, the differences $V(T-\delta,0,0)-V(T,0,0)$ and $V(T-\delta,0,0)-V(T-\delta,0,\delta)$ are bounded from below by a positive constant times $\fm(\delta)$, and the modulus of continuity of $V$ in the time variable and in the overshoot variable in Theorem \ref{T:3.10} cannot be improved. Moreover, if $\underline\sigma>0$ and $t<T$, then the function $a\mapsto V(t,0,a)$ is not differentiable at $a=T-t$, because $\beta/2<1$. Hence $V$ is not a classical solution of \eqref{e:4.5}.
\end{example}

\medskip

{\bf Statement on  AI use.}  The main ideas  and the approach of this paper were developed by the authors.  
After the manuscript was written,   the authors used AI tools (Claude)  to  check the mathematical arguments,  
assist with some proof revisions,  and   polish the presentation. Both authors have reviewed the final manuscript and take full responsibility for its content.


\bigskip

\begin{thebibliography}{99}

\bibitem{AlvarezTourin}
O.~Alvarez and A.~Tourin, Viscosity solutions of nonlinear integro-differential equations. \emph{Ann.\ Inst.\ H.\ Poincar\'e Anal.\ Non Lin\'eaire} 13 (1996), 293--317.

\bibitem{Baeumer2009}
B.~Baeumer, M.~M.~Meerschaert and E.~Nane, Brownian subordinators and fractional Cauchy problems. \emph{Trans.\ Amer.\ Math.\ Soc.} 361 (2009), 3915--3930.

\bibitem{BarlesImbert}
G.~Barles and C.~Imbert, Second-order elliptic integro-differential equations: viscosity solutions' theory revisited. \emph{Ann.\ Inst.\ H.\ Poincar\'e Anal.\ Non Lin\'eaire} 25 (2008), 567--585.

\bibitem{BertoinSub}
J.~Bertoin, Subordinators: examples and applications. In: \emph{Lectures on Probability Theory and Statistics (Saint-Flour, 1997)}, Lecture Notes in Math.\ 1717, Springer, Berlin, 1999, 1--91.

\bibitem{BressanHong}
A.~Bressan and Y.~Hong, Optimal control problems on stratified domains. \emph{Netw.\ Heterog.\ Media} 2 (2007), 313--331.

\bibitem{Chen2017}
Z.-Q.~Chen, Time fractional equations and probabilistic representation. \emph{Chaos Solitons Fractals} 102 (2017), 168--174.

\bibitem{Chen2024}
Z.-Q.~Chen, Time fractional equations and anomalous sub-diffusions. \emph{Chinese J.\ Appl.\ Probab.\ Statist.} 40 (2024), 323--342.

\bibitem{CIL}
M.~G.~Crandall, H.~Ishii and P.-L.~Lions, User's guide to viscosity solutions of second order partial differential equations. \emph{Bull.\ Amer.\ Math.\ Soc.\ (N.S.)} 27 (1992), 1--67.

\bibitem{Davis}
M.~H.~A.~Davis, \emph{Markov Models and Optimization}. Chapman \& Hall, London, 1993.

\bibitem{FS}
W.~H.~Fleming and H.~M.~Soner, \emph{Controlled Markov Processes and Viscosity Solutions}. Second edition. Stochastic Modelling and Applied Probability 25, Springer, New York, 2006.

\bibitem{GigaNamba}
Y.~Giga and T.~Namba, Well-posedness of Hamilton--Jacobi equations with Caputo's time fractional derivative. \emph{Comm.\ Partial Differential Equations} 42 (2017), 1088--1120.

\bibitem{JakobsenKarlsen}
E.~R.~Jakobsen and K.~H.~Karlsen, A ``maximum principle for semicontinuous functions'' applicable to integro-partial differential equations. \emph{NoDEA Nonlinear Differential Equations Appl.} 13 (2006), 137--165.

\bibitem{KolVer}
V.~N.~Kolokoltsov and M.~A.~Veretennikova, A fractional Hamilton Jacobi Bellman equation for scaled limits of controlled continuous time random walks. \emph{Commun.\ Appl.\ Ind.\ Math.} 6 (2014), no.~1, e-484, 18 pp.

\bibitem{Kyp}
A.~E.~Kyprianou, \emph{Fluctuations of L\'evy Processes with Applications}. Second edition. Universitext, Springer, Heidelberg, 2014.

\bibitem{Meerschaert2004}
M.~M.~Meerschaert and H.-P.~Scheffler, Limit theorems for continuous-time random walks with infinite mean waiting times. \emph{J.\ Appl.\ Probab.} 41 (2004), 623--638.

\bibitem{Meerschaert2014}
M.~M.~Meerschaert and P.~Straka, Semi-Markov approach to continuous time random walk limit processes. \emph{Ann.\ Probab.} 42 (2014), 1699--1723.

\bibitem{Protter}
P.~E.~Protter, \emph{Stochastic Integration and Differential Equations}. Second edition. Stochastic Modelling and Applied Probability 21, Springer, Berlin, 2005.

\bibitem{RY}
D.~Revuz and M.~Yor, \emph{Continuous Martingales and Brownian Motion}. Third edition. Grundlehren der mathematischen Wissenschaften 293, Springer, Berlin, 1999.

\bibitem{Soner}
H.~M.~Soner, Optimal control with state-space constraint. II. \emph{SIAM J.\ Control Optim.} 24 (1986), 1110--1122.

\bibitem{ToppYangari}
E.~Topp and M.~Yangari, Existence and uniqueness for parabolic problems with Caputo time derivative. \emph{J.\ Differential Equations} 262 (2017), 6018--6046.

\bibitem{YZ}
J.~Yong and X.~Y.~Zhou, \emph{Stochastic Controls: Hamiltonian Systems and HJB Equations}. Applications of Mathematics 43, Springer, New York, 1999.

\bibitem{ZhangChen2023}
S.~Zhang and Z.-Q.~Chen, Stochastic maximum principle for sub-diffusions and its applications. \emph{SIAM J.\ Control Optim.} 62 (2024), 953--981.

\bibitem{ZhangChenSMPg}
S.~Zhang and Z.-Q.~Chen, Stochastic maximum principle for multi-dimensional sub-diffusions with general subordinators. Preprint, arXiv:2612.45299 [math.PR], 2026.

\bibitem{ZhangChenMRT}
S.~Zhang and Z.-Q.~Chen, Martingale representation theorem for sub-diffusions. Preprint, 2026.

\bibitem{ZC}
S.~Zhang and Z.-Q.~Chen, Sub-diffusive Black--Scholes model and structure-preserving Girsanov transform. Preprint, arXiv:2511.10371v2 [math.PR], 2026.

\bibitem{ZhangChenPI}
S.~Zhang and Z.-Q.~Chen, Optimal control of sub-diffusions with partial information: dynamic programming and HJB equations with nonlocal Hamiltonians. Manuscript in preparation.


\end{thebibliography}
\end{document}